\documentclass[11pt,reqno]{amsart}
\usepackage[a4paper,margin=1.1in]{geometry}

\usepackage[T1]{fontenc}
\usepackage{lmodern,amsmath,amssymb,mathrsfs,microtype}
\usepackage{xcolor,needspace}
\usepackage{graphicx,tikz}
\usetikzlibrary{arrows.meta}
\usepackage{hyperref}
\hypersetup{colorlinks,linkcolor={red!50!black},citecolor={blue!50!black},urlcolor={blue!75!black}}

\numberwithin{equation}{section}
\allowdisplaybreaks

\newtheorem{theorem}{Theorem}[section]
\newtheorem{proposition}[theorem]{Proposition}
\newtheorem{lemma}[theorem]{Lemma}
\newtheorem{corollary}[theorem]{Corollary}
\newtheorem*{introtheorem}{Theorem A}
\newtheorem*{introassociativity}{Theorem B}
\newtheorem*{introalgebra}{Theorem C}
\theoremstyle{definition}
\newtheorem{example}[theorem]{Example}
\newcommand{\wt}{\operatorname{wt}}
\newcommand{\nullcr}{\mathbf 0}
\hypersetup{pdftitle={Quantum Cluster Realization of Tensor Products and Their Upper Global Bases},pdfauthor={JiaRui Fei and Tian Liu},bookmarksdepth=2}

\begin{document}

\title[Quantum cluster realization of tensor products]{Quantum Cluster Realization of Tensor Products and Their Upper Global Bases}
\author{JiaRui Fei}
\address[JiaRui Fei]{School of Mathematical Sciences, Shanghai Jiao Tong University, China}
\email{jiarui@sjtu.edu.cn}
\author{Tian Liu}
\address[Tian Liu]{School of Mathematical Sciences, Shanghai Jiao Tong University, China}
\email{tian.liu@sjtu.edu.cn}
\thanks{\hspace{-.5cm} The authors were supported in part by the National Natural Science Foundation of China (grant no.~12571038).}
\subjclass[2020]{Primary 13F60; Secondary 17B37, 16T20.}
\keywords{Quantum cluster algebra, global cluster basis, upper global basis, tensor product, $\tau$-amalgamation}
\date{}
\dedicatory{}

\begin{abstract}
For two skew-symmetrizable seeds with reddening and matching boundary data of finite Cartan type, we show that the global cluster basis of their $\tau$-amalgamation induces the upper global basis of the tensor product. The factorization is independent of parenthesization. Each basis element has the pure tensor prescribed by the crystal rule as its leading term. All corrections have strictly lower right weight and coefficients in $v^{-1}\mathbb Z[v^{-1}]$. At $v=1$ we recover the factorization of regular middle algebras. We characterize the rational and integral extensions of compatible forms and give explicit twists realizing multiplication as a braided tensor product. For full affine gluings, normalized multiplication identifies the modules and upper crystal lattices in finite-dimensional homogeneous components. Connected factor crystals imply absolute simplicity. In this case we recover the dual of the classical gluing as a fiber of a free family of cyclic modules with independent spectral parameters, even where multiplication loses rank.
\end{abstract}
\maketitle
\setcounter{tocdepth}{1}
\begingroup
\addtolength{\skip\footins}{-2pt}
\tableofcontents
\endgroup

\section*{Introduction}

When does a single cluster seed realize the tensor product of two quantum group modules together with its \emph{upper global basis}? Under the hypotheses below, $\tau$-amalgamation realizes the tensor product crystal~\cite[Theorem~2.3 and Proposition~2.8]{Tensor}. The crystal rule gives the residue $[z]$ of each basis element $z$ at $u=0$, where $u=v^{-1}$ and $v$ is the quantum parameter. It remains to determine the linear combination of pure tensors with that residue and the required bar invariance.

For boundary colors of finite Cartan type we identify the crystal lattice on the amalgamated seed with the tensor product lattice. Together with the tensor product bar and the Laurent integral form, this determines the lift even when a highest weight occurs with multiplicity.

\subsection*{The factorization}
Let $\Sigma_1,\Sigma_2$ be skew-symmetrizable ice seeds. We do not invert the original frozen variables. We assume that each mutable exchange matrix admits a reddening sequence and that each frozen vertex is a source in some mutation-equivalent seed. In both factors we select frozen vertices indexed by a set $J$ of \emph{colors}. Each selected vertex $i$ must occur as a sink and have a source partner $\sigma(i)$ whose boundary monomial satisfies the degree identity~\eqref{eq:exact-pair}. We call $(i,\sigma(i))$ an \emph{exact pair}. The corresponding raising and lowering operators determine a boundary Cartan matrix in each factor. We assume that the matrices and symmetrizing integers agree on $J$ and that the common matrix has finite type. We write $\mathfrak g_J$ for the corresponding semisimple Lie algebra. The mutable cluster types are unrestricted.

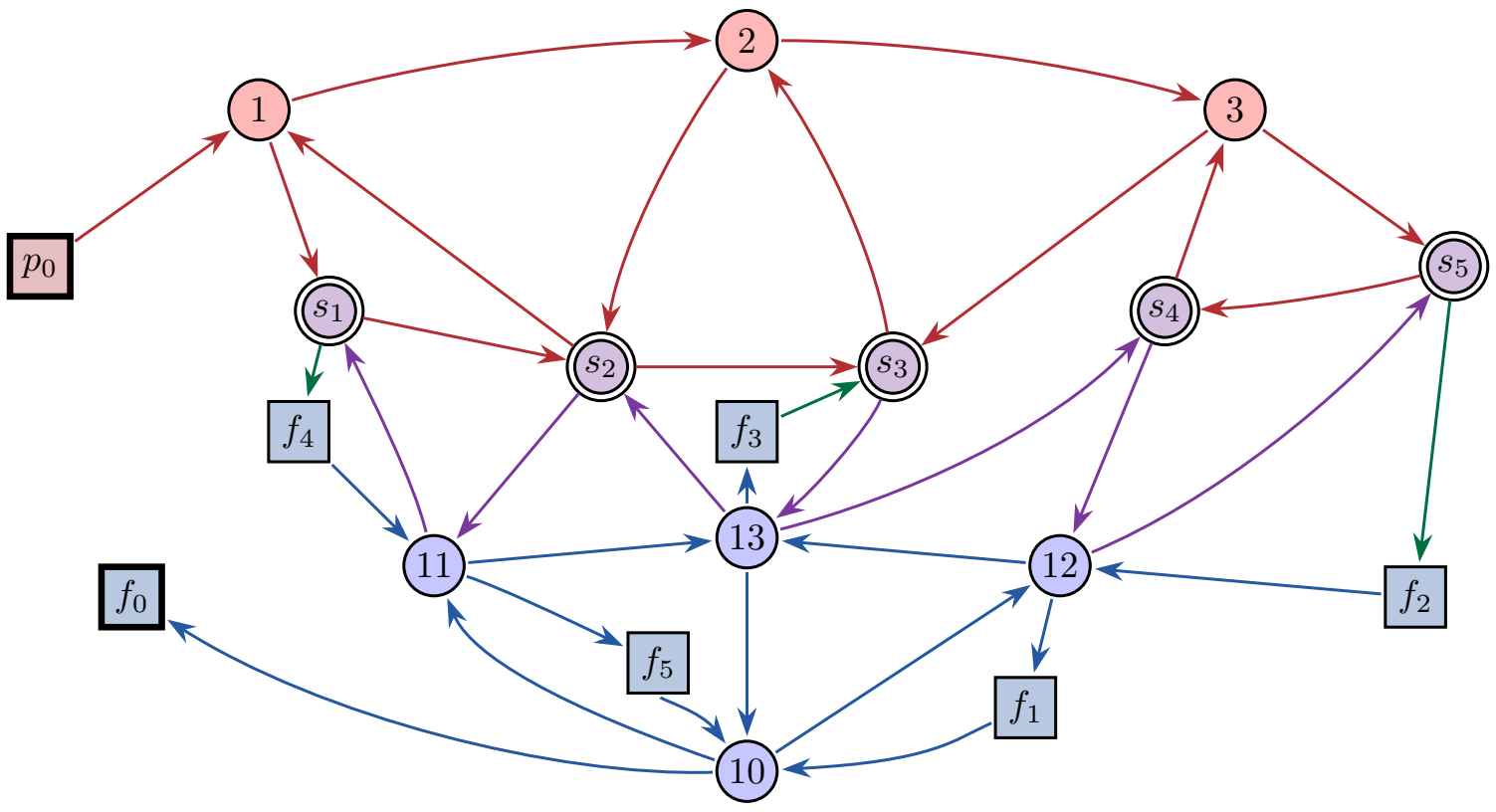
\begin{figure}[!htbp]
\centering
\definecolor{quiverLeft}{RGB}{178,46,51}
\definecolor{quiverSelected}{RGB}{122,55,156}
\definecolor{quiverRight}{RGB}{36,88,160}
\definecolor{quiverBoundary}{RGB}{0,111,66}
\scalebox{1.125}{%
\begin{tikzpicture}[
  x=.7834cm,y=.66cm,font=\small,line width=.5pt,
  every node/.append style={scale=.625},
  mutable/.style={circle,draw,minimum size=5.7mm,inner sep=1.2pt},
  frozen/.style={rectangle,draw,minimum size=5.7mm,inner sep=1.2pt},
  left mutable/.style={mutable,fill=red!28},
  right mutable/.style={mutable,fill=blue!22},
  newly mutable/.style={mutable,fill=quiverSelected!32,double,double distance=.75pt},
  right frozen/.style={frozen,fill=quiverRight!33},
  arrow/.style={-{Stealth[length=1.7mm,width=1.15mm]},shorten <=.55pt,shorten >=.65pt},
  left arrow/.style={arrow,draw=quiverLeft},
  right arrow/.style={arrow,draw=quiverRight},
  mixed arrow/.style={arrow,draw=quiverSelected},
  boundary arrow/.style={arrow,draw=quiverBoundary}]
  \node[left mutable] (g1) at (-3.68,2.44) {$1$};
  \node[left mutable] (g2) at (0,3.06) {$2$};
  \node[left mutable] (g3) at (3.68,2.44) {$3$};
  \node[frozen,fill=quiverLeft!31,line width=1.1pt] (p0) at (-5.33,1.04) {$p_0$};
  \foreach \i/\v/\x/\y in {1/5/-3.15/.64,2/6/-1.10/.14,3/7/1.10/.14,
                             4/8/3.15/.64,5/9/5.33/1.04}
    \node[newly mutable] (g\v) at (\x,\y) {$s_{\i}$};
  \node[right mutable] (g13) at (0,-1.39) {$13$};
  \node[right mutable] (g11) at (-2.36,-1.64) {$11$};
  \node[right mutable] (g12) at (2.36,-1.64) {$12$};
  \node[right mutable] (g10) at (0,-3.48) {$10$};
  \node[right frozen,line width=1.1pt] (f0) at (-4.64,-1.92) {$f_0$};
  \foreach \i/\x/\y in {1/2.10/-2.91,2/5.04/-1.92,3/0/-.44,4/-3.38/-.44,5/-.67/-2.51}
    \node[right frozen] (f\i) at (\x,\y) {$f_{\i}$};
  \draw[left arrow] (p0) -- (g1);
  \foreach \u/\v in {1/5,6/1,3/9,3/7,8/3,5/6,6/7}
    \draw[left arrow] (g\u) -- (g\v);
  \draw[left arrow] (g1) .. controls (-2.50,2.85) and (-1.28,3.06) .. (g2);
  \draw[left arrow] (g2) .. controls (1.28,3.06) and (2.50,2.85) .. (g3);
  \draw[left arrow] (g2) .. controls (-.51,2.24) and (-.95,1.24) .. (g6);
  \draw[left arrow] (g7) .. controls (.95,1.24) and (.51,2.24) .. (g2);
  \draw[left arrow] (g9) .. controls (4.63,.81) and (3.91,.68) .. (g8);
  \foreach \u/\v in {13/6,6/11,8/12}
    \draw[mixed arrow] (g\u) -- (g\v);
  \draw[mixed arrow] (g11) .. controls (-2.51,-.89) and (-2.83,-.14) .. (g5);
  \draw[mixed arrow] (g12) .. controls (3.52,-1.06) and (4.49,-.13) .. (g9);
  \draw[mixed arrow] (g13) .. controls (1.16,-1.04) and (2.29,-.43) .. (g8);
  \draw[mixed arrow] (g7) .. controls (.93,-.40) and (.46,-1.02) .. (g13);
  \foreach \u/\v in {g10/g12,g11/g13,g12/g13,g13/g10,f4/g11,g12/f1,f2/g12,g13/f3}
    \draw[right arrow] (\u) -- (\v);
  \draw[right arrow] (g10) .. controls (-1.69,-2.78) and (-2.12,-2.34) .. (g11);
  \draw[right arrow] (g10) .. controls (-1.45,-3.53) and (-3.22,-2.99) .. (f0);
  \draw[right arrow] (f1) .. controls (1.56,-3.20) and (1.41,-3.39) .. (g10);
  \draw[right arrow] (f5) .. controls (-.65,-2.84) and (-.35,-2.94) .. (g10);
  \draw[right arrow] (g11) .. controls (-1.87,-1.83) and (-1.39,-2.10) .. (f5);
  \foreach \u/\v in {g5/f4,f3/g7,g9/f2}
    \draw[boundary arrow] (\u) -- (\v);
\end{tikzpicture}%
}
\caption{The five-color $\tau$-amalgamation for $\operatorname{Gr}(2,6)\times\operatorname{Gr}(3,6)$. Red and blue indicate the left and right factors. Double circles mark the vertices that become mutable. Squares mark frozen vertices, with heavier outlines for color $0$. We show only arrows incident to a mutable vertex and follow the numbering of~\cite[Figure~2]{Tensor}.}
\label{fig:grass-five-ice}
\end{figure}

In the \emph{$\tau$-amalgamation} $\Sigma_{12}^J$ the selected left vertices become mutable, and their right counterparts remain frozen. The new exchange relations involve the boundary monomials of both factors, as we explain in Section~\ref{sec:seed-framework}. Figure~\ref{fig:grass-five-ice} shows the construction for $\operatorname{Gr}(2,6)$ and $\operatorname{Gr}(3,6)$ with $J=\{1,\ldots,5\}$. The two vertices of color $0$ remain frozen, at $p_0$ on the left and $f_0$ on the right. The partner maps subtract $2$ and $3$ modulo six, respectively. Their composite takes $5$ to $0$, so $f_0$ supplies the lowering operator in color $5$~\cite[\S7.2]{Tensor}.

The \emph{tropical factorization} $\Phi_J$ identifies the regular tropical points of $\Sigma_{12}^J$ with the ordered tensor product of the two factor crystals. In the opposite direction, the classical map $P_J$ identifies the tensor product of the upper cluster algebras with the upper cluster algebra of $\Sigma_{12}^J$. It restricts to an isomorphism of the corresponding \emph{regular middle algebras}, spanned by regular theta functions~\cite[Theorems~3.3 and~4.1]{Tensor}. For skew-symmetric seeds with exact pairs at every frozen vertex, the categorical construction of~\cite[Theorem~3.4]{QPAmalgamation} uses Jacobi-finite quivers with potential. Here we work directly with exchange matrices.

Write $Q(\Sigma)$ for the \emph{intrinsic quantum module} of a seed $\Sigma$. When $\Sigma$ admits a compatible form, its quantum upper cluster algebra realizes $Q(\Sigma)$. The \emph{global cluster basis} of~\cite{FeiLiu} is then its upper global basis, indexed by regular tropical points $\delta$. In general we adjoin invertible frozen variables to obtain a compatible form. Identifying basis elements that differ only in the auxiliary exponents gives one vector $L_\delta$ in $Q(\Sigma)$ for each $\delta$. This quotient by normalized translations preserves the action. Multiplication need not descend when the auxiliary variables are noncentral, so we study it on a compatible extension.

The \emph{upper crystal lattice} $\mathcal L_\Sigma$ is the span of the $L_\delta$ over the ring of rational functions in $u$ regular at zero. On the tensor product we consider the tensor product lattice, its image under the tensor product bar, and the $\mathbb Q[v^{\pm1}]$-span of pure tensors of basis elements. This triple is \emph{balanced} if reduction modulo $u$ identifies the intersection of the three forms with the residue space of the lattice~\cite[\S2.1]{KashiwaraGlobal}.

We filter the tensor product by the $J$-weight of the right factor, ordered by dominance. The map $\Phi_J$ gives the corresponding \emph{right-weight filtration} on the amalgamation. In charts reached by mutations within the factors, $\Phi_J$ is the integral shear~\eqref{eq:shear}. Applying this shear to the exponents of the terms of greatest right weight identifies the associated graded spaces.

\Needspace{9\baselineskip}
\begin{introtheorem}[Theorems~\ref{thm:quantum-filtered-rsk} and~\ref{thm:main}]
There is a unique filtered $U_v(\mathfrak g_J)$-module isomorphism
\[ T:Q(\Sigma_{12}^J)\longrightarrow Q(\Sigma_1)\otimes Q(\Sigma_2) \]
whose associated graded map is induced by the shear. It identifies the bars, Laurent integral forms and upper crystal lattices. The triple on the tensor product is balanced. If $\Phi_J(\delta)=(\delta_1,\delta_2)$, then $T(L_\delta)$ is the unique element of the intersection with residue $[L_{\delta_1}]\otimes[L_{\delta_2}]$. These elements form the tensor product upper global basis. On the regular middle algebras the specialization is $T|_{v=1}=P_J^{-1}$.
\end{introtheorem}

Reduction modulo $u$ recovers $\Phi_J$. More precisely, the leading term of $T(L_\delta)$ is $L_{\delta_1}\otimes L_{\delta_2}$ and every correction has strictly lower right weight and coefficient in $u\mathbb Z[u]$. The same bounds hold for the inverse expansion.

For instance, let $\{a_0,a_1\}$ and $\{b_0,b_1\}$ be the upper global bases of two copies of the two-dimensional simple $U_v(\mathfrak{sl}_2)$-module, with $a_0,b_0$ highest. The element with residue $[a_1]\otimes[b_0]$ is $a_1\otimes b_0-v^{-1}a_0\otimes b_1$. Indeed, for the coproduct~\eqref{eq:coproduct} the raising operator takes the two pure tensors to $v^{-1}a_0\otimes b_0$ and $a_0\otimes b_0$, respectively. The correction disappears at $u=0$ and survives at $v=1$.

The map $T$ also identifies the lattices on each highest-weight multiplicity space (Corollary~\ref{cor:highest-coefficients}). Proposition~\ref{prop:joining-displacements} gives a frozen-order criterion for the entire Laurent expansion of a glued lift to come from the two factor lifts by the inverse shear. For an ordered list it suffices to test consecutive factors (Corollary~\ref{cor:adjacent-freezing}). Corollary~\ref{cor:lifted-cluster} determines which tensor product basis elements come from monomials in the successor of a paired chart.

We construct $T^{-1}$ on cyclic generators of the form $a_+\otimes b_-$, with $a_+$ highest and $b_-$ lowest. The main difficulty is to control $T^{-1}$ on the lattice at $u=0$. The factor embeddings give the required congruence when the left factor is a cluster monomial. To control multiplication by a right cluster variable, we use coevaluation and an auxiliary basic affine space. Its torus grading isolates an isotypic component on which we can compare the lattices directly. Finally, on each finite interval in the dominance order, we multiply by a common frozen monomial to reduce the comparison to regular elements.

\subsection*{Iteration and multiplication}
For an ordered list of seeds with the same selected boundary data, every parenthesization gives the same reference seed and tropical factorization~\cite[Theorem~5.3]{Tensor}.

\begin{introassociativity}[Theorem~\ref{thm:quantum-associativity-general}]
The composite of the normalized quantum factorizations is independent of parenthesization. It identifies the upper global basis of the iterated amalgamation with that of the ordered tensor product according to the tropical factorization.
\end{introassociativity}

To compare multiplication, we choose a compatible quantum form on the amalgamation and restrict it to the factors in shear coordinates. Write $A_{12},A_1,A_2$ for the resulting algebras and $j_1,j_2$ for the factor embeddings. The form induces a pairing $\kappa$ between the two exchange grading groups of Section~\ref{sec:gradings}. For homogeneous $a\in A_1$, $b\in A_2$ of exchange degrees $A,B$, respectively, we prove the \emph{ordered multiplication formula}
\[ T^{-1}(a\otimes b)=v^{-\kappa(A,B)}j_1(a)j_2(b). \]
For factor basis elements $a,b$, this normalized product is a single upper global basis element precisely when $j_1(a)$ and $j_2(b)$ commute up to a power of $v$ (Corollary~\ref{cor:pure-tensor}). The same pairing determines multiplication in the associated graded algebra of diagonal highest vectors for the right-weight filtration (Corollary~\ref{cor:graded-highest-algebra}).

Prescribed factor forms extend over $\mathbb Q$ precisely when their boundary characters agree on the selected raising degrees (Proposition~\ref{prop:prescribed-factor-forms}). Corollary~\ref{cor:integral-prescribed-forms} gives the integral criterion. For an ordered list, pairwise tests suffice, and the least denominator is the least common multiple of the pairwise denominators (Corollary~\ref{cor:prescribed-list-forms}).

For a rational bilinear form $\eta$ on exchange degrees, the \emph{bilinear twist} multiplies the product of homogeneous elements of degrees $A,C$ by $v^{\eta(A,C)}$.

\begin{introalgebra}[Proposition~\ref{prop:braided-algebra-identification} and Theorem~\ref{prop:coherent-braided-algebras}]
After explicit bilinear twists, the ordered multiplication map identifies the braided tensor product of the factors with the amalgamated algebra. For an ordered list, a compatible form on the common reference seed gives twists compatible with every division into two consecutive sublists. The algebra isomorphism is independent of parenthesization over a common field $\mathbb Q(v^{1/N})$ for some positive integer $N$.
\end{introalgebra}

We use the quantum seeds of Berenstein and Zelevinsky~\cite{BZ}. After inverting the frozen variables the global cluster basis agrees with Qin's common triangular basis~\cite{QinTriangular,FeiLiu}. Lusztig's tensor product bar~\cite[\S27.3]{LusztigQuantum} allows us to characterize each basis element by its crystal residue. The ordered multiplication formula is related to Berenstein and Schmidt's factorizable module algebras~\cite{BerensteinSchmidt}.

For a connected, simply connected semisimple group $G$, we apply the factorization to $G\times G$. Theorem~\ref{thm:group-square-factorization} identifies the tensor product upper global basis for the two diagonal regular actions and computes the multiplication scalar from the left and right weights. The standard forms extend uniquely. With the standard symmetrizers, an integral form on the original vertices exists precisely when twice the weight lattice lies in the root lattice (Proposition~\ref{prop:group-integral-denominator}).

\subsection*{The affine case}
We first amalgamate along the finite colors $J$, leaving color $0$ frozen in both factors. Proposition~\ref{prop:omitted-affine-coordinates} expresses the transported affine operators in ordered product coordinates. For level-zero modules with compatible bars, the finite tensor bar commutes with either omitted generator exactly when at least one factor has trivial $J$-action (Proposition~\ref{prop:finite-bar-affine-obstruction}). On the finite-type upper global basis the raising length in the omitted color can exceed the crystal string length by an arbitrarily large amount (Proposition~\ref{prop:omitted-string-length}).

For matching exact affine boundary data, gluing along all colors realizes the affine tensor product crystal~\cite[Theorem~6.2]{Tensor}. One word of colors splits every monomial in the surviving affine frozen variables into a normalized product of based monomials, one per factor. At each step we apply the maximal nonzero divided power for the current monomial.

We call the gluing \emph{full} when a connected affine diagram indexes all frozen vertices of both factors. On finite-dimensional homogeneous components normalized multiplication identifies the modules and upper crystal lattices (Theorem~\ref{thm:affine-multiplication}). The number of crystal components bounds the composition length even over an algebraic closure. Connectedness gives absolute simplicity (Corollary~\ref{cor:connected-boundary}). The full and partial bases can differ even on restriction to finite type (Proposition~\ref{prop:column-restriction}).

At $v=1$ the rank of multiplication drops from $36$ to $20$ for two copies of the cone over $\operatorname{Gr}(2,4)$ in bidegree $(1,1)$ (Example~\ref{ex:affine-rank}). For connected factor crystals we recover the dual of the full gluing by rotating the factors independently and specializing the cyclic module generated by the tensor of their extremal functionals (Theorem~\ref{thm:cyclic-family}).

\clearpage
\section{Seeds, boundary colors, and compatible coefficients}\label{sec:seed-framework}

We work over $\mathbb Q(v)$, where $v$ is an indeterminate, and set
\[ R=\mathbb Z[v^{\pm1}],\qquad R_{\mathbb Q}=\mathbb Q[v^{\pm1}],\qquad u=v^{-1},\qquad \mathcal A_\infty=\mathbb Q[u]_{(u)},\qquad \mathcal A_1=\mathbb Q[v]_{(v-1)}. \]
We take the classical fiber over $\mathbb Q$. We use $\mathbb N=\mathbb Z_{\geq0}$ and algebraic direct sums throughout.

\subsection{The seed for a tensor product}

We follow the seed conventions of~\cite[\S2]{FZ} with exchanges indexed by rows. Let $\Sigma$ be an \emph{ice seed} with mutable vertices $U$, frozen vertices $F$, variables $x_j$ for $j\in V=U\sqcup F$, and skew-symmetrizable matrix $B=(b_{ij})_{i,j\in V}$. A \emph{chart} is a seed obtained by mutation, including the initial seed. We write exponents as row vectors. The coordinate vector at $j$ is $\mathbf e_j$ and its dual is $\mathbf e_j^*$. Mutation at $i\in U$ replaces $x_i$ by $x_i'$ according to
\[ x_ix_i'=\prod_{j\in V}x_j^{[b_{ij}]_+}+\prod_{j\in V}x_j^{[-b_{ij}]_+},\qquad [a]_+=\max(a,0). \]
We choose positive integers $d_j$ with $b_{ij}d_j=-b_{ji}d_i$. Entries between frozen vertices play no role in the exchange relations. The \emph{chart ring} is polynomial in the original frozen variables and Laurent in the mutable and auxiliary frozen variables. The \emph{upper cluster algebra} is the intersection of the chart rings in their common field of fractions. In the quantum case we take the intersection in the common division ring~\cite[\S\S4--5]{BZ}.

In a chart $t$ let $E_t=B_{U,V}(t)$ be the exchange matrix on the mutable rows. We write $E_{i,*}$ for its $i$th row when the chart is understood. Let $X_t^a$ denote the monomial of exponent $a$, with the normalization of~\eqref{eq:based-monomial-product} in a quantum torus. In the \emph{dominance order} of $t$ we write $a\preceq_t b$ if $a=b-nE_t$ for some $n\in\mathbb N^U$. This is a partial order whenever the rows of $E_t$ are independent, as they are on a compatible extension. For dependent rows we use principal coefficients~\cite[\S3]{FZ} to distinguish the displacements $n$.

Following~\cite[\S1]{FeiLiu}, we call a Laurent polynomial \emph{pointed} at $g$ or \emph{copointed} at $h$ if it has the respective form
\[ X_t^g+\sum_{0\ne n\in\mathbb N^U}c_n X_t^{g-nE_t},\qquad X_t^h+\sum_{0\ne n\in\mathbb N^U}d_n X_t^{h+nE_t}. \]
We denote these exponents, when they exist for $Z$, by $g_t(Z)$ and $\operatorname{codeg}_t(Z)$ and call them its \emph{pointed degree} and \emph{codegree}. A \emph{localized cluster monomial} is a monomial in one chart with nonnegative mutable exponents and arbitrary frozen exponents. It is \emph{regular} if the original frozen exponents are also nonnegative. We reserve \emph{cluster monomial} for the regular case. Its pointed degree and codegree agree with its exponent in any chart containing it. In the quantum torus, \emph{based} means that we take the normalization $X_t^a$ of~\eqref{eq:based-monomial-product}.

The \emph{exchange grading group} is $G(\Sigma)=\mathbb Z^V/\mathbb Z^U E_t$. We write $[a]$ for the class of an exponent $a$ in this group. A homomorphism from $G(\Sigma)$ to an abelian group assigns degrees to the chart variables that make all exchange relations homogeneous. Mutation identifies the groups across charts. Thus the \emph{exchange degree} of a homogeneous Laurent polynomial is the common class of its exponents. It is independent of the chart, whereas the pointed degree depends on $t$.

An \emph{integral tropical point} $\delta$ has a coordinate vector $g_t(\delta)=(g_j)_{j\in V}$ in each chart $t$. Under mutation at $k$ these coordinates transform by the rule~\cite[\S1]{Tensor}
\[ g_k'=-g_k,\qquad g_j'=g_j+[b_{kj}]_+g_k-b_{kj}[g_k]_+\quad(j\ne k). \]
We call $\delta$ \emph{regular} if its theta series with principal coefficients is finite and the specialized theta function $\vartheta_\delta$ belongs to the upper cluster algebra with the original frozen variables uninverted. Write $\mathcal B(\Sigma)$ for the set of regular tropical points. Their theta functions span the regular middle algebra $\operatorname{Mid}(\Sigma)$~\cite{GHKK,Tensor}.

A \emph{reddening sequence} is a mutation sequence for which the final $c$-vectors, computed with principal coefficients, are the negatives of the coordinate vectors up to permutation. By tropical duality~\cite[Theorem~1.2]{NZ} and sign coherence~\cite[Corollary~5.5]{GHKK}, the terminal chart has the same property for its mutable $g$-vectors. Following~\cite[\S5.2]{QinTriangular}, we denote such a chart relative to $t$ by $t[1]$ and call it an \emph{injective successor}. The initial and terminal chambers then give a large cluster complex, so the theta functions with principal coefficients have finite Laurent expansions~\cite[Definition~8.23 and Propositions~8.24--8.25]{GHKK}.

A frozen vertex $i$ is a \emph{sink} in $t$ if $b_{iu}\le0$ for all $u\in U$. Its \emph{boundary monomial} is $M_i=\prod_{u\in U}x_u^{-b_{iu}}$, and the corresponding derivation is $M_i\partial_{x_i}$. For a \emph{source} $k$ the inequalities are reversed, and we use $M_k^\star=\prod_{u\in U}x_u^{b_{ku}}$ and $M_k^\star\partial_{x_k}$. We refer to these charts as an \emph{$i$-sink chart} and a \emph{$k$-source chart}, respectively. The monomials are independent of the choice of such charts~\cite[Lemma~2.1, applied to the opposite seed for sources]{FeiTheta}. When the theta series is finite and every original frozen vertex has a source chart, regularity amounts to nonnegativity of the coordinate at each frozen vertex in its source chart~\cite[\S3 and Lemma~3.6]{FeiTheta}.

A frozen vertex $i$ with a sink chart has an \emph{exact source partner} $\sigma(i)$ if the latter has a source chart and, in an $i$-sink chart $t$,
\begin{equation}\label{eq:exact-pair}
 g_t(M_{\sigma(i)}^\star)=\mathbf e_i+\mathbf e_{\sigma(i)}-g_t(M_i).
\end{equation}
Such a pair gives an integrable rank-one action~\cite[\S\S4 and~6]{FeiTheta}. We use $i$ as a \emph{boundary color}. The string lengths $\varepsilon_i$ and $\varphi_i$ count the possible raising and lowering steps, respectively. Their difference $\wt_i=\varphi_i-\varepsilon_i$ is an exchange grading. In an $i$-sink chart $\varepsilon_i(\delta)=g_t(\delta)_i$, and in a $\sigma(i)$-source chart $\varphi_i(\delta)=\operatorname{codeg}_t(\vartheta_\delta)_{\sigma(i)}$. The \emph{raising shift} in a $j$-sink chart is $s_j^+=g_t(M_j)-\mathbf e_j$. The \emph{boundary Cartan matrix} has entries $c_{ij}=\wt_i(s_j^+)$. The partner map is injective and satisfies $d_{\sigma(i)}=d_i$~\cite[Theorem~6.8]{FeiTheta}.

Throughout the finite-type construction we make the following assumptions on $\Sigma_1,\Sigma_2$. Each mutable matrix admits a reddening sequence, and every original frozen vertex has a reachable source chart. We choose a common set $J$ of boundary colors with exact source partners $\sigma_1(i)$ and $\sigma_2(i)$ in the two factors. We require the Cartan matrices and symmetrizing integers to agree on $J$ and the common matrix $C_J=(c_{ij})_{i,j\in J}$ to have finite type. Its entries satisfy $d_i c_{ij}=d_j c_{ji}$.

Let $\alpha_i,\alpha_i^\vee$ be the simple roots and coroots of $C_J$, let $\omega_i,\omega_i^\vee$ be its fundamental weights and coweights, and let $w_0$ be the longest Weyl group element. Write $Q_J=\bigoplus_i\mathbb Z\alpha_i$ and $Q_{J,+}=\sum_i\mathbb N\alpha_i$. We order weights by $\nu\le_J\mu$ when $\mu-\nu\in Q_{J,+}$, and use $<_J$ for strict inequality. We specify weights by their simple-coroot coordinates and normalize the positive definite form by $(\alpha_i,\lambda)=d_i\langle\alpha_i^\vee,\lambda\rangle$. We write $\wt_J$ for the weight with coroot coordinates $(\wt_i)_{i\in J}$ and abbreviate $\wt_J$ to $\wt$ when the colors are clear.

We recall the construction of $\Sigma_{12}^J$~\cite[\S2.1]{Tensor}. We index the vertex sets of factor $a$ by $U_a,F_a,V_a$ and indicate the factor by a superscript on $B^a,M_i^a$ and $\wt_i^a$. The selected left vertices $s_i$ become mutable. We call them the \emph{joining vertices}. The remaining left frozen vertices $p_r$ and all right frozen vertices $f_k$ stay frozen. Thus $U=U_1\sqcup S_J\sqcup U_2$, where $S_J=\{s_i:i\in J\}$. A \emph{paired chart} $t$ is obtained by mutating only at vertices of $U_1\sqcup U_2$. We also write $t$ for the induced chart in either factor when the argument determines the factor.

For $i\in J$ let $N_i=M_{\sigma_2(i)}^{2,\star}$. Define the linear form $H_i$ on the right exponent lattice by $H_i(\mathbf e_a)=\varphi_i(x_{2,a})$, where $x_{2,a}$ is the right chart variable at $a$. We use the string lengths of a cluster monomial to mean those of its tropical point. We identify the right vertex $k$ with $f_k$ in the paired chart. Thus $H_i(\mathbf e_{f_k})=\delta_{\sigma_2(i),k}$, where $\delta_{a,b}$ is the Kronecker delta. In a right $i$-sink chart and a right $\sigma_2(i)$-source chart, respectively, we have
\begin{equation}\label{eq:H-boundary-charts}
 H_i=\mathbf e_i^*+\wt_i^2,\qquad H_i=\mathbf e_{f_{\sigma_2(i)}}^*.
\end{equation}
On $U_a\times V_a$ the exchange matrix agrees with that of factor $a$. Entries between $U_1$ and $V_2$ and between $U_2$ and the $p_r$ vanish. Skew-symmetrizability and the following formulas specify the remaining entries incident to mutable vertices.
\begin{equation}\label{eq:attachment}
 \begin{aligned}
 B_{s_i,U_1}&=B^1_{i,U_1},&
 B_{s_i,V_2}&=\mathbf e_{f_{\sigma_2(i)}}-g_t(N_i),\\
 b_{s_i,s_j}&=-g_t(M_i^1)_j+H_j(g_t(N_i)),&
 b_{s_i,p_r}&=-g_t(M_i^1)_r .
 \end{aligned}
\end{equation}
For an exponent $\ell$ in this paired chart the tropical factorization $\Phi_J(\ell)=(x,y)$ has right coordinate $y=\ell|_{V_2}$. The left coordinate is given by the \emph{shear}
\begin{equation}\label{eq:shear}
 x|_{U_1}=\ell|_{U_1},\qquad x_r=\ell_{p_r}\ (r\notin J),\qquad x_i=\ell_{s_i}+H_i(y)\ (i\in J).
\end{equation}

\begin{proposition}\label{prop:selected-seed-closure}
The amalgamation satisfies the same seed hypotheses as the factors, with selected colors $f_i$ for $i\in J$. If $j=\sigma_1(i)$, the exact source partner of $f_i$ is $f_{\sigma_2(j)}$ when $j\in J$, and $p_j$ otherwise. The shear is a strict crystal isomorphism in the selected colors,
\begin{equation}\label{eq:classical-crystal-factorization}
 \Phi_J:\mathcal B(\Sigma_{12}^J)\xrightarrow{\sim}\mathcal B(\Sigma_1)\otimes\mathcal B(\Sigma_2).
\end{equation}
In particular, every parenthesization of an ordered list of such factors satisfies the hypotheses at each gluing.
\end{proposition}
\begin{proof}
Lemma~2.1 of~\cite{Tensor} gives the change of the matrix and shear under mutations in either factor. Theorem~2.3 there gives the source charts, partners and tensor rule, and Proposition~2.8 gives reddening. Induction applies at every cut by~\cite[Lemma~5.1]{Tensor}.
\end{proof}

For $\Phi_J(\delta)=(\eta,\epsilon)$ let $t_i=\varepsilon_i(\eta)-\varphi_i(\epsilon)$. Raising acts on the left for $t_i>0$ and on the right for $t_i\le0$. Lowering acts on the left for $t_i\ge0$ and on the right for $t_i<0$. The weight is the sum of the factor weights, and the upper and lower string lengths are, respectively,
\begin{equation}\label{eq:tensor-lengths}
 \varepsilon_i(\epsilon)+[t_i]_+,\qquad\varphi_i(\eta)+[-t_i]_+ .
\end{equation}

We will use two exchanges from~\eqref{eq:attachment}~\cite[Lemma~2.2]{Tensor}. In paired $i$-sink charts the exchange relation is $x_{s_i}x_{s_i}'=M_i^2+M_i^1x_{f_i}$. After mutation, $f_i$ is a sink with boundary monomial $x_{s_i}'$. Now let $r=\sigma_1(i)$. If $r\in J$, choose a left $r$-source chart and a right $\sigma_2(r)$-source chart. The positive exchange monomial at $s_r$ is $M_r^{1,\star}x_{f_{\sigma_2(r)}}$. After mutation, $f_{\sigma_2(r)}$ is a source with boundary monomial $x_{s_r}'$. If $r\notin J$, the source monomial at $p_r$ is the original left source monomial. We write $s_i'$ for the new vertex at the position of $s_i$.

\subsection{Exchange gradings}\label{sec:gradings}

Write $G_a=G(\Sigma_a)$ and $G_{12}^J=G(\Sigma_{12}^J)$. Let $\gamma_i^a$ be the class in $G_a$ of the raising shift $s_i^{a,+}$ in factor $a$. In shear coordinates the \emph{right weight} of $(x,y)$ is $\wt_J^2(y)$, and its total weight is $\wt_J^1(x)+\wt_J^2(y)$.

\begin{proposition}\label{prop:grading}
The shear induces an isomorphism
\[ G_{12}^J\simeq(G_1\oplus G_2)/\langle(-\gamma_i^1,\gamma_i^2):i\in J\rangle. \]
The selected total coroot weights descend to this quotient. Subtracting an exchange row at an original mutable vertex preserves the right weight. Subtracting the row at $s_i$ lowers it by $\alpha_i$.
\end{proposition}
\begin{proof}
The shear sends each original mutable row to the corresponding exchange row in its factor. Taking the quotient by these rows gives $G_1\oplus G_2$. By~\cite[Proposition~2.9]{Tensor}, the row at $s_i$ has class $(-\gamma_i^1,\gamma_i^2)$ in this quotient. Its total weight is zero and its right weight is $\alpha_i$.
\end{proof}

\subsection{Compatible forms}\label{sec:compatible-forms}

Let $E=B_{U,V}$. In our row convention, an \emph{integral compatible form} for the prescribed symmetrizers is an integral alternating form $\Lambda$ on $\mathbb Z^V$ satisfying~\cite[Definition~3.1]{BZ}
\begin{equation}\label{eq:quantum-conventions}
 E\Lambda=-(D\mid0),\qquad
 D=\operatorname{diag}(d_k:k\in U).
\end{equation}
We list the mutable columns first. The corresponding \emph{quantum torus} has a basis of monomials $X^a$, $a\in\mathbb Z^V$, with multiplication
\begin{equation}\label{eq:based-monomial-product}
 X^aX^b=v^{\Lambda(a,b)}X^{a+b}.
\end{equation}
Two elements \emph{quasi-commute} if their products in the two orders differ by a power of $v$. The \emph{bar involution} fixes every $X^a$, sends $v$ to $v^{-1}$, and reverses
products.  The rank-one parameter at color $i$ is $q_i=v^{d_i}$.
For a rational compatible form with denominator $N$, write
$\widetilde v=v^{1/N}$. Over $\mathbb Q(\widetilde v)$ the integral pair $(N\Lambda,ND)$ gives the same multiplication and rank-one parameters, since $\widetilde v^{Nd_i}=q_i$. The bar sends $\widetilde v$ to $\widetilde v^{-1}$. We take the crystal lattice at $\widetilde v^{-1}=0$ and the classical specialization at $\widetilde v=1$.

Compatibility forces $E$ to have full row rank~\cite[Proposition~3.3]{BZ}. Conversely, for a full-rank matrix, Gellert and Lampe construct an integral compatible form after multiplying $D$ by a positive integer~\cite[Theorem~3.3]{GL}. We ask when $D$ itself suffices and how many frozen variables we must add if it does not.

\begin{proposition}\label{prop:compatible-lattice}
An integral compatible form exists if and only if
$D\mathbb Z^U\subseteq E\mathbb Z^V$.
The least number of added coefficient columns needed for an integral compatible form equals the least number of generators of the abelian group
$H=(E\mathbb Z^V+D\mathbb Z^U)/E\mathbb Z^V$.
\end{proposition}

\begin{proof}
The mutable columns of~\eqref{eq:quantum-conventions} give the inclusion. Conversely, suppose $D\mathbb Z^U\subseteq E\mathbb Z^V$. Then $E$ has full row rank. Let $L=(\mathbb Q^U E)\cap\mathbb Z^V$ be the \emph{saturation} of its row lattice. Every element of $L$ has a unique expression $rE$ with $r\in\mathbb Q^U$. Since $rE$ is integral, $r$ takes integer values on $E\mathbb Z^V$ and hence on $D\mathbb Z^U$. Thus $\Lambda(rE,b)=-rD b_U^{\mathsf T}$ defines an integral pairing on $L\times\mathbb Z^V$.
On $L\times L$ it gives $\Lambda(rE,sE)=rB_{U,U}D s^{\mathsf T}$, which is alternating by skew-symmetrizability. Choose an integral complement to the saturated sublattice $L$. Extend the pairing by skew-symmetry, taking it to be zero on the complement paired with itself. The resulting form satisfies~\eqref{eq:quantum-conventions}.

For the second assertion, adjoin columns representing a minimal generating set of $H$. Conversely, if $k$ added columns suffice, their classes in $\mathbb Z^U/E\mathbb Z^V$ generate a subgroup containing $H$. The preimage of $H$ under the resulting surjection from $\mathbb Z^k$ onto this subgroup is free of rank at most $k$, so $H$ has at most $k$ generators.
\end{proof}

Suppose the two factor matrices admit integral compatible forms for the prescribed symmetrizers. In shear coordinates we can subtract a combination of columns from any vector in $D\mathbb Z^U$ to make its $U_1$- and $U_2$-coordinates zero. Thus every class in $H$ has a representative supported on $S_J$. By Proposition~\ref{prop:grading}, the $k$th right coroot functional vanishes on rows at $U_1\sqcup U_2$ and takes the value $c_{ki}$ on the row at $s_i$. It follows that the homomorphism
\[ \mathbb Z^J/C_J^{\mathsf T}\mathbb Z^J\longrightarrow\mathbb Z^U/E\mathbb Z^V,\qquad [z]\longmapsto[(0,z,0)] \]
is well defined and its image contains $H$. The minimal number of added columns is thus at most the minimal number of generators of the Cartan cokernel. Let $e$ be the \emph{exponent} of this Cartan cokernel, the least positive integer that annihilates it. The unextended amalgamation then admits a compatible form for $eD$. In particular, the prescribed symmetrizers suffice when $C_J$ is unimodular.

\subsection{Coefficient extensions in paired charts}

A \emph{coefficient extension} adjoins frozen variables that are invertible in every chart. We choose them so that they do not change the exchanges at $s_i$ in paired $i$-sink charts.

\begin{lemma}\label{lem:classical-coefficient-extension}
There are coefficient extensions of both factors and of $\Sigma_{12}^J$ for which the columns of each extended exchange matrix span the mutable coordinate lattice over $\mathbb Z$. The original symmetrizing integers are unchanged. In paired $i$-sink charts every auxiliary entry in the row at $s_i$ vanishes.
\end{lemma}
\begin{proof}
We modify the coefficient extension of~\cite[Lemma~3.5]{Tensor} to obtain integral generators while keeping every auxiliary entry at $s_i$ zero in paired $i$-sink charts. In each factor adjoin one unit column for each mutable vertex. In the left factor also duplicate the column of each selected vertex $j$ at a new vertex $\bar j$. Choose the new symmetrizing integers divisible by the original ones. Let $Z_a$ index the new variables of factor $a$, and let $\widetilde M_i^a$ denote its extended boundary monomial. At $s_i$ the auxiliary entries are
\[ B_{s_i,Z_1}=-g_t(\widetilde M_i^1)|_{Z_1},\qquad B_{s_i,Z_2}=\operatorname{codeg}_t(\widetilde M_i^2)|_{Z_2}. \]
In the respective $i$-sink charts both monomials involve only the original mutable variables, so these entries vanish. These choices are compatible with mutation. The negative of the left pointed degree and the right codegree follow the frozen row rule, and the added entries are their coordinates in the auxiliary columns. Thus they give the unique extension of the factor columns with the required vanishing, as in the proof of~\cite[Lemma~3.5]{Tensor}. The unit columns suffice for the factors. On the amalgamation, let $x_j$ denote the left coordinate in~\eqref{eq:shear}. The functional $\ell\mapsto x_j-\ell_{\bar j}$ vanishes on the original mutable rows and takes the value $\delta_{ij}$ on the row at $s_i$, since the duplicate column mutates in the same way as the original one. Thus the column lattice contains the unit vectors at the $s_i$. The remaining unit vectors follow by subtracting the $S_J$-coordinates from the added unit columns.
\end{proof}

\begin{corollary}\label{cor:joined-coefficient-extension}
The factors and the amalgamation have compatible quantum forms after adding these invertible coefficients, with the prescribed symmetrizers and unchanged exchanges at $s_i$ in paired $i$-sink charts.
\end{corollary}
\begin{proof}
The column lattice in Lemma~\ref{lem:classical-coefficient-extension} contains $D\mathbb Z^U$, so Proposition~\ref{prop:compatible-lattice} applies to all three extended matrices.
\end{proof}

\subsection{The classical factorization}\label{sec:selected-classical-factorization}

By~\cite[Theorems~3.3 and~4.1]{Tensor}, the classical factorization $P_J$ identifies the tensor product of the two upper cluster algebras with the upper cluster algebra of $\Sigma_{12}^J$. Its restriction
\[ P_J:\operatorname{Mid}(\Sigma_1)\otimes\operatorname{Mid}(\Sigma_2)\xrightarrow{\sim}\operatorname{Mid}(\Sigma_{12}^J) \]
preserves the common exchange grading and intertwines the diagonal raising derivations with the boundary derivations of the gluing. In paired coordinates $P_J$ acts on the second factor by an element of the negative unipotent group over the left fraction field. All nonconstant terms lower right weight. Hence $P_J$ is filtered by right weight, and on the associated graded its inverse sends the class of $\vartheta_\delta$ to $\vartheta_\eta\otimes\vartheta_\epsilon$ for $\Phi_J(\delta)=(\eta,\epsilon)$, by~\eqref{eq:shear}.

Suppose both seeds are skew-symmetric and every frozen vertex has an exact source partner. Choose the nondegenerate polynomial potentials over $\mathbb C$ constructed in~\cite[Theorem~3.4]{QPAmalgamation}. Lemma~3.3 and Proposition~4.3 there give the reachability required in Lemma~5.4. Thus Theorem~5.5 there identifies $P_J$ with substitution of the complementary characters for the right variables on the product field and on the regular middle algebras.

\section{Intrinsic quantum modules and their local lattices}\label{sec:quantum}

\subsection{The global cluster basis and boundary operators}

We fix a seed $\Sigma$ and selected colors $J$ satisfying the hypotheses of Section~\ref{sec:seed-framework}. We choose an integral compatible form, adjoining invertible frozen variables if necessary. Until we take the quotient, we use $\Sigma$ also for the extended seed. For a rational form we use the coefficient ring and local parameter of Section~\ref{sec:compatible-forms}.

First invert all frozen variables. The \emph{common crystal lattice} has a residue basis indexed by the integral tropical points, independent of the chart. Each residue basis vector has a unique bar-invariant lift $L_\delta$ in the intersection of this lattice with the Laurent integral form over $R$. These lifts form the \emph{global cluster basis} of the localized algebra~\cite[Theorem~1.1]{FeiLiu}. It coincides with Qin's common triangular basis~\cite[Theorem~2.8]{FeiLiu}.

In a chart $t$, the pointed expansion of $L_\delta$ is
\begin{equation}\label{eq:global-pointed-expansion}
 L_\delta=X_t^{g_t(\delta)}+
       \sum_{0\ne n\in\mathbb N^{U}}
       c_{g_t(\delta)_{U}}(n)\,
       X_t^{g_t(\delta)-nE_t}.
\end{equation}
The sum is finite. For fixed mutable matrix and symmetrizers, the coefficient $c_{g_t(\delta)_U}(n)\in R$ depends only on the mutable coordinates of $g_t(\delta)$ and the displacement $n$~\cite[Corollary~2.6]{FeiLiu}. Thus adding frozen columns or changing the compatible form leaves these coefficients unchanged.

We now keep the original frozen variables polynomial. The \emph{frozen order} $\nu_f$ at such a vertex $f$ is the least Laurent exponent there. A lift is \emph{regular} if all these orders are nonnegative. Since each $f$ admits a source chart, Corollary~3.4 of~\cite{FeiLiu} gives
\[ \nu_f(L_\delta)=\nu_f(L_\delta|_{v=1})=\nu_f(\vartheta_\delta), \]
where $\vartheta_\delta$ is the classical theta function. By the spanning criterion of~\cite[Theorem~3.5]{FeiLiu}, the regular lifts form an $R$-basis of the quantum upper cluster algebra $\mathcal U_R(\Sigma)$. We call this its \emph{global cluster basis}. Its index set is $\mathcal B(\Sigma)$. We write $\mathcal U_{\mathbb Q(v)}(\Sigma)$ for the scalar extension.

The boundary action in an $i$-sink chart is
\begin{equation}\label{eq:quantum-boundary-sink}
 E_iX^a=[a_i]_{q_i}X^{a+s_i^+},\qquad
 [r]_q=\frac{q^r-q^{-r}}{q-q^{-1}},\qquad q_i=v^{d_i}.
\end{equation}
We use $[0]_q!=1$, $[n]_q!=\prod_{r=1}^n[r]_q$, and
$\binom{n}{k}_q=[n]_q!/([k]_q![n-k]_q!)$ for $0\leq k\leq n$.
We write $E_i^{(n)}=E_i^n/[n]_{q_i}!$ for the $n$th \emph{divided power}. The raising operators $E_i$ satisfy the positive quantum Serre relations~\cite[Theorem~4.3]{FeiLiu}.
For nonnegative integers $r_i$ indexed by the selected colors, the
simultaneous kernel is
\begin{equation}\label{eq:joint-kernel-basis}
 \bigcap_i\ker E_i^{r_i+1}
   =\bigoplus_{\substack{\delta\in\mathcal B(\Sigma)\\
                         \varepsilon_i(\delta)\leq r_i\ \forall i}}
                         \mathbb Q(v)L_\delta.
\end{equation}
Intersecting with the Laurent integral form or the common crystal lattice over $\mathcal A_\infty$ gives the corresponding direct sum over $R$ or $\mathcal A_\infty$, respectively~\cite[Theorem~4.6 and Lemma~4.10]{FeiLiu}. If $r=\varepsilon_i(\delta)$, the maximal nonzero divided power $E_i^{(r)}$ sends $L_\delta$ to the lift of the highest element of its $i$-string with coefficient one.

When we adjoin invertible variables indexed by $Z$, we give them coroot weight zero. Forgetting their exponents preserves the regularity inequalities and sends each raising shift to the original shift. In a sink chart every step of an $i$-string is a translation by this shift. Starting from any lift, we can therefore lift the entire string uniquely, preserving both string lengths~\cite[Lemma~3.6]{Tensor}.

At the highest element of any $i$-string, $\varepsilon_i=0$, so the $i$-coroot weight $\varphi_i-\varepsilon_i$ equals the length of the string. By~\cite[Theorem~8.1]{FeiLiu}, the raising operators and the prescribed coroot weights extend uniquely to an integrable $U_v(\mathfrak g_J)$-action of \emph{type one}. This means that the module decomposes into integral weight spaces, with $K_i$ acting by $q_i^n$ on the space of $i$-coroot weight $n$. For this action the global cluster basis is the upper global basis for the given bar and integral form. The upper crystal lattice at $u=0$ is $\mathcal L_\Sigma=\bigoplus_{\delta\in\mathcal B(\Sigma)}\mathcal A_\infty L_\delta$. For $z\in\mathcal L_\Sigma$, we write $[z]$ for its residue modulo $u\mathcal L_\Sigma$.

When the original seed admits a compatible form, $F_i$ is the source operator at $\sigma(i)$. On a coefficient extension, the exact-pair identity~\eqref{eq:exact-pair} holds after projection to the original coordinates. In a $\sigma(i)$-source chart $t$, write $m_{\sigma(i)}^\star=g_t(M_{\sigma(i)}^\star)$. Then
\begin{equation}\label{eq:quantum-boundary-source}
 F_iX^a=[a_{\sigma(i)}]_{q_i}
              X^{a+m_{\sigma(i)}^\star-\mathbf e_{\sigma(i)}+z_i},
 \qquad z_i\in\mathbb Z^{Z},
\end{equation}
where $z_i$ is the unique auxiliary exponent that restores~\eqref{eq:exact-pair} on the extension~\cite[Theorems~9.1 and~10.3]{FeiLiu}. Thus $F_i$ is the source operator followed by $T_{z_i}$, where $T_zX^a=X^{a+z}$ for an auxiliary exponent $z$. These translations commute with the source operator and permute the lifts by~\eqref{eq:global-pointed-expansion}. Applying~\cite[Theorem~4.6]{FeiLiu} to the source shows that $F_i^{(\varphi_i(\delta))}L_\delta$ is the lift of the lowest element of the $i$-string, with coefficient one.

We write $\widetilde E_i,\widetilde F_i$ for the \emph{upper Kashiwara operators} on a module and for the induced operators on its crystal~\cite[proof of Theorem~8.1]{FeiLiu}. We will use a rank-one calculation valid for any integrable type-one module with upper crystal lattice $\mathcal L$. On a string of highest coroot weight $n$ with highest vector $a$, we use the normalized vectors $F_i^{(j)}a/\binom{n}{j}_{q_i}$ for $0\le j\le n$, where $F_i^{(j)}=F_i^j/[j]_{q_i}!$. The operators $\widetilde E_i$ and $\widetilde F_i$ move one step up and down this string, respectively, and give zero beyond its ends. The projection onto position $j$ is
$P_j=\widetilde F_i^{\,j}(1-\widetilde F_i\widetilde E_i)\widetilde E_i^{\,j}$.
It preserves $\mathcal L$, and $E_iP_j=[j]_{q_i}\widetilde E_i P_j$. For $r\ge1$ and $z\in\mathcal L\cap\ker E_i^{r+1}$ we obtain
\begin{equation}\label{eq:one-step-upper-estimates}
 u^{d_i(r-1)}E_i z=\sum_{j=1}^r u^{d_i(r-1)}[j]_{q_i}\widetilde E_i P_j z
   \equiv\widetilde E_i P_r z\pmod{u\mathcal L}.
\end{equation}
Indeed, $u^{d_i(r-1)}[j]_{q_i}$ has residue zero for $j<r$ and one for $j=r$. For $z=L_\delta$ and $r=\varepsilon_i(\delta)>0$, the kernel condition follows from~\eqref{eq:joint-kernel-basis} and $P_r$ fixes $[L_\delta]$. Thus $u^{d_i(r-1)}E_iL_\delta$ reduces to $[L_{\widetilde E_i\delta}]$. Reversing the strings gives the corresponding assertion for $F_i$ with $r=\varphi_i(\delta)>0$.

Our coproduct is
\begin{equation}\label{eq:coproduct}
 \begin{aligned}
 \Delta(E_i)&=E_i\otimes K_i^{-1}+1\otimes E_i,\\
 \Delta(F_i)&=F_i\otimes1+K_i\otimes F_i,\\
 \Delta(K_i)&=K_i\otimes K_i.
 \end{aligned}
\end{equation}
To compare with the convention of~\cite[\S2.2]{KMPY}, set $q=v^{-1}$ and $t_i=K_i^{-1}$. Interchanging the factors in the coproduct $E_i\mapsto E_i\otimes1+t_i\otimes E_i$, $F_i\mapsto F_i\otimes t_i^{-1}+1\otimes F_i$ gives~\eqref{eq:coproduct}. Thus the upper crystal lattice of the tensor product is the tensor product of the upper crystal lattices over $\mathcal A_\infty$, and its crystal rule has the order in~\eqref{eq:tensor-lengths}. Brundan uses~\eqref{eq:coproduct} at $v=\infty$ in type $A$~\cite[\S3]{BrundanDual}.

Write $U_v^+$ and $U_v^-$ for the subalgebras generated by the $E_i$ and the $F_i$, respectively. For modules $V,W$ with bars $\psi_V,\psi_W$, we use the \emph{tensor product bar}
\[ \Psi_{V,W}=\Theta(\psi_V\otimes\psi_W),\qquad \Theta=\sum_{\beta\in Q_{J,+}}\Theta_\beta,\qquad \Theta_\beta\in (U_v^+)_\beta\otimes(U_v^-)_{-\beta}. \]
The operator $\Theta$ is Lusztig's \emph{quasi-$R$-matrix} in this convention~\cite[\S4.1 and \S27.3]{LusztigQuantum}. In rank one the formula is
\[ \Theta=\sum_{n\ge0}q_i^{n(n-1)/2}\frac{(q_i-q_i^{-1})^n}{[n]_{q_i}!}\,E_i^n\otimes F_i^n. \]
In every rank, $\Theta_0$ is the identity, and every term of positive degree raises the weight on the left and lowers it on the right. The sum is finite on each vector of the integrable finite-type modules considered here. In particular, for bar-invariant $a,b$, the bar $\Psi_{V,W}$ fixes $a\otimes b$ whenever $a$ is highest or $b$ is lowest.

We will repeatedly use \emph{rank-one functoriality}. A weight-preserving map between integrable type-one modules that commutes with $E_i$ also commutes with $F_i$ and the upper Kashiwara operators. Indeed, in a simple rank-one summand take a lowest vector $b$ of weight $-n$. Its image has weight $-n$ and is killed by $E_i^{n+1}$. By rank-one decomposition it lies in the sum of the lowest lines of strings of length $n$. The string formulas now give the assertion on each $E_i^{(j)}b$. For the integral version with finitely generated projective source see~\cite[Lemma~8.2]{FeiLiu}. The same proof works for $\mathfrak{sl}_2$ over any field of characteristic zero.

\subsection{Removing auxiliary coefficients}

A compatible form need not exist on the original exponent lattice. We construct the intrinsic module by identifying the global cluster basis elements that differ only in auxiliary coordinates. If an auxiliary variable is noncentral, its normalized translations still act on the module, although the assignment of the variable to one need not define an algebra homomorphism.

\begin{proposition}\label{prop:intrinsic-quotient}
For fixed selected boundary colors and coroot gradings there is an intrinsic integrable $U_v(\mathfrak g_J)$-module $Q(\Sigma)$ with upper global basis $\{L_\delta:\delta\in\mathcal B(\Sigma)\}$. The action, bar, Laurent integral form and upper crystal lattice in this basis are independent of the coefficient extension and compatible form. If $\Sigma$ itself admits a compatible form, its quantum upper cluster algebra realizes $Q(\Sigma)$.
\end{proposition}

\begin{proof}
Choose a compatible coefficient extension and let $Z$ be the set of
new invertible frozen vertices.  Let $\widetilde M$ be its regular
quantum module.  The projection forgetting auxiliary exponents commutes with tropical
mutation.  In any source chart it preserves the
coordinates at original polynomial frozen vertices.  Consequently
the regular tropical points of the extension are exactly the lifts of the
original regular tropical points, and each fiber is a free translation orbit
of $\mathbb Z^Z$.

For $z\in\mathbb Z^Z$ consider the \emph{normalized translation} $T_zX^a=X^{a+z}$ in a reference chart. On the component of exchange degree $[b]$, it is left multiplication by $v^{-\Lambda(z,b)}X^z$. Since $z$ is supported on frozen vertices, compatibility gives $\Lambda(z,E_{u,*})=0$ for each mutable $u$. The scalar is therefore independent of the representative $b$.

Write $(\delta,a)$ for the lift of $\delta$ with auxiliary exponent $a$ in the reference chart. Formula~\eqref{eq:global-pointed-expansion} gives $T_zL_{(\delta,a)}=L_{(\delta,a+z)}$. Differences in auxiliary exponents are invariant under tropical mutation, so the same translation formula holds in every chart. It follows that $T_z$ commutes with the bar and, by~\eqref{eq:quantum-boundary-sink}, with raising. Since the auxiliary variables have weight zero, rank-one functoriality gives commutation with lowering and with the upper Kashiwara operators.

Define
\begin{equation}\label{eq:intrinsic-translation-quotient}
 Q(\Sigma)=\widetilde M\Big/
       \sum_{z\in\mathbb Z^Z}(T_z-1)\widetilde M.
\end{equation}
On each orbit the quotient map sums the coefficients of a vector in the global cluster basis. Over $\mathbb Q(v)$, $R$, or $\mathcal A_\infty$, its kernel is spanned by differences of translates. Thus the quotient has one basis vector $L_\delta$ per original regular tropical point, with integral form and crystal lattice
\[ Q_R(\Sigma)=\bigoplus_\delta R L_\delta,\qquad \mathcal L_\Sigma=\bigoplus_\delta\mathcal A_\infty L_\delta. \]
The action, bar, and upper Kashiwara operators descend.

The triple consisting of $\mathcal L_\Sigma$, its bar conjugate and $R_{\mathbb Q}\otimes_R Q_R(\Sigma)$ is balanced in the sense of~\cite[\S2.1]{KashiwaraGlobal}. Indeed,
\[ \mathbb Q[u]_{(u)}\cap\mathbb Q[v]_{(v)}\cap\mathbb Q[v^{\pm1}]=\mathbb Q. \]
Thus in the basis $L_\delta$ reduction identifies the intersection of the three forms with $\mathcal L_\Sigma/u\mathcal L_\Sigma$. The $L_\delta$ form the resulting upper global basis.

For a fixed extended exchange matrix, the coefficients in~\eqref{eq:global-pointed-expansion} are independent of the compatible form. Identifying based monomials by their exponents therefore identifies the global cluster bases. This identification preserves the coroot gradings and commutes with raising by~\eqref{eq:quantum-boundary-sink}, hence also with lowering.

To compare two coefficient extensions, take an extension containing
both sets of added columns.  Extend either compatible form by zero
on the additional coordinates.  The new coordinates are central for that form, so the old compatibility equation still holds.
By the pointed expansion, evaluating the new central variables at one
sends each $L_\delta$ to the lift of the projected tropical
point. The regularity inequalities in the source charts are unchanged.
The evaluation commutes with the sink action, and its kernel on the
regular module is precisely the span of translation differences in
the evaluated coordinates.  Both coefficient extensions thus give
the same quotient and the same basis.  The case with
no auxiliary variables proves the final assertion.
\end{proof}

In the algebra calculations below we use the extensions of Corollary~\ref{cor:joined-coefficient-extension}. An identity compatible with normalized translations passes to the quotient~\eqref{eq:intrinsic-translation-quotient}.

\begin{corollary}\label{thm:quantum-general}
In the selected colors the shear $\Phi_J$ identifies the upper crystal of $Q(\Sigma_{12}^J)$ with the tensor product of the upper crystals of the factors. It sends $[L_\delta]$ to $[L_\eta]\otimes[L_\epsilon]$ when $\Phi_J(\delta)=(\eta,\epsilon)$.
\end{corollary}

\begin{proof}
On the coefficient extensions of Corollary~\ref{cor:joined-coefficient-extension}, let the shear send each auxiliary exponent unchanged to its factor. Regularity is unchanged on forgetting these exponents. In paired sink charts the auxiliary entries at $s_i$ vanish by Lemma~\ref{lem:classical-coefficient-extension}, so the exchange and the subsequent raising step introduce no auxiliary powers. Thus the bijection~\eqref{eq:classical-crystal-factorization} and the tensor rule~\eqref{eq:tensor-lengths} lift to the extensions. The quotient preserves each selected string and identifies its translates.
\end{proof}

\subsection{The classical fiber}

We write $Q_1(\Sigma)=\bigoplus_{\delta\in\mathcal B(\Sigma)}\mathcal A_1 L_\delta$ for the lattice at $v=1$. On a compatible coefficient extension, the quantum upper cluster algebra specializes at $v=1$ to the classical upper cluster algebra, with the quantum theta basis specializing to the classical theta basis~\cite[Proposition~4.7]{FeiLiu}. The global cluster basis spans the same integral form. We write $L_\delta^{\mathrm{cl}}$ for the specialization of $L_\delta$.

\begin{proposition}\label{prop:intrinsic-classical-fiber}
There is a canonical identification
\[ Q_1(\Sigma)/(v-1)Q_1(\Sigma) \simeq\operatorname{Mid}(\Sigma)_{\mathbb Q}. \]
The selected quantum action specializes to the classical boundary action. The $L_\delta^{\mathrm{cl}}$ form a \emph{perfect basis} for the selected boundary derivations in the sense of~\cite[Corollary~4.8]{FeiLiu}. In every chart $t$, the element $L_\delta^{\mathrm{cl}}$ is pointed at $g_t(\delta)$.
\end{proposition}

\begin{proof}
On a compatible extension with auxiliary set $Z$, each $T_z$ specializes to multiplication by $x^z$. Thus the relations in~\eqref{eq:intrinsic-translation-quotient} specialize to the ideal generated by the $x_k-1$ for $k\in Z$. Evaluating the auxiliary variables at one sends each classical theta function to the theta function of its projected tropical point~\cite[Lemma~3.6]{Tensor}. All lifts of a regular point form one translation orbit. Since the projected theta functions are linearly independent, the kernel of evaluation is spanned by differences within these orbits, and its image is the regular middle algebra.

The quotient is free in the basis of lifts by Proposition~\ref{prop:intrinsic-quotient}, so specialization gives the same identification. Formula~\eqref{eq:quantum-boundary-sink} specializes to $M_i\partial_{x_i}$, and~\eqref{eq:quantum-boundary-source} gives the partner derivation after evaluation of the auxiliary variables, in agreement with~\cite[Theorem~8.5]{FeiLiu}.

To see that perfection passes to the quotient, take $r=\varepsilon_i(\delta)>0$. By~\cite[Corollary~4.8]{FeiLiu}, the raising derivation on an extended lift gives $r$ times the next basis vector along its string, plus terms of raising length less than $r-1$. Projection preserves these lengths, so the leading coefficient remains $r$. The same argument applies to lowering. Finally,~\eqref{eq:global-pointed-expansion} gives pointedness after projection, with principal coefficients distinguishing the displacements as in Section~\ref{sec:seed-framework}.
\end{proof}

\subsection{Decompositions into simple modules}

A vector is \emph{highest} if all selected $E_i$ kill it, and \emph{lowest} if all selected $F_i$ kill it. For crystal elements we use the corresponding conditions on the Kashiwara operators. In the amalgamation the exchange degree of $E_i$ is the common class $\gamma_i$ of the factor raising shifts in $G_{12}^J$. The degree of $F_i$ is $-\gamma_i$. Indeed, conjugation by a character of the exchange grading group scales $E_i$, so rank-one uniqueness forces the reciprocal scaling of $F_i$. Characters over an algebraic closure distinguish degrees even when the grading group has torsion.

We use the same lattice argument at $u=0$ and at $v=1$. Let $\pi$ be the local parameter $u$ or $v-1$, respectively. Suppose a $\mathbb Q(v)$-linear map $f$ carries a lattice $L$ into a lattice $L'$ over the corresponding local ring. Then
\begin{equation}\label{eq:lattice-injection}
 L/\pi L\longrightarrow L'/\pi L'\ \text{injective}
 \quad\Longrightarrow\quad f^{-1}(L')=L.
\end{equation}
Indeed, for $x\notin L$ choose the least $m>0$ with $\pi^m x\in L$. Its residue is nonzero, while $f(x)\in L'$ would imply $f(\pi^m x)\in\pi L'$. The argument works in arbitrary rank because all expansions are finite.

\begin{lemma}\label{lem:quantum-simple-lattices}
Each of $Q(\Sigma_1),Q(\Sigma_2)$ and $Q(\Sigma_{12}^J)$ decomposes as a direct sum of simple $U_v(\mathfrak g_J)$-modules generated by the highest lifts. The same holds with lowest lifts. In either decomposition the union of the upper global bases of the simple summands, normalized at the chosen generators, is a basis of the upper crystal lattice and of the lattice at $v=1$ over the respective local rings.

The tensor product of the factors admits a decomposition into simple modules with bar-invariant highest generators homogeneous for the exchange grading. The upper crystal lattice is the direct sum of their upper crystal lattices, and the corresponding crystal bases are the connected components of the tensor product crystal. In particular, the isotypic projections preserve the upper crystal lattice and the exchange grading.
\end{lemma}

\begin{proof}
By~\eqref{eq:joint-kernel-basis}, the highest lifts form a basis of the joint kernel of the $E_i$. The same holds after specialization at $v=1$. Indeed, in a finite linear combination let $r$ be the largest raising length in color $i$. If $r>0$, the divided power $E_i^{(r)}$ sends the terms of length $r$ to distinct $i$-highest lifts with coefficient one and kills all other terms. These lifts remain linearly independent after specialization. Thus the classical kernel in color $i$ is spanned by the lifts of raising length zero. Intersecting these kernels gives the highest space. For lowering we can also use the rank-one identity $\ker F_i=\ker E_i^{1-n}$ on the space of $i$-coroot weight $n\leq0$. On positive coroot weights $F_i$ is injective. Thus the lowest lifts give a basis of the lowest space at both parameters. Semisimplicity in finite type~\cite{HK,LusztigQuantum} now gives both decompositions.

For each simple summand, the upper Kashiwara operators generate its normalized upper crystal lattice from the extremal generator. They commute with the inclusion, so this lattice lies in the ambient lattice and its crystal basis maps onto the corresponding connected component. At $v=1$, the upper global basis of the summand spans the same local lattice as the divided-power form. Indeed, the contravariant form relating the lower and upper bases specializes to a nondegenerate form in characteristic zero~\cite{KashiwaraGlobal,LusztigQuantum}. The specialized extremal generators give the classical simple summands. Thus at each parameter the direct sum of the simple lattices lies in the ambient lattice and the inclusion is injective on residues. Equation~\eqref{eq:lattice-injection} gives equality even for infinitely many summands.

For the tensor product it suffices to work at $u=0$. The factor
decompositions give a direct sum of finite-dimensional tensor products
$W$, each stable under the tensor bar. Let $H\subset W_\lambda$ be
the highest space of weight $\lambda$. The intersection $H\cap\mathcal L_W$ is saturated in $W_\lambda\cap\mathcal L_W$ and spans $H$ over $\mathbb Q(v)$. Its reduction therefore embeds in the weight-$\lambda$ residue space and has dimension $\dim H$.
All upper Kashiwara raising operators kill this reduction. In the
crystal basis their joint kernel is spanned by the highest elements,
since distinct nonzero arrows of a fixed color have distinct images.
The finite-type tensor product rule gives exactly $\dim H$ highest
elements of weight $\lambda$~\cite{HK}. Hence $H\cap\mathcal L_W$
reduces onto their span. For each highest crystal element choose a highest lift $h$ in this lattice. Choose $m>0$ so that $u^m\overline h\in u\mathcal L_W$, where the bar is the tensor product bar. Then $(h+u^m\overline h)/(1+u^m)$ is highest, bar-invariant and has the same residue. These new lifts generate the simple summands in $W$. Their normalized upper crystal lattices have the required residues and span $\mathcal L_W$ by the preceding argument.

The chosen generators of the two factors are homogeneous for the exchange grading. Since the simple roots are independent, a weight in $W$ determines its difference $\sum_i n_i\alpha_i$ from the highest total weight uniquely. Its weight space therefore has a single exchange degree, obtained by subtracting $\sum_i n_i\gamma_i$ from the degree of the tensor of highest vectors. Thus every vector chosen in $H$ is homogeneous.
\end{proof}

\subsection{Freezing the joining vertices}

We derive the freezing rule for the global cluster basis from triangular multiplication. In a compatible chart $t$, freeze a set $H\subseteq U$ of mutable vertices. Write $t_H$ for the resulting chart and $T=U\setminus H$. Reddening passes to $t_H$ by~\cite[\S7.2]{FeiLiu}. We invert all frozen variables in both seeds. The quantum torus is unchanged, and the exchange matrix of $t_H$ consists of the rows of $E=E_t$ indexed by $T$.

Write $L_g,L_g^H$ for the lifts of degree $g$ before and after freezing. We claim that the terms of $L_g$ with displacement supported on $T$ sum to $L_g^H$. For such a displacement $n\in\mathbb N^U$ let $\Delta_g(n)$ be the coefficient of $X_t^{g-nE}$ in $L_g-L_g^H$.

For an exponent $b$ with $b_U\ge0$, normalized left multiplication gives~\cite[Proposition~2.7]{FeiLiu}
\[ v^{-\Lambda_t(b,g)}X_t^b L_g=\sum_{r\in\mathbb N^U}p_{b,g}(r)L_{g+b-rE},\qquad p_{b,g}(0)=1,\quad p_{b,g}(r)\in u\mathbb Z[u]\quad(r\ne0). \]
Write $p^H_{b,g}(r)$ for the analogous coefficients after freezing, with $r$ supported on $T$. We prove simultaneously for all $g$ and all such $b$ that
\[ \Delta_g(n)=0,\qquad p_{b,g}(n)=p^H_{b,g}(n). \]
We induct on $|n|=\sum_i n_i$. Both identities hold at $n=0$ by pointedness.

For $n\ne0$, compare the two products at $X_t^{g+b-nE}$. The rows of $E$ are independent, so only $r\le n$ coordinatewise can contribute. For $r\notin\{0,n\}$, the multiplication coefficients agree by induction at $r$, and the coefficients of the lifts of degree $g+b-rE$ agree by induction at $n-r$. The terms $r=0$ and $r=n$ contribute the coefficient in the leading lift and the multiplication coefficient, respectively. By~\eqref{eq:quantum-conventions}, $\Lambda_t(b,nE)=\sum_{i\in T}d_i b_i n_i$. Subtraction therefore gives
\[ u^{\sum_{i\in T}d_i b_i n_i}\Delta_g(n)-\Delta_{g+b}(n)=p_{b,g}(n)-p^H_{b,g}(n)\in u\mathbb Z[u]. \]
Each $\Delta_g(n)$ is bar invariant. Taking $b=\mathbf e_i$ at any vertex outside $T$, including an auxiliary vertex, makes the left side bar invariant and hence zero. Thus $\Delta_g(n)$ depends only on $g_T$. The same argument shows that if $\Delta_g(n)=0$, then $\Delta_{g+b}(n)=0$ for every $b_U\ge0$.

It suffices, therefore, to treat $g_T\le0$. Index the mutable variables of the injective successor $t_H[1]$ so that the $i$th has degree $-\mathbf e_i$ on $T$ in $t_H$~\cite[\S1]{FeiLiu}. Take the based monomial with exponents $-g_i$ on these variables and zero elsewhere. The mutation word from $t_H$ to $t_H[1]$ uses only $T$. Applied to $t$, it gives a chart with the same based monomials, since at each step the two seeds have the same exchange rows on $T$ and the same toric frame. The resulting chart need not be $t[1]$. Thus a based monomial in the common chart has the same Laurent expansion in the two initial charts. A displacement in the frozen seed is precisely an original displacement with zero $H$-coordinates.

The monomial has zero exponents on $H$ in that chart, so it is a cluster monomial in both seeds. Its common degree $h$ in the initial chart satisfies $h_T=g_T$, though $h_H$ may be nonzero. By~\cite[Theorem~2.8]{FeiLiu} it equals both $L_h$ and $L_h^H$. Thus $\Delta_g(n)=\Delta_h(n)=0$. This proves the first identity for all $g$, and the subtraction formula gives the second.

In a paired chart $t$ write $\Phi_t$ for the matrix of the shear~\eqref{eq:shear}, extended by the identity on the auxiliary coordinates of Corollary~\ref{cor:joined-coefficient-extension}. Define a linear map on Laurent polynomials by
\[ \iota_t(X^x\otimes X^y)=X_t^{\Phi_t^{-1}(x,y)}. \]
For a regular point $\eta$ let $\nu_i(\eta)$ denote the order of $L_\eta$ at the frozen variable of color $i$.

\begin{proposition}\label{prop:joining-displacements}
Let $\delta$ be regular and write $\Phi_J(\delta)=(\eta,\epsilon)$. The terms of~\eqref{eq:global-pointed-expansion} for $L_\delta$ with $n|_{S_J}=0$ sum to $\iota_t(L_\eta\otimes L_\epsilon)$. Moreover,
\[ L_\delta=\iota_t(L_\eta\otimes L_\epsilon)\quad\Longleftrightarrow\quad \nu_i(\eta)\ge\varphi_i(\epsilon)\quad(i\in J). \]
The assertions hold whenever each selected Cartan component is finite or affine.
\end{proposition}
\begin{proof}
The gluing admits reddening and the shear identifies its regular points with pairs of regular points by~\cite[Theorems~2.3 and~6.2]{Tensor}. Freezing $S_J$ leaves the direct sum of the two mutable matrices, which admits reddening by concatenation. By the freezing rule above, the terms with $n|_{S_J}=0$ give the lift of the same degree in this seed. The shear fixes the inner mutable coordinates and sends each remaining exchange row to its factor row. The displacement coefficients multiply over connected components by~\cite[Corollary~2.6]{FeiLiu}. This gives the first assertion.

To compare displacements, adjoin the frozen columns $I_U$ in the paired chart, with variables $w_k$, and extend the degree by zero. The coefficients at each displacement are unchanged for the classical theta function and for the lift by~\cite[\S1]{Tensor} and~\cite[Corollary~2.6]{FeiLiu}, respectively. The $w$-exponents are $-n$, so they distinguish all displacements. Each $w_k$ is a sink in this chart. By~\cite[Corollary~3.4]{FeiLiu} the two frozen orders at $w_k$ agree. Their negatives are the respective maxima of $n_k$. Thus no joining displacement occurs in $L_\delta$ precisely when the classical principal lift is independent of the joining coefficients. Proposition~2.16 of~\cite{Tensor} gives the stated inequalities.
\end{proof}

We can also freeze only some joining vertices. For $K\subseteq J$ let $\delta_K=\Phi_K^{-1}(\eta,\epsilon)$ and let $c_K(n)$ be the coefficient of displacement $n$ in $L_{\delta_K}$, including $c_K(0)=1$. In charts built from the same factor charts,
\[ c_K(n)=c_J(\widetilde n),\qquad \widetilde n|_{S_J\setminus S_K}=0,\quad \widetilde n|_{U_1\sqcup S_K\sqcup U_2}=n. \]
Indeed, set $H=S_J\setminus S_K$ and $T=U_1\sqcup S_K\sqcup U_2$. After freezing $H$, the principal matrix and symmetrizers on $T$ agree with those of the $K$-gluing by~\eqref{eq:attachment}. The degrees also agree on $T$ by~\eqref{eq:shear}. In particular, the coordinate at $s_i$ is $x_i-H_i(y)$ in both charts for $i\in K$, where $x,y$ are the degrees of $\eta,\epsilon$. The $K$-gluing admits reddening by~\cite[Theorem~6.2]{Tensor}, so the same holds after freezing $H$. The freezing rule now applies, and coefficient independence in~\eqref{eq:global-pointed-expansion} allows the frozen columns to differ.

\section{The normalized filtered factorization}\label{sec:marked-quantum}

Throughout this section let
\[ M=Q(\Sigma_{12}^J),\qquad N=Q(\Sigma_1)\otimes_{\mathbb Q(v)}Q(\Sigma_2), \qquad \mathcal L_N=\mathcal L_{\Sigma_1} \otimes_{\mathcal A_\infty}\mathcal L_{\Sigma_2}. \]
The upper crystal lattice of $M$ is $\mathcal L_M=\mathcal L_{\Sigma_{12}^J}$. On $N$ we use the coproduct~\eqref{eq:coproduct} and the tensor product bar. We normalize the factorization by prescribing its action on the associated graded space for the filtration by right weight.

\subsection{The left factor and the filtration by right weight}

Let $\jmath\eta=\Phi_J^{-1}(\eta,0)$, where $0$ is the tropical point of the unit in the right factor. In paired coordinates $\jmath$ sends the left frozen coordinate at $i\in J$ to the coordinate at $s_i$ and preserves the other left coordinates.

\begin{proposition}\label{prop:quantum-left-embedding}
There is an injective $U_v(\mathfrak g_J)$-module map
\[ Q(\Sigma_1)\longrightarrow M, \qquad L_\eta\longmapsto L_{\jmath\eta}. \]
The bar, Laurent integral form and upper crystal lattice on its image are induced from $M$. On a compatible coefficient extension, the map is the restriction of the embedding of quantum tori $X^a\mapsto X^{\jmath a}$ for the form induced on the left factor.
\end{proposition}

\begin{proof}
On the extensions of Corollary~\ref{cor:joined-coefficient-extension}, extend $\jmath$ by copying the left auxiliary exponents. Each left exchange row maps to the corresponding glued row, so the restriction of the glued form is compatible. Since $\nu_i(\eta)\ge0=\varphi_i(0)$ for every $i\in J$, Proposition~\ref{prop:joining-displacements} gives $L_{\jmath\eta}=\iota_t(L_\eta\otimes1)$. This is the image of $L_\eta$ under the torus embedding.

For equivariance choose paired $i$-sink charts.  Write a based
left monomial as $X^{a+n\mathbf e_i}$ with $a_i=0$ and $n\geq0$.
After mutation at $s_i$ its image has the quantum-binomial
expansion
\begin{equation}\label{eq:left-embedding-binomial}
 \sum_{k=0}^n\binom nk_{q_i}
 X^{\jmath a-n\mathbf e_{s_i'}+
          k(m_i^1+\mathbf e_{f_i})+(n-k)m_i^2},
\end{equation}
where $m_i^1,m_i^2$ denote the exponents of the two boundary monomials. We used the quantum binomial formula for mutation~\cite[Equation~(4.20)]{BZ}.
In this chart $f_i$ is a sink with boundary monomial $x_{s_i}'$.
Apply \eqref{eq:quantum-boundary-sink} to
\eqref{eq:left-embedding-binomial} and use
$[k]_{q_i}\binom nk_{q_i} =[n]_{q_i}\binom{n-1}{k-1}_{q_i}$.
This gives the image of the left raising operator, with both sides zero for $n=0$. Since every regular left vector has nonnegative exponents at $i$, linearity gives equivariance for raising. The tensor rule gives weight preservation, hence equivariance for lowering by rank-one functoriality. The embedding commutes with auxiliary translations and descends to the intrinsic modules. Its description on the bases of lifts gives the assertions about the bar, integral form and lattice.
\end{proof}

In a paired chart assign to $X^a$ the selected weight of the right component of $\Phi_J(a)$. For a tropical point $\delta$, write
\[ \wt_{\mathrm R}(\delta)=\wt_J^2(\epsilon)\qquad\text{when }\Phi_J(\delta)=(\eta,\epsilon). \]
Here $\wt_J^2$ denotes the weight in the right factor. For each weight $\mu$, we take the Laurent expressions supported in right weights $\leq_J\mu$. This defines the \emph{right-weight filtration}. We filter $N$ in the same way, using its right weight spaces. To allow several incomparable maximal weights, we take sums of these filtration spaces over downward-closed sets. For an element of greatest right weight $\mu$, let $\operatorname{in}_{\mathrm{rt}}$ denote its component of weight $\mu$.

\begin{lemma}\label{lem:quantum-right-symbols}
The right-weight filtration on $M$ is independent of the paired chart. The shear identifies its associated graded space with $N$ graded by right weight. If $\Phi_J(\delta)=(\eta,\epsilon)$, then
\begin{equation}\label{eq:quantum-right-symbol}
 \operatorname{in}_{\mathrm{rt}}L_\delta
                              =L_\eta\otimes L_\epsilon.
\end{equation}
The filtration shifts of $E_i$ and $F_i$ are at most $\alpha_i$
and $0$.  In these respective degrees their induced operators are
$1\otimes E_i$ and $F_i\otimes1$, the same as those of the
coproduct action on $N$.
\end{lemma}

\begin{proof}
Work first on the coefficient extensions of Corollary~\ref{cor:joined-coefficient-extension}, with the shear of Corollary~\ref{thm:quantum-general}. Give the auxiliary variables right weight zero. By Proposition~\ref{prop:grading}, the term of displacement $n$ in~\eqref{eq:global-pointed-expansion} has right weight
$\wt_{\mathrm R}(\delta)-\sum_{i\in J}n_{s_i}\alpha_i$.
By independence of the simple roots the component of greatest right weight consists precisely of the terms with $n|_{S_J}=0$. Proposition~\ref{prop:joining-displacements} identifies their sum with $\iota_t(L_\eta\otimes L_\epsilon)$, proving~\eqref{eq:quantum-right-symbol}.

The formula respects auxiliary translations and hence descends to $M$. In each chart, forgetting the auxiliary exponents of based Laurent monomials gives an injective linear map from the intrinsic module to the space of Laurent polynomials in the original variables. Otherwise we could scale a finite relation among the images of lifts so that its coefficients are regular at $v=1$ and at least one has nonzero residue. Specialization would contradict Proposition~\ref{prop:intrinsic-classical-fiber}. The tensor product of the two chart maps is therefore injective as well.

By~\eqref{eq:classical-crystal-factorization} these initial tensors form a basis of $N$. In a finite linear combination of distinct lifts, the terms of any maximal right weight therefore cannot cancel. The filtration space at $\mu$ is spanned by the $L_\delta$ with $\wt_{\mathrm R}(\delta)\leq_J\mu$, independently of the paired chart.

Consider a mutation at a vertex of $S_J$. The two terms $A,B$ in the expansion of the new variable have right weights differing by a simple root. Suppose $A$ has the greater weight. Since $A$ and $B$ have the same commutation factors with every unchanged variable, replacing $A+B$ by $A$ induces a unimodular change of exponents carrying based monomials to based monomials with coefficient one. This also computes initial terms for negative powers. Indeed, $(A+B)^{-1}=(1+A^{-1}B)^{-1}A^{-1}$ has initial monomial $A^{-1}$ in the completion in decreasing right weights.

Write $(x,y)=\Phi_J(\ell)$ for an arbitrary exponent $\ell$. In paired $i$-sink charts the exchange monomial of greater right weight is $M_i^2$. The initial exponent at $f_i$ in the exchanged chart is $y_i$. Formula~\eqref{eq:quantum-boundary-sink} gives $[y_i]_{q_i}$, and the shift $\mathbf e_{s_i'}-\mathbf e_{f_i}$ becomes the right raising shift. Thus $E_i$ induces $1\otimes E_i$ in degree $\alpha_i$.

For lowering, let $r=\sigma_1(i)$. If $r\in J$, choose a left $r$-source chart and a right $\sigma_2(r)$-source chart, and write $f=f_{\sigma_2(r)}$. The exchange monomial of greater right weight at $s_r$ has the exponents of $M_r^{1,\star}x_f$ on the original vertices. Any auxiliary monomial multiplying it has weight zero. Thus the initial exponent at $f$ after exchange is still
$y_f+\ell_{s_r}=x_r$ by~\eqref{eq:H-boundary-charts}.
If $r\notin J$, the exponent at the left source $p_r$ is already $x_r$.

In either case~\eqref{eq:quantum-boundary-source} gives the coefficient $[x_r]_{q_i}$. The exponent shift after the initial monomial substitution is the same for every monomial. To determine it, including its auxiliary coordinates, apply the formula to the embedded left frozen variable at $r$. Its coefficient is $[1]_{q_i}=1$, and Proposition~\ref{prop:quantum-left-embedding} gives its image under $F_i$ by applying the embedding to the left source monomial with its auxiliary translation. Thus the entire shift is the translated left lowering shift, with zero right component. The induced operator in degree zero is $F_i\otimes1$.
In \eqref{eq:coproduct}, the other terms have respective right
shifts $0$ and $-\alpha_i$, giving the same leading operators.
\end{proof}

\subsection{A cyclic presentation and projection to the highest weight line}

For a dominant weight $\lambda$, write $V(\lambda)$ for the simple module of highest weight $\lambda$, and $\lambda_i=\langle\alpha_i^\vee,\lambda\rangle$ for its $i$-coroot coordinate. For an antidominant weight $\zeta$ use the same convention for $\zeta_i$. We consider $V(\lambda)$ with highest vector $a_+$ and $V(w_0\zeta)$ with lowest vector $b_-$. The tensor product is cyclic on $a_+\otimes b_-$. Its defining relations specify that this generator has weight $\lambda+\zeta$ and satisfies
\begin{equation}\label{eq:highest-lowest-presentation}
 F_i^{\lambda_i+1}(a_+\otimes b_-)=0,
 \qquad
 E_i^{1-\zeta_i}(a_+\otimes b_-)=0
 \quad(i\in J).
\end{equation}
This is Lusztig's cyclic presentation~\cite[Proposition~23.3.6]{LusztigQuantum}. In his convention the first factor has a lowest generator. Reversing the factors and conjugating the coproduct by the bar gives~\eqref{eq:coproduct} without changing the annihilating powers. The same presentation holds at $v=1$.

\begin{lemma}\label{lem:highest-projection}
Let $A$ be an integrable type-one $U_v(\mathfrak g_J)$-module and let $\lambda,\mu$ be dominant. Fix a highest vector $b_+$ of $V(\mu)$. Extracting its coefficient in the right factor identifies the space of highest vectors of weight $\lambda$ for the diagonal action on $A\otimes V(\mu)$ with
\[ \{a\in A_{\lambda-\mu}: E_i^{\mu_i+1}a=0\text{ for every }i\in J\}. \]
The highest vector corresponding to $a$ has component
$a\otimes b_+$ at right weight $\mu$, and all its other
components have strictly lower right weights. If both modules carry upper global bases and $b_+$ belongs to the basis of $V(\mu)$, this projection intertwines the bars and identifies the intersections of the two spaces with their upper crystal lattices.
\end{lemma}

\begin{proof}
We use the right dual $V(\mu)^\vee$, with action $(x\ell)(b)=\ell(S_H^{-1}(x)b)$, where $S_H$ is the antipode. Its evaluation is $V(\mu)\otimes V(\mu)^\vee\to\mathbb Q(v)$, $b\otimes\ell\mapsto\ell(b)$. The resulting adjunction identifies module maps $V(\lambda)\to A\otimes V(\mu)$ with maps $V(\lambda)\otimes V(\mu)^\vee\to A$.
Choose the covector in the dual weight space of weight $-\mu$
whose value on $b_+$ is one. Evaluating a map on the tensor
of the left highest vector with this covector is precisely
projection to the right highest line.

The chosen covector is a lowest vector of weight $-\mu$. By~\eqref{eq:highest-lowest-presentation}, a vector $a$ of weight $\lambda-\mu$ occurs as the projected coefficient precisely when $E_i^{\mu_i+1}a=F_i^{\lambda_i+1}a=0$ for all $i$. The first condition implies the second. Indeed, on an $i$-string at coroot weight $\lambda_i-\mu_i$, the number of lowering steps equals the number of raising steps plus $\lambda_i-\mu_i$. Hence at most $\mu_i$ raising steps imply at most $\lambda_i$ lowering steps. The cyclic presentation also gives uniqueness.
Every other weight of $V(\mu)$ is strictly below $\mu$. The argument
also applies to infinite direct sums since each image is supported on
finitely many simple summands.

For the assertion about the bases, each term of positive root degree in the quasi-$R$-matrix strictly lowers the right weight, so projection commutes with the bars. It carries the tensor product lattice into $\mathcal L_A$. The highest space intersects the tensor product lattice in a saturated submodule. Its reduction therefore embeds in the tensor product crystal space, where it lies in the span of the highest crystal elements. All these elements have right entry $[b_+]$ by the tensor rule. Thus projection is injective on the reduction, and~\eqref{eq:lattice-injection} gives the desired equality of lattices.
\end{proof}

\subsection{Existence and uniqueness}

\begin{theorem}\label{thm:quantum-filtered-rsk}
There is a unique filtered $U_v(\mathfrak g_J)$-module isomorphism
$T:M\longrightarrow N$
whose associated graded map is the shear identification of
Lemma~\ref{lem:quantum-right-symbols}.  If
$\Phi_J(\delta)=(\eta,\epsilon)$, then
\begin{equation}\label{eq:filtered-factorization-expansion}
 TL_\delta
 =L_\eta\otimes L_\epsilon+
   \sum_{\wt_J^2(\epsilon')<_J\wt_J^2(\epsilon)}
       a_{\eta',\epsilon'}(v)\,
                        L_{\eta'}\otimes L_{\epsilon'}.
\end{equation}
The sum is finite, and the inverse has the analogous finite
triangular expansion.  The map preserves the common exchange
grading and intertwines the bars.  It and its inverse preserve
the local lattices at $v=1$, where
$T|_{v=1}=P_J^{-1}$.
\end{theorem}

\begin{proof}
We construct the inverse $S:N\longrightarrow M$. Decompose the
left factor into simple modules generated by highest
lifts and the right factor into simple modules generated by
lowest lifts, using Lemma~\ref{lem:quantum-simple-lattices}.
For one pair let $a_+=L_\eta$, $b_-=L_\epsilon$, with weights
$\lambda$ and $\zeta$. Let
$\delta=\Phi_J^{-1}(\eta,\epsilon)$.

The tensor rule gives $\varphi_i(\delta)=\lambda_i$ and $\varepsilon_i(\delta)=-\zeta_i$. By~\eqref{eq:joint-kernel-basis} and its lowering analogue,
\[ F_i^{\lambda_i+1}L_\delta=0,\qquad E_i^{1-\zeta_i}L_\delta=0. \]
Since $L_\delta$ has weight $\lambda+\zeta$, the presentation~\eqref{eq:highest-lowest-presentation} defines a module map on this tensor product by $a_+\otimes b_-\mapsto L_\delta$.

On the associated graded space of this finite-dimensional tensor product, the raising operators act on the right and the lowering operators on the left. At each right weight $\nu$, choose products of the $E_i$ taking $b_-$ to a basis of that weight space and products of the $F_i$ taking $a_+$ to a basis of the left summand. Apply the raising operators first and the lowering operators second to $a_+\otimes b_-$. The initial components of the resulting vectors are precisely the tensors of the chosen bases. Ordering the right weights by any linear extension of the dominance order gives a triangular change of basis.

By Lemma~\ref{lem:quantum-right-symbols}, the same products applied to $L_\delta$ have the same initial components under the shear identification. Taking the direct sum of the cyclic maps therefore defines a filtered map $S$ whose associated graded map is the inverse shear. This proves injectivity, since every vector has finite support in right weight.

Each cyclic generator and its image have the same exchange degree, so $S$ preserves the exchange grading. The respective bars fix $a_+\otimes b_-$ and $L_\delta$ and are compatible with the bar of the quantum group. Thus $S$ intertwines the bars by cyclicity.

We next prove surjectivity. Let $L_\delta$ be a highest basis vector in $M$ of weight $\lambda$, and write $\Phi_J(\delta)=(\eta,\epsilon)$. By the tensor rule, $\epsilon$ is highest of dominant weight $\mu$ and $\varepsilon_i(\eta)\leq\mu_i$ for every $i$. By~\eqref{eq:joint-kernel-basis} and Lemma~\ref{lem:highest-projection}, there is a highest vector of weight $\lambda$ in $Q(\Sigma_1)\otimes U_v(\mathfrak g_J)L_\epsilon$ with initial component $L_\eta\otimes L_\epsilon$.

Subtract its image under $S$ from $L_\delta$. The difference is highest and has only right weights strictly below $\mu$. By Lemma~\ref{lem:quantum-right-symbols}, its expansion in highest lifts involves only lifts of right weights below $\mu$. Each such weight is dominant by the tensor rule.

There are only finitely many dominant weights below $\mu$.
Indeed, if $\nu=\mu-\sum_i n_i\alpha_i$ is dominant with
$n_i\geq0$, then evaluation on
$\varrho^\vee=\sum_i\omega_i^\vee$ gives
\[ 0\leq\sum_i n_i =\langle\varrho^\vee,\mu-\nu\rangle \leq\langle\varrho^\vee,\mu\rangle. \]
The last inequality holds because $\varrho^\vee$ is a positive
linear combination of simple coroots in finite type.  Induction
in this finite dominance interval shows that every highest lift belongs
to the image of $S$.  Semisimplicity now gives surjectivity on $M$.
Every maximal right weight of a vector in $N$ survives under $S$. Thus the inverse is filtered and induces the shear on associated graded spaces.

For uniqueness, suppose another filtered module map with the same normalization sends $a_+\otimes b_-$ to $L_\delta+z$. All right weights of $z$ are strictly below $\zeta$, and $E_i^{1-\zeta_i}z=0$ for each $i$. If $z\ne0$, choose a maximal right weight $\nu$ of $z$. By Lemma~\ref{lem:quantum-right-symbols}, its component at $\nu$ is killed by $1\otimes E_i^{1-\zeta_i}$. Indeed, any other contribution at weight $\nu+(1-\zeta_i)\alpha_i$ would have to come from a right weight strictly above $\nu$. The rank-one strings then give $\nu_i\geq\zeta_i$ for every $i$. Hence $\nu-\zeta$ is dominant, contradicting $\langle\varrho^\vee,\nu-\zeta\rangle<0$. The maps agree on every cyclic generator and hence everywhere.

Uniqueness also gives equivariance under auxiliary translations.
For auxiliary exponents $z,w$ on the paired extensions of Corollary~\ref{cor:joined-coefficient-extension}, the shear copies their coordinates into the amalgamation. Thus $T_{(z,w)}^{-1}S(T_z\otimes T_w)$ has the same associated graded map as $S$. The translations commute with the selected action, so uniqueness gives $S(T_z\otimes T_w)=T_{(z,w)}S$. In particular the
factorization respects the quotient~\eqref{eq:intrinsic-translation-quotient}.

At $v=1$ each tensor product of simple summands is still cyclic on $a_+^{\mathrm{cl}}\otimes b_-^{\mathrm{cl}}$. Choose products of the raising and lowering operators whose values on this generator form a basis. The corresponding quantum vectors form a basis over $\mathcal A_1$ because the determinant of their coordinate matrix is a unit. Their images under $S$ lie in the lattice at $v=1$ since the boundary operators preserve the integral form. Lemma~\ref{lem:quantum-simple-lattices} therefore gives lattice preservation on the full tensor product.

By Proposition~\ref{prop:intrinsic-classical-fiber} we can compare the maps on regular middle algebras. Specializing the Laurent expressions in Lemma~\ref{lem:quantum-right-symbols} shows that $S|_{v=1}$ acts on initial forms by the inverse shear. By Section~\ref{sec:selected-classical-factorization}, $P_J$ gives the same monomial substitution. This comparison of initial forms does not require the specialized lifts to coincide with theta functions. The map $P_J$ preserves weights and commutes with raising, hence also with lowering by rank-one functoriality. The uniqueness argument over $\mathbb Q$ now gives $S|_{v=1}=P_J$.

Since $P_J$ is injective, \eqref{eq:lattice-injection} at $v=1$ shows that $T=S^{-1}$ also preserves the local lattice. Hence $T|_{v=1}=P_J^{-1}$.
\end{proof}

In particular, the normalization determines the map on every
highest-weight multiplicity space. Regularity at $u=0$ on these spaces
will follow from the comparison of upper lattices.

\section{The upper global basis theorem}\label{sec:main-statement}

We continue under the hypotheses of Section~\ref{sec:seed-framework}. Write $S=T^{-1}$ for the inverse of the map in Theorem~\ref{thm:quantum-filtered-rsk} and $\Psi$ for the tensor product bar on $N$. From the Laurent integral forms of Proposition~\ref{prop:intrinsic-quotient} we obtain
\[ N_R=Q_R(\Sigma_1)\otimes_R Q_R(\Sigma_2),\qquad N_{R_{\mathbb Q}}=R_{\mathbb Q}\otimes_R N_R. \]
If $(\mathcal L_N,\Psi(\mathcal L_N),N_{R_{\mathbb Q}})$ is balanced, reduction identifies the intersection of these three forms with $\mathcal L_N/u\mathcal L_N$. The inverse images of the tensor product crystal basis elements then form the \emph{tensor product upper global basis}.

\Needspace{11\baselineskip}
\begin{theorem}\label{thm:main}
The map $T$ identifies the upper crystal lattices and the Laurent
integral forms. More precisely,
\[ T(\mathcal L_{\Sigma_{12}^J})=\mathcal L_N,\qquad T(Q_R(\Sigma_{12}^J))=N_R. \]
The triple $(\mathcal L_N,\Psi(\mathcal L_N),N_{R_{\mathbb Q}})$ is balanced. For every regular tropical point $\delta$ with
$\Phi_J(\delta)=(\delta_1,\delta_2)$, we have
\begin{equation}\label{eq:main-residue}
 T(L_\delta)\equiv L_{\delta_1}\otimes L_{\delta_2}
                                      \pmod{u\mathcal L_N}.
\end{equation}
Consequently $T(L_\delta)$ is the element of the tensor product
upper global basis indexed by
$[L_{\delta_1}]\otimes[L_{\delta_2}]$.
\end{theorem}

For $J=\varnothing$ the seeds form a disjoint union. In this case the coefficient factorization of~\cite[Corollary~2.6]{FeiLiu} identifies the basis of lifts with the pure tensor basis, and the theorem follows from Proposition~\ref{prop:intrinsic-quotient}. Assume henceforth that $J\ne\varnothing$.

In a fixed chart $t$ we abbreviate $L_\delta$ to $L_y$ when $y=g_t(\delta)$. We first work on compatible coefficient extensions. We denote the two extended factor algebras by $A_1,A_2$ and use $M$ also for the extended algebra of the amalgamation. We pass to the intrinsic modules by taking the quotient by normalized translations. For each dominant $\lambda$ we normalize the upper global basis of $V(\lambda)$ at the chosen highest vector.

By Proposition~\ref{prop:quantum-ordered-product}, $S=T^{-1}$ is an ordered product. We prove in Section~\ref{sec:factor-comparison} that both embeddings preserve lifts. Section~\ref{sec:multiplier-estimates} controls multiplication by right cluster variables. Lemma~\ref{lem:localized-upper-lattices} then compares the two lattices on finite dominance intervals.

\subsection{Ordered multiplication}\label{sec:ordered-multiplication}

On the intrinsic modules define the factor maps by
\[ \iota_1(a)=S(a\otimes1),\qquad \iota_2(b)=S(1\otimes b). \]
The cyclic construction identifies $\iota_1$ with the embedding of Proposition~\ref{prop:quantum-left-embedding} on highest basis vectors, hence on every simple summand of the left factor. Likewise, $\iota_2$ is the unique module map sending each lowest basis vector $L_\epsilon$ to $L_{\Phi_J^{-1}(0,\epsilon)}$. For every weight vector $b$, the initial component of $\iota_2(b)$ under the shear is $1\otimes b$.

\subsubsection{Cross pairings and boundary characters}

Write $j_1,j_2$ for the corresponding maps on compatible coefficient extensions before taking the quotient by translations. Transport the form of the amalgamation to the product of the exponent lattices by the extended shear. It has the form
\[ \widetilde\Lambda((a,b),(a',b'))=\Lambda_1(a,a')+\kappa(a,b')-\kappa(a',b)+\Lambda_2(b,b'). \]
Each exchange row at an original mutable vertex belongs to its factor and pairs to zero with the other factor. Thus the restrictions $\Lambda_1,\Lambda_2$ are compatible forms, and the \emph{cross pairing} $\kappa$ depends only on the exchange degrees $A=[a]$, $B=[b]$. We write $\kappa(A,B)$ for the induced pairing.

In an $i$-sink chart the \emph{boundary character} is $h_i([a])=d_i a_i-\Lambda(s_i^+,a)$. By~\cite[Lemma~4.1]{FeiLiu}, it is a character of the exchange grading group. In any chart $t$ the same formula holds with $s_i^+$ replaced by the pointed degree of the monomial $X^{s_i^+}$ from the sink chart, expanded in $t$. For elements $c,d$ homogeneous in the exchange grading, the multiplication law~\eqref{eq:based-monomial-product} gives
\begin{equation}\label{eq:centered-rule}
 E_i(cd)=v^{h_i(\deg d)}(E_i c)d
                    +v^{-h_i(\deg c)}c(E_i d).
\end{equation}
Indeed, for based monomials with exponents $k,l$ at $i$, this follows from $[k+l]_{q_i}=q_i^l[k]_{q_i}+q_i^{-k}[l]_{q_i}$ after accounting for the multiplication scalar. The identity extends by linearity on each pair of homogeneous components.

We will also need the product rule for maximal divided powers. For nonzero homogeneous $c,d$ in the quantum upper cluster algebra, let $r,t$ be the largest integers with $E_i^{(r)}c\ne0$ and $E_i^{(t)}d\ne0$, respectively. Then the corresponding integer for $cd$ is $r+t$, and
\begin{equation}\label{eq:maximal-product}
 E_i^{(r+t)}(cd)=v^{r h_i(\deg d)-t h_i(\deg c)}(E_i^{(r)}c)(E_i^{(t)}d).
\end{equation}
Indeed, in the divided-power product rule~\cite[(4.4)]{FeiLiu} only the term of bidegree $(r,t)$ survives at order $r+t$. It is nonzero since the quantum torus is a domain. At higher orders every term vanishes. The argument applies in affine type as well.

For the raising degrees $\gamma_i$, the character identity
$h_i(\gamma_j)+h_j(\gamma_i)=-d_i c_{ij}$ follows for $i\ne j$
from the computation in the proof of \cite[Theorem~4.3]{FeiLiu}.
For $i=j$, the $i$th coordinate of $s_i^+$ is $-1$,
so $h_i(\gamma_i)=-d_i$ by alternation.

Write $h_i^a,\gamma_i^a$ for the character and raising degree of factor $a$. In paired $i$-sink charts the shear sends the exchange row at $s_i$ to $(-s_i^{1,+},s_i^{2,+})$, with zero auxiliary coordinates by Lemma~\ref{lem:classical-coefficient-extension}. Pairing this vector with $(a,0)$ and $(0,b)$ of factor degrees $A=[a]$, $B=[b]$ gives
\begin{equation}\label{eq:cross-characters}
 \kappa(A,\gamma_i^2)=h_i^1(A),\qquad
 \kappa(\gamma_i^1,B)
                     =-h_i^2(B)-d_i\wt_i^2(B).
\end{equation}
For the first equality, pairing with $(a,0)$ gives
\[ -\Lambda_1(s_i^{1,+},a)-\kappa(a,s_i^{2,+})=-d_i a_i. \]
Pairing with $(0,b)$ gives
\[ -\kappa(s_i^{1,+},b)+\Lambda_2(s_i^{2,+},b) =d_i H_i(b), \]
because the new mutable coordinate of $\Phi_J^{-1}(0,b)$ is $-H_i(b)$.
Substitution of $H_i(b)=b_i+\wt_i^2(b)$ from
\eqref{eq:H-boundary-charts} yields the second equality.

Let $h_i^{12}$ be the character in the $f_i$-sink chart of the amalgamation. The initial monomial substitution in Lemma~\ref{lem:quantum-right-symbols} preserves the alternating form, sends the raising shift to $(0,s_i^{2,+})$ and identifies the exponent at $f_i$ with $b_i$. Hence
\[ h_i^{12}([(A,B)])=d_i b_i-\widetilde\Lambda((0,s_i^{2,+}),(a,b))=h_i^1(A)+h_i^2(B). \]
In particular the degrees of the images under $j_1,j_2$ satisfy
\begin{equation}\label{eq:embedded-characters}
 h_i^{12}([(A,0)])=h_i^1(A),\qquad
 h_i^{12}([(0,B)])=h_i^2(B).
\end{equation}
Here the brackets denote classes in the quotient of Proposition~\ref{prop:grading} on the compatible extension, before we identify auxiliary translations.

\subsubsection{Prescribed forms on the factors}

We now return to the original seeds. Let $G_a^{\mathbb Q}=G(\Sigma_a)\otimes_{\mathbb Z}\mathbb Q$, and let $W_a\subseteq G_a^{\mathbb Q}$ be spanned by the selected raising degrees. These degrees are independent because their coroot coordinates are the columns of $C_J$.

\begin{proposition}\label{prop:prescribed-factor-forms}
Let $\Lambda_1,\Lambda_2$ be rational compatible forms on the
original factors for the prescribed symmetrizers. They are induced
by a rational compatible form on the $\tau$-amalgamation if and
only if
\[ h_j^1(\gamma_i^1)=h_j^2(\gamma_i^2)\qquad(i,j\in J). \]
When nonempty, the space of extensions is an affine space modeled on the space of bilinear forms on $(G_1^{\mathbb Q}/W_1)\times(G_2^{\mathbb Q}/W_2)$.
\end{proposition}

\begin{proof}
Compatibility implies that the mutable exchange rows of each factor are independent. Modulo their span, the new rows have independent classes $(-\gamma_i^1,\gamma_i^2)$ by Proposition~\ref{prop:grading}. Thus the exchange matrix of the amalgamation has full row rank. Applying Proposition~\ref{prop:compatible-lattice} over $\mathbb Q$ gives a compatible form $\Lambda^0$, with restrictions $\Lambda_a^0$ and cross pairing $\kappa^0$.

We claim that every rational pairing $\kappa$ satisfying~\eqref{eq:cross-characters} gives an extension. Combine $\Lambda_1,\Lambda_2$ with $\kappa$ in shear coordinates and subtract $\Lambda^0$. The difference annihilates the original mutable rows, so it defines an alternating form on $G_1^{\mathbb Q}\oplus G_2^{\mathbb Q}$. Its restrictions are $\Omega_a=\Lambda_a-\Lambda_a^0$, and its cross pairing is $\Delta\kappa=\kappa-\kappa^0$.
Changing the factor form changes $h_i^a$ by
$-\Omega_a(\gamma_i^a,-)$. Subtraction in~\eqref{eq:cross-characters}
therefore gives
\[ \Delta\kappa(A,\gamma_i^2)=-\Omega_1(\gamma_i^1,A),\qquad \Delta\kappa(\gamma_i^1,B)=\Omega_2(\gamma_i^2,B). \]
Thus the difference annihilates each $(-\gamma_i^1,\gamma_i^2)$
as well. By Proposition~\ref{prop:grading} it descends to the exchange
grading of the amalgamation. Adding it to $\Lambda^0$ preserves
compatibility.

It remains to determine when the two prescriptions
in~\eqref{eq:cross-characters} agree on $W_1\times W_2$.
At $(\gamma_i^1,\gamma_j^2)$ they give $h_j^1(\gamma_i^1)$
and $-h_i^2(\gamma_j^2)-d_i c_{ij}=h_j^2(\gamma_i^2)$,
by the character identity above. This proves necessity.
When these values agree, choose a complement to $W_a$ in
each $G_a^{\mathbb Q}$. Only the pairing of the two complements
remains to be chosen, and every choice works by the claim. This also
proves the assertion about the space of extensions.
\end{proof}

Let $\Gamma_a$ be the image of
$G(\Sigma_a)$ in $G_a^{\mathbb Q}$, and write
$\Gamma_a^\vee=\operatorname{Hom}_{\mathbb Z}(\Gamma_a,\mathbb Z)$.
Passing to $\Gamma_a$ removes exactly the torsion, which every rational-valued pairing annihilates. The lattice
$\Gamma_a^J=\Gamma_a\cap W_a$ is the saturation of
$R_a^J=\sum_{i\in J}\mathbb Z\gamma_i^a$ in $\Gamma_a$.
The cross-pairing identities prescribe rational linear maps
$\rho_1:W_1\to(G_2^{\mathbb Q})^\vee$ and
$\rho_2:W_2\to(G_1^{\mathbb Q})^\vee$ by
\[ \rho_1(\gamma_i^1)=-h_i^2-d_i\wt_i^2,\qquad \rho_2(\gamma_i^2)=h_i^1. \]
Here $(G_a^{\mathbb Q})^\vee$ denotes the rational dual. For integral factor forms, each map takes the generators $\gamma_i^a$ to integral characters of the other factor.

\begin{corollary}\label{cor:integral-prescribed-forms}
Two prescribed integral compatible forms on the original factors
extend to an integral compatible form on the amalgamation if and only
if the equalities of Proposition~\ref{prop:prescribed-factor-forms}
hold and
\begin{equation}\label{eq:integral-prescribed-forms}
 \rho_1(\Gamma_1^J)\subseteq\Gamma_2^\vee,\qquad
 \rho_2(\Gamma_2^J)\subseteq\Gamma_1^\vee .
\end{equation}
After fixing one integral extension, all others are obtained by adding
to its mixed pairing an arbitrary integral bilinear form on
$(\Gamma_1/\Gamma_1^J)\times(\Gamma_2/\Gamma_2^J)$.
\end{corollary}

\begin{proof}
The shear is an integral lattice isomorphism. With the factor forms
fixed and integral, the full form is integral exactly when its mixed
pairing $\kappa$ takes integer values on $\Gamma_1\times\Gamma_2$.
Its restrictions to $\Gamma_1^J\times\Gamma_2$ and
$\Gamma_1\times\Gamma_2^J$ are prescribed by $\rho_1$ and
$\rho_2$, respectively. This gives necessity.

For sufficiency, the rational equalities give agreement on
$\Gamma_1^J\times\Gamma_2^J$, and~\eqref{eq:integral-prescribed-forms}
makes both restrictions integral. Each saturated sublattice has an
integral complement. Choose any integral pairing of the two complements
and extend by bilinearity. The resulting $\kappa$ satisfies
\eqref{eq:cross-characters}, so the proof of
Proposition~\ref{prop:prescribed-factor-forms} gives compatibility.
Varying the pairing of the complements gives all extensions.
\end{proof}

Smith normal form makes the divisibility test explicit. Choose a basis $(p_{ak})_k$ of $\Gamma_a^J$ such that $(s_{ak}p_{ak})_k$ is a basis of $R_a^J$ for positive integers $s_{ak}$. For $\{a,b\}=\{1,2\}$, condition~\eqref{eq:integral-prescribed-forms} is equivalent to $\rho_a(s_{ak}p_{ak})\in s_{ak}\Gamma_b^\vee$ for all $a,k$.

More generally, suppose the prescribed rational forms satisfy the criterion of Proposition~\ref{prop:prescribed-factor-forms}. Let $D_0$ be their least common denominator. The smallest denominator $N$ of an extension is the smallest positive multiple of $D_0$ for which $N\rho_a(p_{ak})\in\Gamma_b^\vee$ for all $a,k$. Indeed, the two restrictions are forced, and the pairing on the complements may be taken to be zero.

Let $e$ be the exponent of the Cartan cokernel $\mathbb Z^J/C_J^{\mathsf T}\mathbb Z^J$. Then $N\mid D_0e$. Indeed, $C_J$ and its transpose have the same Smith invariant factors. For $p=\sum_i r_i\gamma_i^a\in\Gamma_a^J$, the coroot coordinates form the integral vector $C_Jr$. Hence $er\in\mathbb Z^J$ and $ep\in R_a^J$. For $b\ne a$, the definition of $\rho_a$ gives $D_0\rho_a(R_a^J)\subseteq\Gamma_b^\vee$, so $D_0e\rho_a(p)$ is integral. In particular, a unimodular $C_J$ requires no denominator beyond that of the prescribed forms.

\subsubsection{The product formula}

A crystal element is \emph{extremal} if its weight lies in the Weyl group orbit of the highest weight of its connected $J$-component.

\begin{proposition}\label{prop:quantum-ordered-product}
Suppose the original seed of the amalgamation admits a compatible form, and use its restrictions in shear coordinates on the factors. For homogeneous elements $a,b$ of exchange degrees $A,B$, respectively, we have
\begin{equation}\label{eq:ordered}
 S(a\otimes b)=v^{-\kappa(A,B)}\iota_1(a)\iota_2(b).
\end{equation}
In general, the translation class of the same normalized product on compatible coefficient extensions is $S(a\otimes b)$, independently of the chosen lifts.

If $\eta$ is highest and $\epsilon$ is extremal, or $\eta$ is
extremal and $\epsilon$ is lowest, then
\begin{equation}\label{eq:extremal-ordered-product}
 S(L_\eta\otimes L_\epsilon)
                              =L_{\Phi_J^{-1}(\eta,\epsilon)}.
\end{equation}
\end{proposition}

\begin{proof}
We work on the coefficient extensions of Corollary~\ref{cor:joined-coefficient-extension}, allowing the empty extension when the given forms already satisfy its conditions. By Theorem~\ref{thm:quantum-filtered-rsk}, $j_1(a)$ and $j_2(b)$ have exchange degrees $[(A,0)]$ and $[(0,B)]$ and initial components $a\otimes1$ and $1\otimes b$, respectively.

Define $m(a,b)=v^{-\kappa(A,B)}j_1(a)j_2(b)$ for homogeneous $a,b$ and extend bilinearly.
Substitute \eqref{eq:embedded-characters} into the product rule
\eqref{eq:centered-rule}.  The coefficient of $m(E_i a,b)$
has exponent
$h_i^2(B)+\kappa(\gamma_i^1,B)=-d_i\wt_i^2(B)$, and the
coefficient of $m(a,E_i b)$ has exponent
$-h_i^1(A)+\kappa(A,\gamma_i^2)=0$.
Thus
\[ E_i m(a,b) =q_i^{-\wt_i^2(b)}m(E_i a,b)+m(a,E_i b). \]
This is the coproduct action.  The product preserves total
weights, so rank-one functoriality gives equivariance for $F_i$
as well.

On the associated graded space the scalar $v^{\kappa(A,B)}$ from the product cancels the normalization in $m$. Thus $m$ induces the inverse shear. By uniqueness in Theorem~\ref{thm:quantum-filtered-rsk}, $m=S$.

Since $m=S$ on the coefficient extension, the translation identity in the proof of Theorem~\ref{thm:quantum-filtered-rsk} gives
$m(T_z a,T_w b)=T_{(z,w)}m(a,b)$.
Thus the class of the normalized product is independent of the lifts.

For~\eqref{eq:extremal-ordered-product}, suppose first that $\eta$ is highest. The equality holds for the lowest element of the component of $\epsilon$ by the cyclic definition of $S$. Choose a shortest word of simple reflections carrying the lowest weight to the weight of $\epsilon$. Each step then acts by a maximal raising divided power. They act only on the right, since the left vector is highest. By the tensor rule the corresponding strings in the amalgamation have the same raising lengths. Each maximal divided power takes one lift to the next extremal lift with coefficient one. This proves the assertion. If $\epsilon$ is lowest, start with the highest element of the component of $\eta$ and apply maximal lowering divided powers on the left. The same argument uses~\eqref{eq:quantum-boundary-source} and the translation quotient.
\end{proof}

Applying the tensor bar to \eqref{eq:ordered} gives the product in the opposite order.

\begin{lemma}\label{prop:quasi-r-crossing}
For homogeneous $c\in A_1$ and $b\in A_2$ of exchange degrees
$C,B$, respectively, the factor embeddings satisfy
\begin{equation}\label{eq:quasi-r-crossing}
 j_2(b)j_1(c)
   =v^{-\kappa(C,B)}S\bigl(\Theta(c\otimes b)\bigr).
\end{equation}
Each nonconstant component of $\Theta$ raises the first-factor
weight and lowers the second-factor weight by the same positive
root combination.
\end{lemma}
\begin{proof}
The embeddings commute with the bars, and the bar of the amalgamated
algebra reverses multiplication. Ordered multiplication therefore gives
\[ S\bigl(\Theta(c\otimes b)\bigr) =\overline{S(\bar c\otimes\bar b)} =v^{\kappa(C,B)}j_2(b)j_1(c). \]
The weight assertion follows from
$\Theta_\beta\in(U_v^+)_\beta\otimes(U_v^-)_{-\beta}$.
\end{proof}

\section{Factor embeddings and coevaluation}\label{sec:factor-comparison}

We prove that the right embedding preserves lifts. Coevaluation controls its Laurent expansion in a paired chart. We then use the successor chart to prove integrality.

\subsection{Multiplication twists and extremal vectors}\label{sec:twists}

On a compatible coefficient extension, let $\Gamma$ be the exchange grading group and set $G=\Gamma\otimes_{\mathbb Z}\mathbb Q$. We use the same notation for an exchange degree and its image in $G$. For $i\in J$ write $\gamma_i$ for the degree of $E_i$, $h_i$ for the boundary character in~\eqref{eq:centered-rule}, and $\wt_i$ for the $i$th coroot coordinate. Set
$h_i^*=h_i+d_i\wt_i$. Since $\wt_i(\gamma_j)=c_{ij}$, the
character identity of Section~\ref{sec:ordered-multiplication} gives
\begin{equation}\label{eq:tw1}
 h_i^*(\gamma_j)=-h_j(\gamma_i)\qquad(i,j\in J).
\end{equation}
For $\beta=\sum_i n_i\alpha_i$,
we use $\gamma_\beta=\sum_i n_i\gamma_i$, $h_\beta=\sum_i n_i h_i$,
and $h_\beta^*=\sum_i n_i h_i^*$.

\begin{lemma}\label{lem:multiplication-twist}
There is a rational bilinear form $\eta:G\times G\to\mathbb Q$ satisfying
\begin{equation}\label{eq:tw2}
 \eta(\gamma_i,B)=h_i^*(B),\qquad \eta(A,\gamma_i)=-h_i(A).
\end{equation}
\end{lemma}
\begin{proof}
The $\gamma_i$ are independent, since their coroot weights are the columns of
the nonsingular Cartan matrix. The two prescriptions agree on their span by
\eqref{eq:tw1}. Choose a complement to the span of the $\gamma_i$ and let $\eta$ vanish on pairs of vectors in this complement. Since $\Gamma$ is finitely generated, the values of $\eta$ on $\Gamma\times\Gamma$ have a common denominator $m$. We take the scalars $v^{\eta(A,B)}$ in $\mathbb Q(v^{1/m})$.
\end{proof}

For homogeneous $a,b$ of exchange degrees $A,B$, define the \emph{twisted multiplication} by $a\star_\eta b=v^{\eta(A,B)}ab$ and extend by linearity. Bilinearity of $\eta$ gives associativity. Equations~\eqref{eq:centered-rule} and~\eqref{eq:tw2} show that it intertwines $E_i$ with the coproduct~\eqref{eq:coproduct}. Indeed,
\[ \eta(A+\gamma_i,B)-d_i\wt_i(B)=\eta(A,B)+h_i(B),\qquad \eta(A,B+\gamma_i)=\eta(A,B)-h_i(A). \]
Since the product preserves total weight, rank-one functoriality gives equivariance for $F_i$ as well. Removing the twist gives
\[ F_i(ab)=v^{-h_i^*(B)}(F_i a)b+v^{h_i^*(A)}a(F_i b). \]

To bound the Laurent supports of $E_i a$ and $F_i a$, we introduce the \emph{boundary multipliers} $R_i=X^{s_i^+}$ in an $i$-sink chart and $S_i=X^{s_i^-}$ in a source chart at $k=\sigma(i)$, where $s_i^-$ includes the auxiliary translation in~\eqref{eq:quantum-boundary-source}. The translated exact-pair identity gives $[s_i^-]=-\gamma_i$. For a source-chart exponent $m$ we have
\begin{equation}\label{eq:source-character}
 h_i^*([m])=d_i m_k+\Lambda(s_i^-,m).
\end{equation}
Indeed, in the notation of~\cite[(9.2)]{FeiLiu}, the source character $h_k^\star([m])=d_i m_k+\Lambda(m_k^\star-\mathbf e_k,m)$ acquires the correction $\Lambda(z_i,-)$ from the auxiliary translation. Thus $h_i^*=h_i+d_i\wt_i=h_k^\star+\Lambda(z_i,-)$, which gives~\eqref{eq:source-character} since $s_i^-=m_k^\star-\mathbf e_k+z_i$.

Evaluating on based monomials in the respective charts now gives
\begin{equation}\label{eq:boundary-commutators}
\begin{aligned}
 (q_i-q_i^{-1})E_i a&=v^{h_i(A)}R_i a-v^{-h_i(A)}aR_i,\\
 (q_i-q_i^{-1})F_i a&=v^{h_i^*(A)}aS_i-v^{-h_i^*(A)}S_i a.
\end{aligned}
\end{equation}
Both multipliers are Laurent polynomials in every chart after inverting frozen variables. Write $\operatorname{supp}_t(a)$ for the set of Laurent exponents of $a$ in a chart $t$. Since multiplication of based monomials adds exponents, we obtain
\begin{equation}\label{eq:boundary-supports}
\begin{aligned}
 \operatorname{supp}_t(E_i a)&\subseteq\operatorname{supp}_t(R_i)+\operatorname{supp}_t(a),\\
 \operatorname{supp}_t(F_i a)&\subseteq\operatorname{supp}_t(S_i)+\operatorname{supp}_t(a).
\end{aligned}
\end{equation}

Some of the maps used below commute with all raising operators but need not commute with the Kashiwara operators. To check that such a map preserves the upper crystal lattice, we will test one lift of each lowest crystal element.

\begin{lemma}\label{lem:one-sided-lattice}
Let $V$ and $M$ be integrable type-one modules of finite Cartan type with upper crystal bases, and suppose $V$ is finite dimensional. For each lowest crystal element of $V$, choose a weight vector in $\mathcal L_V$ lifting it. Let $f:V\to M$ be a linear map commuting with all $E_i$.

If $f$ sends the chosen lifts into $\mathcal L_M$, then $f(\mathcal L_V)\subseteq\mathcal L_M$. If each image also reduces to a crystal basis element or zero, the induced map on residues sends every crystal basis element to a crystal basis element or zero. For a map commuting with all $F_i$, the same conclusions hold if we test lifts of the highest crystal elements.
\end{lemma}

\begin{proof}
We argue by induction on the weights of $V$ in dominance order. At weight $\lambda$ we use the chosen lifts for the lowest crystal elements. For any other crystal element $b$ of this weight, choose $i$ with $b_0=\widetilde F_i b\ne\nullcr$. Let $r=\varepsilon_i(b_0)$ and apply $P_r$ to a weight vector lifting $b_0$ in $\mathcal L_V$. The resulting vector $w$ still lifts $b_0$, and $E_i^{r+1}w=0$. By~\eqref{eq:one-step-upper-estimates}, $u^{d_i(r-1)}E_iw$ lifts $b$.

Since $w$ has weight $\lambda-\alpha_i$, induction gives $f(w)\in\mathcal L_M$. Also $E_i^{r+1}f(w)=f(E_i^{r+1}w)=0$. The same congruence in $M$ shows that the image of our lift of $b$ lies in $\mathcal L_M$ and reduces to $\widetilde E_i P_r[f(w)]$. This is a crystal basis element or zero under the additional residue hypothesis. The lifts just constructed form a basis of $\mathcal L_V\cap V_\lambda$ by reduction modulo $u$, completing the induction. For lowering, reverse the strings and the weight order.
\end{proof}

\begin{corollary}\label{lem:extremal-fiber}
Let $V$ be a finite-dimensional simple module with lowest vector $v_-$ in its upper global basis, and let $W,M$ be integrable type-one modules with upper crystal bases. If $f:V\otimes W\to M$ commutes with every $E_i$, then
\[ f(v_-\otimes\mathcal L_W)\subseteq\mathcal L_M \quad\Longrightarrow\quad f(\mathcal L_V\otimes\mathcal L_W)\subseteq\mathcal L_M. \]
For maps commuting with all $F_i$, the corresponding test uses the highest vector of a simple right factor.
\end{corollary}

\begin{proof}
The tensor rule forces the first factor of every lowest crystal element to be $[v_-]$. For finite-dimensional $W$, Lemma~\ref{lem:one-sided-lattice} therefore applies with pure tensor lifts.

For arbitrary $W$, let $W'\subseteq W$ be a finite-dimensional submodule and set $\mathcal L' = W'\cap\mathcal L_W$. By saturation its reduction embeds in $\mathcal L_W/u\mathcal L_W$. The reduction of $\mathcal L_V\otimes\mathcal L'$ is stable under the Kashiwara operators. On the ambient tensor crystal, the projections $\widetilde E_i\widetilde F_i$ and the string projections $P_j$ of all colors are diagonal in the crystal basis. Their restrictions thus admit a simultaneous eigenbasis of weight vectors.

An eigenvector killed by all $\widetilde E_i\widetilde F_i$ is supported on lowest pairs, so it lifts to $v_-\otimes\mathcal L'$. Indeed, projection to the lowest weight of $V$ preserves $\mathcal L_V\otimes\mathcal L'$. For any other eigenvector $b$, choose $i$ with $\widetilde E_i\widetilde F_i b=b$. All pairs in its support have the same position $j$ on their $i$-strings. The induction in Lemma~\ref{lem:one-sided-lattice} applies with $b_0=\widetilde F_i b$ and $r=j+1$, since it uses the inclusion at the lower weight for every lift of $b_0$. This proves the inclusion on $V\otimes W'$. Finite-dimensional submodules exhaust $W$ by integrability in finite type. For the highest-vector assertion we reverse the factors and interchange raising and lowering.
\end{proof}

\subsection{The right factor map and coevaluation}\label{sec:embeddings}

We work on the coefficient extensions of Corollary~\ref{cor:joined-coefficient-extension}, or on the original seeds if the amalgamation admits a compatible form. We use the induced forms on both factors and the inverse filtered isomorphism $S$ of Proposition~\ref{prop:quantum-ordered-product}. We write $\mathcal L_{A_1},\mathcal L_{A_2}$ for the factor upper crystal lattices. For a paired chart $t$ write $\Phi_t$ for the shear~\eqref{eq:shear} in that chart, including the auxiliary coordinates whenever present.

\begin{lemma}\label{lem:no-positive-cone-submodule}
Let $A$ and $B$ be integrable type-one modules for a finite-type
quantum group. No nonzero submodule of $A\otimes B$ is supported,
with respect to the weights of its first factor, in
$Q_{J,+}\setminus\{0\}$.
\end{lemma}
\begin{proof}
Suppose such a submodule exists. Every vector generates a finite-dimensional submodule by integrability in finite type~\cite{HK}. Choose a nonzero lowest weight vector $z$ in the given submodule. Write $z_\eta$ for its component of weight $\eta$ in the first factor, and choose $\eta$ of minimal height with $z_\eta\ne0$. Projecting $\Delta(F_i)z=0$ onto first-factor weight $\eta-\alpha_i$ gives $(F_i\otimes1)z_\eta=0$, since by minimality
no summand of $z$ has first weight $\eta-\alpha_i$. This holds for all
$i$, so $\eta$ is antidominant. Write
$\eta=\sum_i n_i\alpha_i$ with $n_i\geq0$, not all zero. Then
$(\eta,\eta)=\sum_i n_i d_i\langle\alpha_i^\vee,\eta\rangle\leq0$,
contradicting positive definiteness.
\end{proof}

\begin{proposition}\label{prop:right-factor-algebra}
The right factor map
$j_2(b)=S(1\otimes b)$
is an algebra embedding.
\end{proposition}
\begin{proof}
For homogeneous $a,b\in A_2$ of exchange degrees $A,B$, let $D(a\otimes b)=v^{\eta(A,B)}a\otimes b$ and extend linearly. In the conjugated tensor product action $D\Delta(-)D^{-1}$ on $A_2\otimes A_2$, we have
\[ E_i(a\otimes b)=v^{h_i^2(B)}E_i a\otimes b+v^{-h_i^2(A)}a\otimes E_i b. \]
Ordinary multiplication intertwines this action by Section~\ref{sec:twists}.
Consider the two maps to the amalgamation
\[ f(a\otimes b)=j_2(ab),\qquad g(a\otimes b)=j_2(a)j_2(b). \]
The first map intertwines the action because $j_2$ is equivariant.
For the second, the character of the amalgamation restricts to $h_i^2$ on the image of $j_2$ by~\eqref{eq:embedded-characters}. Thus~\eqref{eq:centered-rule} gives the same raising action for $g$. Since $g$ preserves weights, rank-one functoriality gives equivariance for lowering as well.

At right weight $\wt(a)+\wt(b)$ both maps have initial component $1\otimes ab$. For $g$ this follows from multiplicativity of the filtration and the restriction of the compatible form to the right factor. All remaining terms have strictly lower right weight.

The module map $T(f-g)$ preserves total weight and strictly lowers
right weight. Thus its image has first-factor weights in
$Q_{J,+}\setminus\{0\}$ and vanishes by
Lemma~\ref{lem:no-positive-cone-submodule}. Therefore $f=g$,
and injectivity of $j_2$ follows from that of $S$.
\end{proof}

\subsubsection{Coevaluation and a frozen monomial}

Let $\widetilde M_i^a$ be the boundary monomial on the compatible extension of factor $a$, and write $S_i^a$ for the corresponding lowering multiplier in~\eqref{eq:boundary-commutators}. In an $i$-sink chart the raising shift is $s_i^{a,+}=g_t(\widetilde M_i^a)-\mathbf e_i$. The pointed degree of $S_i^a$ in any chart is
\begin{equation}\label{eq:cn13}
 g_t(S_i^a)=\mathbf e_i-\operatorname{codeg}_t(\widetilde M_i^a).
\end{equation}
To see this, compute in an $i$-sink chart, where the corrected exact-pair identity gives $g_t(S_i^a)=-s_i^{a,+}$. Under mutable mutation, negation interchanges the rules for degree and codegree, and translation by $\mathbf e_i$ commutes with both rules~\cite[Proposition~4.4 and Theorem~10.3]{FeiLiu}. This proves~\eqref{eq:cn13} in every chart. In particular, lowering has exchange degree $-\gamma_i^a$ even before we take translation classes. At a new mutable vertex the shear satisfies
\begin{equation}\label{eq:cn14}
 \Phi_t(E_{s_i,*})=
 \bigl(-g_t(\widetilde M_i^1)+\mathbf e_i,\,-g_t(S_i^2)\bigr).
\end{equation}
Indeed, \eqref{eq:attachment} gives the original coordinates. The left
auxiliary coordinates are those of $-g_t(\widetilde M_i^1)$ and the right
ones are those of $\operatorname{codeg}_t(\widetilde M_i^2)$ by
Lemma~\ref{lem:classical-coefficient-extension}. The string-length forms $H_j$ vanish on auxiliary exponents, so
the shear leaves these coordinates unchanged. Equation~\eqref{eq:cn13}
gives the stated right degree. In paired $i$-sink charts this pair
is $(-s_i^{1,+},s_i^{2,+})$, as in~\eqref{eq:cross-characters}.

Let $Y\in A_2$ be a nonzero bar-invariant element of exchange degree $B_0$. For $i\in J$ let $n_i=\max\{r:F_i^rY\ne0\}$ and $\nu=\sum_i n_i\omega_i$. Set $p=\sum_i n_i\mathbf e_i$ in the left factor and $X=X^p$. We normalize the highest and lowest vectors of the simple modules below by their upper global bases.
There is a unique linear map $f_+:V(-w_0\nu)\to A_1$ commuting with
the $E_i$ and sending the lowest vector $v_{-\nu}$ to $X$. Likewise,
there is a unique map $f_-:V(\nu)\to A_2$ commuting with the $F_i$
and sending the highest vector $v_\nu$ to $Y$. The defining relations
over the two halves of the quantum group are $E_i^{n_i+1}v_{-\nu}=0$
and $F_i^{n_i+1}v_\nu=0$~\cite[Chapter~3]{LusztigQuantum}. The
sink formulas give $E_i^{n_i+1}X=0$, and the definition of $n_i$
gives $F_i^{n_i+1}Y=0$. Each map commutes with bar and shifts
weights by a constant.

The \emph{coevaluation vector} $c_\nu$ is the invariant in $V(-w_0\nu)\otimes V(\nu)$ whose component of right weight $\nu$ is $v_{-\nu}\otimes v_\nu$. It exists and is unique by Lemma~\ref{lem:highest-projection} at total weight zero, which identifies the invariant line with the lowest weight line on the left. The projection preserves the upper lattices and intertwines the bars, so $c_\nu$ is bar-invariant with residue $[v_{-\nu}]\otimes[v_\nu]$.
In particular its terms of lower right weight have coefficients in
$u\mathcal A_\infty$ in the pure tensor basis formed from the factor
upper global bases. Define
$H_Y=(f_+\otimes f_-)c_\nu$ and $Z_Y=S(H_Y)$.
Since the tensor bar is defined by raising on the left and lowering
on the right, $f_+\otimes f_-$ commutes with it and $H_Y$ is bar-invariant.

\begin{lemma}\label{lem:coevaluation-character}
For every exchange-homogeneous $c\in A_1$ of degree $C$,
\begin{equation}\label{eq:cn10}
 Z_Y j_1(c)=\chi(C)j_1(c)Z_Y,\qquad
 \chi(C)=v^{2\Lambda_1(p,C)-2\kappa(C,B_0)} .
\end{equation}
The pairing $\Lambda_1(p,C)$ is independent of the representative of
$C$ because $p$ is supported on frozen vertices.
\end{lemma}
\begin{proof}
First work in $A_1\otimes V(\nu)$ and let $H=(f_+\otimes\mathrm{id})c_\nu$.
The $K_i^{-1}$ in $\Delta E_i$ acts on the right factor, so
$f_+\otimes\mathrm{id}$ commutes with $\Delta E_i$. Thus $H$ is highest.
It is fixed by the tensor bar $\Psi$ and has component
$X\otimes v_\nu$ at right weight $\nu$.

Assign a vector $b\in V(\nu)$ of weight $m=\nu-\beta$ the exchange degree
$B=B_0-\gamma_\beta^2$, which is the degree of $f_-(b)$ whenever that
image is nonzero. Its $K_i$-eigenvalue is $v^{d_i m_i}$, with
$m_i=\langle\alpha_i^\vee,m\rangle$. On a homogeneous tensor
$z=a\otimes b$ with $A=\deg a$ define
\[
\begin{aligned}
 \mathsf L_c z&=v^{\kappa(C,B)}ca\otimes b,&
 \mathsf R_c&=\Psi\mathsf L_{\bar c}\Psi,\\
 t_i(z)&=h_i^1(A)-\kappa(\gamma_i^1,B)-d_i m_i.
\end{aligned}
\]
The exponent $t_i$ is the same for every term of $\Psi z$.
Indeed, raising on the left by $\alpha_j$ and lowering on the right by
$\alpha_j$ changes it by
$h_i^1(\gamma_j^1)+h_j^1(\gamma_i^1)+d_i c_{ij}=0$,
by~\eqref{eq:cross-characters} and~\eqref{eq:tw1}. The coevaluation
vector has total weight zero, so every component of $H$ has the
same exponent $t_i(H)$.

Applying~\eqref{eq:centered-rule} to $ca$ and using $\kappa(C,\gamma_i^2)=h_i^1(C)$ gives the first identity below. Conjugation by $\Psi$ gives the second.
\[
 \begin{aligned}
 E_i\mathsf L_c z
   &=v^{-h_i^1(C)}\mathsf L_c E_i z
           +v^{t_i(z)}\mathsf L_{E_i c}z,\\
 E_i\mathsf R_c z
   &=v^{h_i^1(C)}\mathsf R_c E_i z
           +v^{-t_i(z)}\mathsf R_{E_i c}z .
 \end{aligned}
\]
Indeed, when $E_i$ acts on $c$, dividing by the scalar in $\mathsf L_{E_i c}z$ leaves $v^{h_i^1(A)-d_i m_i-\kappa(\gamma_i^1,B)}=v^{t_i(z)}$.

For homogeneous $c$, define $D(c)=\mathsf R_cH-\chi(C)\mathsf L_cH$
and extend $D$ linearly to $A_1$. Its component of right weight
$\nu$ vanishes because $Xc=v^{2\Lambda_1(p,C)}cX$. In a left $i$-sink chart,
$p_i=n_i=\nu_i$ gives
$\Lambda_1(p,\gamma_i^1)=h_i^1(p)-d_i\nu_i$. Therefore
$\chi(C+\gamma_i^1)=v^{2t_i(H)}\chi(C)$. Since $E_iH=0$, the two
identities above give $E_iD(c)=v^{-t_i(H)}D(E_i c)$. Thus the image of $D$ is stable under raising. If it were nonzero, local finiteness would give a nonzero vector in it killed by all $E_i$. The projection of this vector onto $A_1\otimes v_\nu$ would vanish, contrary to Lemma~\ref{lem:highest-projection}. Hence $\mathsf R_cH=\chi(C)\mathsf L_cH$.

The map $\mathrm{id}\otimes f_-$ preserves the assigned exchange degrees
and commutes with the tensor bar. It therefore gives the corresponding relation on $H_Y$. Under $S$,
$\mathsf L_c$ becomes left multiplication by $j_1(c)$ by ordered
multiplication. Conjugating by bar gives right multiplication by
$j_1(c)$ for $\mathsf R_c$, proving~\eqref{eq:cn10}.
\end{proof}

\begin{proposition}\label{prop:coevaluation-lift}
For every paired chart $t$ we have
\begin{equation}\label{eq:cn1}
 Z_Y=S(H_Y)=\iota_t(X\otimes Y).
\end{equation}
If $Y=L_y$ is a global cluster basis element of pointed degree $y$ in $t$,
then $n_i=\varphi_i(y)$ and $Z_Y=L_{\Phi_t^{-1}(p,y)}$. Its image
$T(Z_Y)$ belongs to $\mathcal L_N$ with residue $[X]\otimes[Y]$.
These identities for lifts also hold in the intrinsic
modules. If $Y$ is a right cluster monomial in $t$, then $Z_Y$ is
the monomial in the corresponding right chart variables of the amalgamation.
\end{proposition}
\begin{proof}
Choose a Laurent exponent $y$ of $Y$ in $t$ and set $g=\Phi_t^{-1}(p,y)$. For a left chart variable $X_k$ with ambient exponent $\mathbf e_k$, the scalar in~\eqref{eq:cn10} is $v^{2\Lambda(g,\mathbf e_k)}$ by the definition of the transported form.
All exponents of $Z_Y$ have the exchange degree of $g$. Indeed, each
coevaluation term raised by $\beta$ on the left and lowered by $\beta$
on the right has this degree by Proposition~\ref{prop:grading}.
Write such an exponent as $g+rE$ with $r$ integral and indexed by
the mutable vertices. Comparing the scalars for commutation with
$X_k$ in~\eqref{eq:cn10} gives $\Lambda(rE,\mathbf e_k)=-d_k r_k=0$
for each $k\in U_1\sqcup S_J$. Hence $r$ is supported on $U_2$,
whose exchange rows preserve right weight by
Proposition~\ref{prop:grading}.

The component of $H_Y$ of greatest right weight is $X\otimes Y$.
By the normalization of $S$, the component of $Z_Y$ at that weight
is $\iota_t(X\otimes Y)$. This is the entire Laurent expansion of
$Z_Y$, proving~\eqref{eq:cn1}.

Now take $Y=L_y$ and use its pointed degree for $y$. The lowering analogue of~\eqref{eq:joint-kernel-basis} gives $n_i=\varphi_i(y)$. Since $X=X^p$ is a frozen monomial with $p_i=n_i$, the inequalities of Proposition~\ref{prop:joining-displacements} are equalities. Thus~\eqref{eq:cn1} gives $Z_Y=L_g$ for $g=\Phi_t^{-1}(p,y)$.

Lemma~\ref{lem:one-sided-lattice} applies to $f_+$ and $f_-$ in this
case. Since $c_\nu$ has residue $[v_{-\nu}]\otimes[v_\nu]$, its image
has residue $[X]\otimes[Y]$. Normalized auxiliary translations commute
with the boundary operators and with $S$. Changing a lift of $Y$
therefore translates both sides of~\eqref{eq:cn1}, and
Proposition~\ref{prop:intrinsic-quotient} gives the intrinsic
identities and congruence.

Finally, in a chart in which $Y$ is a cluster monomial, additivity
of the string lengths gives $H_i(y)=n_i$ for $i\in J$. The inverse
shear~\eqref{eq:shear} gives zero exponents at the new mutable
vertices. Thus~\eqref{eq:cn1} is the based monomial in the corresponding
right chart variables.
\end{proof}

\subsubsection{Pointedness in paired charts}

Write $E_1,E_2$ for the exchange matrices of the factors in a paired chart $t$ and $E$ for that of the amalgamation. For any such matrix $D'$ denote by $\mathbb N D'$ the nonnegative integral span of its rows.

\begin{proposition}\label{prop:paired-chart-pointedness}
In every paired chart $t$, the elements $j_2(L_y)$ and $S(L_x\otimes L_y)$ are pointed at $\Phi_t^{-1}(0,y)$ and $\Phi_t^{-1}(x,y)$, respectively. In the pointed expansion of $j_2(L_y)$, the terms of displacement $r$ with $r_{s_i}=0$ for every $i\in J$ sum to $\iota_t(1\otimes L_y)$.
\end{proposition}
\begin{proof}
We prove a support assertion for any nonzero homogeneous
bar-invariant vector $b$ in the right algebra. Let $N(b)$ be the
maximum length of a word in the lowering generators that acts
nontrivially on $b$. This maximum is finite by finite-type
integrability.

Let $g_i^{1,+}=g_t(R_i^1)$ and $g_i^{2,-}=g_t(S_i^2)$ be the pointed degrees of the left raising and right lowering multipliers in the two factor charts. By~\eqref{eq:cn14} we have $\Phi_t(E_{s_i,*})=(-g_i^{1,+},-g_i^{2,-})$, including the auxiliary coordinates. We prove by induction on $N(b)$ that the support of $j_2(b)$ lies in the union, over Laurent exponents $m$ of $b$ and $\beta=\sum_i n_i\alpha_i\in Q_{J,+}$, of the sets
\begin{equation}\label{eq:pp1}
\Phi_t^{-1}\left(\sum_i n_i g_i^{1,+},
                        m+\sum_i n_i g_i^{2,-}\right)
       -\mathbb N E_{U_1,*}-\mathbb N E_{U_2,*},
\end{equation}
and that the terms with $\beta=0$ give exactly $\iota_t(1\otimes b)$.

Set $\nu_i=\max\{r:F_i^r b\ne0\}$ and $p=\sum_i\nu_i\mathbf e_i$ in the left factor. Proposition~\ref{prop:coevaluation-lift}
gives $S(H_b)=\iota_t(X^p\otimes b)$.
Expand the coevaluation in homogeneous factor vectors
\[ H_b=X^p\otimes b+ \sum_{\beta>0,j}c_{\beta,j}a_{\beta,j}\otimes b_{\beta,j}. \]
We may take $a_{\beta,j}\in (U_v^+)_\beta X^p$ and $b_{\beta,j}\in (U_v^-)_{-\beta} b$ bar-invariant by expanding in words in the generators. For each nonzero $b_{\beta,j}$ we have $N(b_{\beta,j})\le N(b)-\operatorname{ht}\beta$, where $\operatorname{ht}\beta=\sum_i n_i$. Since the multipliers are pointed, iteration of~\eqref{eq:boundary-supports} gives
\[ \operatorname{supp}a_{\beta,j} \subset p+\sum_i n_i g_i^{1,+}-\mathbb N E_1, \qquad \operatorname{supp}b_{\beta,j} \subset\operatorname{supp}b+\sum_i n_i g_i^{2,-}-\mathbb N E_2. \]

Substitute the expansion of $H_b$ into~\eqref{eq:cn1} and use ordered multiplication to solve for $j_2(b)$. Its component of greatest right weight is $\iota_t(1\otimes b)$ with coefficient one, since $\kappa(\deg X^p,\deg b)$ is the same for every term of $b$. All other terms are scalar multiples of
$j_1(X^p)^{-1}j_1(a_{\beta,j})j_2(b_{\beta,j})$.
For $N(b)=0$ there are no such terms. Otherwise the induction hypothesis applies to each $j_2(b_{\beta,j})$. The support inclusions and the identity for $\Phi_t(E_{s_i,*})$ give~\eqref{eq:pp1}, with nonzero displacement at some $s_i$ for every correction.

For $b=L_y$, the support lies in $y-\mathbb N E_2$ and the leading
coefficient is one. Equation~\eqref{eq:pp1} gives the asserted
pointedness of $j_2(L_y)$. The normalized ordered product and
pointedness of $j_1(L_x)$ give the assertion for $S(L_x\otimes L_y)$.
\end{proof}

\subsection{The right embedding and the integral forms}

For a lowest lift $L_{y_-}$ of the right factor,
\eqref{eq:extremal-ordered-product} gives
$j_2(L_{y_-})=L_{\Phi_J^{-1}(0,y_-)}$, which is lowest by the tensor
rule. By equivariance, $j_2$ sends each simple summand of
Lemma~\ref{lem:quantum-simple-lattices} to the simple module generated
by the corresponding lowest lift. The isomorphism of their
normalized simple lattices sends each crystal element to the one
obtained by the same sequence of raising steps from the lowest
element. In particular $j_2(L_y)$ belongs to the upper crystal
lattice and has residue $[L_{\Phi_J^{-1}(0,y)}]$.

\begin{lemma}\label{lem:triangular-powers}
Let $E$ be the exchange matrix on the mutable rows of a quantum seed with $E\Lambda=-(D\mid0)$, and let $\{L_h\}$ be its global cluster basis. Let $I=L_g$ be a localized cluster monomial, so $I^n=L_{ng}$ for all $n\geq1$.
Suppose that $z$ is pointed at $g$ and has the finite expansion
\begin{equation}\label{eq:fi1}
z=I+\sum_{0\ne a\in\mathbb N^U}c_aL_{g-aE}.
\end{equation}
Assume that $\Lambda(g,g-aE)\ne0$ whenever $c_a\ne0$.
If $z^n$ belongs to the common upper crystal lattice for every
$n\geq1$, then $z=I$.
\end{lemma}

\begin{proof}
Suppose that some $c_a$ is nonzero. Choose such an $a$ with
$|a|=\sum_i a_i$ minimal, and write $h=g-aE$ and
$A=\Lambda(g,h)\ne0$. A product of pointed elements is pointed
at the sum of its degrees after normalization by the leading
scalar given by $\Lambda$. Its expansion in the pointed basis
therefore has degrees at or below that sum.

In the expansion of $z^n$, a term containing two or more correction
factors has total displacement strictly larger than $|a|$.
A term containing only one correction factor of displacement $a'$
can contribute at displacement $a$ only if $a'\leq a$ coordinatewise.
Minimality of $|a|$ forces $a'=a$. The term $I^n=L_{ng}$ has no
correction terms, so the coefficient of
$L_{ng-aE}$ is exactly
\[ c_a\sum_{r=0}^{n-1} v^{\Lambda(rg,h)+\Lambda(rg+h,(n-1-r)g)} =c_a\sum_{r=0}^{n-1}v^{(2r-n+1)A} =c_a[n]_{v^A}. \]
Its order at $u=0$ is
$\operatorname{ord}_u(c_a)-(n-1)|A|$, which is negative for
large $n$.  This contradicts $z^n\in\bigoplus_h\mathcal A_\infty L_h$.
\end{proof}

\begin{proposition}\label{prop:right-factor-basis}
The right embedding sends every global cluster basis element $L_y$ to $L_{\Phi_J^{-1}(0,y)}$. It sends the based cluster monomials of $t_2[1]$ to based cluster monomials of $t[1]$ for each paired chart $t=(t_1,t_2)$.
\end{proposition}
\begin{proof}
Fix $t$ and let $Y$ be a based cluster monomial in $t_2[1]$ with mutable exponents $q$ and positive exponents $m_i$ at all partners $\sigma_2(i)$, $i\in J$. Write $y=g_{t_2}(Y)$ and $g=\Phi_t^{-1}(0,y)$. By~\cite[Corollary~2.17 and its proof]{Tensor}, $g$ has mutable coordinates $(0,-m,-q)$ in $t$, and $I=L_g$ is a based cluster monomial of $t[1]$ up to auxiliary translation. The latter assertion holds also when some $m_i$ vanish.

Set $z=j_2(Y)$. By Propositions~\ref{prop:paired-chart-pointedness} and~\ref{prop:joining-displacements}, $z$ and $I$ are pointed at $g$ with the same sum of terms of zero displacement on $S_J$. Thus in~\eqref{eq:fi1} every correction has $a_{s_i}>0$ for some $i$. Indeed, a correction of least total displacement among those vanishing on $S_J$ would contribute its leading monomial to that sum without cancellation. Consequently
\[ \Lambda(g,g-aE)=-\sum_{k\in U}d_k a_k g_k>0. \]
Since $z^n=j_2(Y^n)$ belongs to the upper crystal lattice for every $n\ge1$, Lemma~\ref{lem:triangular-powers} gives $z=I$.

For arbitrary $L_y$ choose a based cluster monomial $D$ in $t_2[1]$ with positive partner exponents and mutable exponents large enough that every term of $L_yD$ in this chart is a monomial of the preceding kind. This is possible by regularity. Its Laurent coefficients lie in $R$, so $j_2(L_yD)$ has coefficients in $R$ in $t[1]$. Dividing by the based monomial $j_2(D)$ gives the same conclusion for $z=j_2(L_y)$.
Integrality in one chart implies integrality in all charts~\cite[Lemma~3.1]{FeiLiu}. Thus $z$ belongs to the regular Laurent integral form. It is bar-invariant and, as shown at the beginning of this subsection, belongs to the upper crystal lattice with residue $[L_{\Phi_J^{-1}(0,y)}]$. Uniqueness in the balanced triple gives $z=L_{\Phi_J^{-1}(0,y)}$.
\end{proof}

For the potentials chosen in Section~\ref{sec:selected-classical-factorization}, this gives a character formula in every right chart. Let $Q_w$ be the complementary presentation at $w$ in that chart, namely the minimal left approximation of the right projective by sums of left projectives as in~\cite[\S5]{QPAmalgamation}, and write $\psi_w$ for its character. If $Y$ is the based right cluster monomial of exponents $a_w$, then
\[ \left.j_2(Y)\right|_{v=1,\,\mathrm{aux}=1}=\prod_{w\in V_2}\psi_w^{a_w}, \]
the character of $\bigoplus_{w\in V_2}Q_w^{\oplus a_w}$. Indeed, $j_2(Y)=T^{-1}(1\otimes Y)$ specializes to $P_J(1\otimes Y)$ by Theorem~\ref{thm:quantum-filtered-rsk}. Theorem~5.5 of~\cite{QPAmalgamation} gives the formula on the initial variables. Nondegeneracy makes the factor mutations admissible, so Theorem~5.3 there gives the right exchange relations and multiplicativity throughout.

\begin{proposition}\label{prop:factorization-laurent-forms}
The normalized ordered product
$S:A_1\otimes A_2\longrightarrow M$
and its inverse preserve the Laurent integral forms.
\end{proposition}

\begin{proof}
Let $R=\mathbb Z[v^{\pm1}]$. On an integral compatible coefficient extension both factor
embeddings preserve the Laurent integral forms. Thus
$S(a\otimes b)=v^{-\kappa(A,B)}j_1(a)j_2(b)$ does too, since its
normalizing scalar is a unit of $R$.

For the inverse, write
$z=\sum_{x,y}c_{x,y}S(L_x\otimes L_y)$ with finite support.
By Lemma~\ref{lem:quantum-right-symbols}, the initial component of $S(L_x\otimes L_y)$ is $L_x\otimes L_y$, just as for $L_{\Phi_J^{-1}(x,y)}$. At each maximal right weight these components are linearly independent. Hence the corresponding coefficients $c_{x,y}$ agree with those of $z$ in the basis of lifts, and lie in $R$ if $z$ is integral. Subtracting these
terms preserves integrality by the first part. Induction on the
number of remaining ordered products proves that all $c_{x,y}$
lie in $R$.
Equivariance under normalized auxiliary translations gives the
assertion on the intrinsic modules.
\end{proof}

\section{Boundary multiplier estimates}\label{sec:multiplier-estimates}

Let $A$ be the regular quantum upper cluster algebra of a factor on a compatible coefficient extension. We first estimate left multiplication by vectors obtained by lowering a regular cluster monomial. We apply this estimate in the right factor. Passage to the opposite seed gives the corresponding estimate for right multiplication in the left factor.

\subsection{Valuations along extremal strings}\label{sec:valuations}

By~\cite[Proposition~4.14]{FeiLiu}, successive maximal divided powers along any word of sink and source operators take all based monomials with nonnegative exponents in one chart to based monomials in a common chart. At each step a single nonnegative integral matrix gives the new exponents. The same monomial assertion holds for our raising and lowering operators and for arbitrary Laurent powers of auxiliary variables. Indeed, the auxiliary translations in~\eqref{eq:quantum-boundary-source} commute with the boundary operators and change only the auxiliary exponents.

Let $Y$ be a regular cluster monomial and $i_1,\dots,i_N$ a word in the
selected colors. Starting with $Y_0=Y$, set
$r_s=\varphi_{i_s}(Y_{s-1})$ and $Y_s=F_{i_s}^{(r_s)}Y_{s-1}$.
Choose a rational linear form $\ell_0$ on exchange degrees and set $\ell_s=\ell_0-\sum_{j=1}^s r_j h_{i_j}^*$. For a chart $t$ let $q_s(t)=\operatorname{codeg}_t(Y_s)$. For nonzero $a\in A$ define
\[ m_s(a)=\max_{c\in\operatorname{supp}_t(a)} \bigl(\ell_s([c])+\Lambda_t(q_s(t),c)\bigr). \]
Write $\operatorname{ord}_{X_k}(a)$ for the least Laurent exponent at a frozen vertex $k$ in a $k$-source chart.

\begin{lemma}\label{lem:boundary-string-valuation}
The maximum $m_s(a)$ is independent of the chart and satisfies
\[ m_s(a)\le m_{s-1}(a)-r_sd_{i_s}\operatorname{ord}_{X_{\sigma(i_s)}}(a). \]
If $Y_s$ is a monomial in $t$, then for each lift the maximum is attained at its pointed degree in $t$.
\end{lemma}

\begin{proof}
Write $\ell=\ell_s+\Lambda_t(q_s(t),-)$, viewing $\ell_s$ as a linear form on exponents. Compatibility gives $E_t\ell=Dq_s(t)_{\rm mut}^{\mathsf T}$. At mutation in direction $k$ the two terms in the tropical mutation of $\ell$ differ by
\[ [(E_t)_{k,*}]_+\ell-[-(E_t)_{k,*}]_+\ell=d_kq_s(t)_k. \]
The sign in codegree mutation therefore selects the larger value, with either choice giving the same result at zero. Applying the Gauss valuation formula~\cite[Lemma~3.1]{FeiLiu} to $-\ell$ proves chart independence.

In a $\sigma(i_s)$-source chart the codegree of $Y_{s-1}$ attains the largest exponent at $\sigma(i_s)$, namely $r_s$. By~\eqref{eq:quantum-boundary-source} only terms with that exponent survive $F_{i_s}^{(r_s)}$, and all their exponents shift by $r_s s_{i_s}^-$. Hence the codegree shifts by the same amount. By~\eqref{eq:source-character} the covector changes by $-r_sd_{i_s}\mathbf e_{\sigma(i_s)}^*$, which gives the inequality on taking maxima. When $Y_s$ is a monomial in $t$, its mutable
exponents are nonnegative, so $\ell$ is nonnegative on the mutable
exchange rows. All exponents of a pointed expansion are obtained
from the pointed degree by subtracting nonnegative combinations
of these rows.
\end{proof}

\subsection{An auxiliary basic affine space}\label{sec:flags}

We choose one simply connected semisimple group $\widetilde G$ for all colors of $J$. For each connected component of rank at least two, take the simple factor of the corresponding type. For each component of rank one, take a factor of type $A_2$ and select one of its two simple roots. In this way every selected color has an exact pair by the construction for basic affine spaces of rank at least two~\cite[Proposition~9.2]{FeiTheta}. Scale the symmetrizers on the simple factors to agree with the prescribed $d_i$. Write $\widetilde I$ for the set of simple roots, with $J\subseteq\widetilde I$, and $\widetilde w_0$ for the longest Weyl group element.

Let $\widetilde U^-$ be the unipotent radical of the negative Borel subgroup. Write $\mathscr F^{\rm op}$ for the quantum algebra of the cluster seed of the basic affine space $\widetilde U^-\backslash\widetilde G$, with compatible auxiliary coefficients as in Section~\ref{sec:seed-framework}. We denote the opposite algebra by $\mathscr F$. The seed of the basic affine space is the product of the seeds of the simple factors. Their reddening sequences concatenate, and their frozen minors admit source charts~\cite[Lemma~1.5 and \S9.2]{FeiTheta}. Write
$\widetilde P$ for the weight lattice of $\widetilde G$, with fundamental weights $\widetilde\omega_i$ and simple roots $\widetilde\alpha_i$. Let $\widetilde Q_J=\sum_{i\in J}\mathbb Z\widetilde\alpha_i$. We grade $\mathscr F^{\rm op}$ and its opposite by the left torus degree and the right torus weight modulo $\widetilde Q_J$. The image of the exchange grading is a subgroup of $\widetilde P\times(\widetilde P/\widetilde Q_J)$. This grading assigns degree zero to the selected raising shifts and the auxiliary variables.

If $\rho=\sum_{i\in J}n_i\omega_i$ is dominant, write
$\widetilde\rho=\sum_{i\in J}n_i\widetilde\omega_i$. The frozen minor selected at $i$ lies on the lowest-weight line of right weight $-\widetilde\omega_i$. The based product of these minors with exponents $n_i$ therefore has degree
$\Gamma_\rho=(-\widetilde w_0\widetilde\rho,[-\widetilde\rho])$.
The crystal of left torus degree $-\widetilde w_0\widetilde\rho$ is the highest-weight crystal of $\widetilde G$ of that weight~\cite[Proposition~9.2]{FeiTheta}. Restricting to $J$ gives a disjoint union of highest-weight $J$-crystals~\cite{HK}. Every element is reached from the lowest element by a sequence of raising steps. If its right weight lies in $-\widetilde\rho+\widetilde Q_J$, all these steps have colors in $J$, since each adds a simple root. Thus before adjoining auxiliary coefficients the component of degree $\Gamma_\rho$ is a single $J$-crystal.

Forgetting the auxiliary exponents preserves the selected weights and string lengths. Every $J$-highest element in the extended component therefore projects to the unique $J$-highest element in the original component. Hence the extended component is isotypic. When this is the left factor, give the other factor degree zero. The factorization $T$ preserves the resulting grading by Proposition~\ref{prop:grading} and Theorem~\ref{thm:quantum-filtered-rsk}.

We check directly that $T$ identifies the upper lattices in this degree. For a lowest $\delta$ write $\Phi_J(\delta)=(\eta,\epsilon)$. The tensor rule makes $\eta$ lowest, of the unique lowest weight of the left isotypic component. In~\eqref{eq:filtered-factorization-expansion} the term at this left weight is $L_\eta\otimes L_\epsilon$ and all corrections have greater left weight. Multiply $TL_\delta$ by a power of $u$ to obtain a lattice vector with nonzero residue. Its residue is lowest, so every left entry has that same lowest weight. The coefficient one of the leading term forces the power to be zero and gives the prescribed residue. Lemma~\ref{lem:quantum-simple-lattices} and the Kashiwara raising operators give the congruences throughout this degree. The residue bijection and~\eqref{eq:lattice-injection} give equality of the lattices.

\subsubsection{Changing the compatible form and the coefficients}
Fix a chart $t$ and exponents $p,x,y$ of exchange degrees $P,D_x,D_y$, respectively. For homogeneous $a,b$ of degrees $D_x,D_y$ and homogeneous $z_\pm$ of degrees $P\pm\gamma_\beta$, respectively, the two products we will use are
\[ v^{\Lambda_t(p,x)-h_\beta(D_x)}a z_+,\qquad v^{-\Lambda_t(p,y)-h_\beta^*(D_y)}z_- b. \]

\begin{lemma}\label{lem:normalized-form-independence}
For fixed exchange matrix and symmetrizers, changing the compatible form preserves these normalized products under the linear identification of based Laurent monomials by exponent.
\end{lemma}

\begin{proof}
The difference of two compatible forms vanishes on the exchange rows
in either argument, hence induces an alternating form $\omega$ on
exchange degrees. If two elements have degrees $D_x,D_y$, changing the form multiplies their product by $v^{\omega(D_x,D_y)}$. The pointed
expansions~\eqref{eq:global-pointed-expansion}, the sink formula,
and rank-one uniqueness identify the lifts, upper lattices, and boundary
actions. Both $h_i$ and $h_i^*$ change by $-\omega(\gamma_i,-)$.
The changes in the exponents of $v$ in the two products, including the contribution from multiplication, are therefore
\[
\begin{aligned}
 \omega(P,D_x)+\omega(\gamma_\beta,D_x)+\omega(D_x,P+\gamma_\beta)&=0,\\
 -\omega(P,D_y)+\omega(\gamma_\beta,D_y)+\omega(P-\gamma_\beta,D_y)&=0.
\end{aligned}
\]
\end{proof}

We also record how auxiliary translations enter these formulas.
For an exponent $z$ supported on inverted auxiliary variables, write
$T_zX^c=X^{c+z}$. Since $z$ pairs trivially with mutable exchange rows,
for homogeneous $a,b$ of degrees $D_x,D_y$ we have
\begin{equation}\label{eq:bm-translation}
 (T_z a)b=v^{\Lambda(z,D_y)}T_z(ab),\qquad
 a(T_z b)=v^{\Lambda(D_x,z)}T_z(ab).
\end{equation}
In particular one may replace $E_i,F_i$ by $T_{z_i}E_i,T_{-z_i}F_i$.
These translations commute with the boundary operators, preserve the
upper lattice and leave the string lengths unchanged. The raising
degree changes to $\gamma_i+[z_i]$, and both boundary characters change
by $-\Lambda(z_i,-)$. In particular, if $g_i^{-}=g_t(S_i)$, then the covector
$h_i^*+\Lambda_t(-,g_i^{-})$ is unchanged. Indeed, $g_i^{-}$ changes to $g_i^{-}-z_i$ and the two corrections cancel by skew-symmetry. At displacement
$\beta=\sum_i n_i\alpha_i$, each corresponding word in the raising or lowering operators acquires the translation $T_{z_\beta}$ or $T_{-z_\beta}$, respectively, where $z_\beta=\sum_i n_i z_i$. In the two normalized products above, the change in character cancels the scalar in~\eqref{eq:bm-translation}. Thus only the translation remains.

Translating $a$, $b$ or the initial monomial of exponent $p$ likewise translates the normalized product by the same exponent. This follows from~\eqref{eq:bm-translation} since $h_i^*(z)=h_i(z)=-\Lambda(\gamma_i,z)$ for an auxiliary exponent $z$.

To descend an estimate to a prescribed compatible form, pull that form back along the projection forgetting the new coefficients. The pullback remains compatible and makes the new variables central. By Lemma~\ref{lem:normalized-form-independence} this change preserves the normalized products. We can now specialize the new variables to one by an algebra homomorphism. It preserves the pairings and boundary characters by construction and the sink formula. It commutes with the boundary operators by rank-one functoriality and preserves the lattice by Proposition~\ref{prop:intrinsic-quotient}. For intrinsic modules we pass to translation classes. Extending scalars to $\mathbb Q(v^{1/m})$ does not change regularity at $u=0$, since the order of an original coefficient in $u^{1/m}$ is $m$ times its order in $u$.

\subsection{Left multiplication after lowering}\label{sec:negative}

Let $Z$ be a regular highest weight cluster monomial of weight $\nu$ and $z_0$ a highest weight lift. Set $P_Z=\deg Z$, $D_0=\deg z_0$, and let $t$ be a chart containing $Z$. Choose the module map $f:V(\nu)\to A$ with $f(v_\nu)=Z$, and let $W=U_v(\mathfrak g_J)z_0$ with the upper crystal lattice normalized at $z_0$.
For homogeneous $\xi\in V(\nu)$ and $x\in W$ define $m(\xi\otimes x)=v^{\eta(\deg f(\xi),\deg x)}f(\xi)x$ and extend linearly. This is a module map by Section~\ref{sec:twists}.

\begin{lemma}\label{lem:highest-input-estimate}
For $C_0=\eta(P_Z,D_0)+\Lambda_t(g_t(Z),g_t(z_0))$ we have
$v^{-C_0}m(\mathcal L_{V(\nu)}\otimes\mathcal L_W)\subseteq\mathcal L_A$.
\end{lemma}

\begin{proof}
Write $z=g_t(Z)$ and $c(a)=\eta(P_Z,[a])+\Lambda_t(z,a)$.
Compatibility gives $E_tc=D z_{\rm mut}^{\mathsf T}\ge0$. The maximum
$c$-value of a finite sum $\sum_g d_gL_g$ is therefore
$\max_{d_g\ne0}c(g)$. Indeed, among the largest values choose a
dominance-maximal pointed degree. Its pointed monomial cannot cancel.

Let $S_i$ be the lowering multiplier and write $g_i^{-}=g_t(S_i)$.
The covector
$h_i^*+\Lambda_t(-,g_i^{-})$ is $d_i\mathbf e_{\sigma(i)}^*$ in a source chart by~\eqref{eq:source-character}.
Under mutation its values on the exchange rows are
$-D(g_i^{-})_{\rm mut}^{\mathsf T}$. The sign used in pointed degree
mutation therefore selects the maximum. Applying the Gauss
valuation rule~\cite[Lemma~3.1]{FeiLiu} and evaluating on the
monomial $Z$ in $t$ gives
$h_i^*(P_Z)+\Lambda_t(z,g_i^{-})=d_i\varphi_i(Z)$. As $Z$ is highest
and $h_i^*-h_i=d_i\operatorname{wt}_i$, we get
$c(g_i^{-})=h_i(P_Z)+\Lambda_t(z,g_i^{-})=0$.
Every exponent of $S_i$ has $c$-value at most zero. By~\eqref{eq:boundary-supports}, each $F_i$ therefore preserves the subspace of elements with maximum at most $C_0$. This subspace contains $W=U_v^-z_0$.
By Lemma~\ref{lem:one-sided-lattice}, $\mathcal L_W\subseteq\mathcal L_A$.
Consequently only lifts $L_g$ with $c(g)\le C_0$ occur in elements of $\mathcal L_W$.

Along a reduced expression of $w_0$, apply successive maximal lowering divided powers to $Z$ to obtain the lowest weight vector $Q=f(v_-)$. Use Lemma~\ref{lem:boundary-string-valuation} with $\ell_0=\eta(P_Z,-)$. Each $L_g$ above is regular at the polynomial frozen vertices, so its successive maxima never increase. Since $\eta(\gamma_i,-)=h_i^*$, the terminal linear form is $\eta(\deg Q,-)$. In a chart $t'$ containing $Q$ we obtain
\[ \eta(\deg Q,\deg L_g)+\Lambda_{t'}(g_{t'}(Q),g_{t'}(L_g))\le c(g)\le C_0. \]
Left triangularity therefore gives $v^{-C_0}m(v_-\otimes\mathcal L_W)\subseteq\mathcal L_A$. Corollary~\ref{lem:extremal-fiber} extends the inclusion to the whole tensor lattice.
\end{proof}

\subsubsection{Passage to the opposite seed}
The \emph{opposite seed} has matrices $(-E,-\Lambda)$. Identifying based monomials by exponent gives a $v$-linear anti-isomorphism. It preserves the global cluster basis and interchanges degree and codegree. In particular, each lift has a codegree in each chart
\cite[Proposition~4.4]{FeiLiu}. Its injective successor is the
opposite of the original predecessor, so it admits reddening.
A source chart for an original polynomial vertex becomes an opposite sink
chart, whose predecessor is a source chart for the same vertex
\cite[proof of Corollary~3.4]{FeiLiu}.

The vertices $\sigma(i)$, $i\in J$, are distinct by injectivity of $\sigma$. In the opposite seed they have the original vertices $i$ as exact source partners after forgetting the auxiliary coefficients. To see this, let $D_{\sigma(i)}$ be the source operator in the original seed before translation. Then $F_i=T_{z_i}D_{\sigma(i)}$ by~\eqref{eq:quantum-boundary-source}. The translations commute with the boundary operators, so $[D_{\sigma(i)},T_{z_i}E_i]=-[E_i,F_i]$. Hence $D_{\sigma(i)},T_{z_i}E_i,K_i^{-1}$ satisfy the rank-one relations in the opposite seed. The converse in~\cite[Theorem~9.1]{FeiLiu} gives the asserted exact pair. Both the coroots and the raising degrees change sign modulo auxiliary degrees, so the selected Cartan matrix and symmetrizers are unchanged.

\subsubsection{The estimate for a general cluster monomial}
Let $Y=X_t^y$ be a regular cluster monomial of degree $P$, and set $\nu=\sum_{i\in J}\varphi_i(Y)\omega_i$. As in the coevaluation construction, let $f_-:V(\nu)\to A$ be the map commuting with the $F_i$ and
sending $v_\nu$ to $Y$.

\begin{proposition}\label{prop:negative-multiplier}
For a regular lift $b$ of degree $B$ and
$\xi_\beta\in\mathcal L_{V(\nu)}$ of weight $\nu-\beta$,
\begin{equation}\label{eq:neg-d12}
 v^{-\Lambda_t(y,g_t(b))-h_\beta^*(B)}f_-(\xi_\beta)b\in\mathcal L_A .
\end{equation}
\end{proposition}

\begin{proof}
We form the $\tau$-amalgamation of the seeds of $\mathscr F^{\rm op}$ and $A^{\rm op}$, matching the flag minor at $i$ with the source partner $\sigma(i)$ of $A$ for each $i\in J$. Let $\widehat A$ be the opposite of the resulting quantum algebra. The Chevalley involution interchanges the coproduct and its opposite, so reversing the tensor factors gives a module isomorphism
$\widehat T:\widehat A\to A\otimes\mathscr F$. On $A$ the transported operators have the form $T_{z_i}E_i,T_{-z_i}F_i$. In this proof we use the induced compatible forms and write $\gamma_i,h_i,h_i^*$ for the degrees and characters for the transported actions on all three algebras, including the auxiliary translations. By Lemma~\ref{lem:normalized-form-independence} and~\eqref{eq:bm-translation} these choices do not affect the estimate. In particular the covector used in Lemma~\ref{lem:highest-input-estimate} is unchanged by translation.
Passage to the opposite seed preserves each factor lattice, and reversal interchanges their tensor products. Reversing the order of multiplication gives
\[ \widehat T^{-1}(a\otimes c)=v^{-\kappa(\deg a,\deg c)}j_A(a)j_{\mathscr F}(c), \qquad \kappa(B,D)=\kappa_{\rm op}(D,B). \]
Indeed, changing the sign of the alternating form and exchanging
the factors each change the sign of its mixed part. After reversal the based product $Q^\rho=X^{q_\rho}$ of the selected frozen minors with exponents $\langle\alpha_i^\vee,\rho\rangle$ is highest of weight $\rho$. Write $C_\rho=U_v^-Q^\rho$. In a boundary character or in $\kappa$ we use $q_\rho$ for its class in the exchange grading.

Define the dominant weights $\epsilon=\sum_i\varepsilon_i(Y)\omega_i$ and $\tau=\sum_i\varepsilon_i(b)\omega_i$.
Proposition~\ref{prop:coevaluation-lift} in the opposite seeds
gives lifts $Z_Y,Z_b$. Their Laurent expansions are
the inverse shear applied termwise to $Y\otimes Q^\epsilon$ and
$b\otimes Q^\tau$, respectively. In particular $Z_Y$ is a
regular cluster monomial. Reversal preserves this termwise identity.
The inverse shear sends every mutable exchange row of $A$ to the corresponding row of $\widehat A$, so the images of $(y,q_\epsilon)$ and $(g_t(b),q_\tau)$ are the pointed degrees of $Z_Y$ and $Z_b$. Their pairing is $\Lambda_t(y,g_t(b))+t_0$, where
\[ t_0=\kappa(P,q_\tau)-\kappa(B,q_\epsilon)+\Lambda_{\mathscr F}(q_\epsilon,q_\tau). \]

The same proposition gives $\widehat T(Z_b)=(e_b\otimes j_\tau)c_\tau$. Here $e_b:V(-w_0\tau)\to A$ commutes with raising and takes the lowest vector to $b$, while $j_\tau:V(\tau)\to C_\tau$ is the module map taking the highest vector to $Q^\tau$. Indeed, the Chevalley involution followed by reversal preserves the coefficient one on the tensor of the lowest and highest vectors. The map $e_b\otimes j_\tau$ commutes with $\Delta(E_i)$ since the $K_i^{-1}$ in the first term acts on the second factor. Hence $Z_b$ is highest, and the coefficient of $Q^\tau$ in $\widehat T(Z_b)$ is $b$. Similarly $Z_Y$ is highest of weight $\wt_J(Y)+\epsilon=\nu$, with coefficient $Y$ at $Q^\epsilon$. Thus there is a module map $\widehat f:V(\nu)\to\widehat A$ sending $v_\nu$ to $Z_Y$.

Let $\pi_\rho:A\otimes\mathscr F\to A$ extract the coefficient of $Q^\rho$ in the basis of lifts of $\mathscr F$. In the simple submodule $C_\rho$ the weight-$\rho$ space is precisely the line spanned by $Q^\rho$. On $A\otimes C_\rho$ the map $\pi_\rho$ therefore commutes with lowering, since the second term of $\Delta(F_i)$ has zero projection to this line. As $\widehat T\widehat f(V(\nu))\subseteq A\otimes C_\epsilon$ and the composite $\pi_\epsilon\widehat T\widehat f$ sends $v_\nu$ to $Y$, uniqueness gives $\pi_\epsilon\widehat T\widehat f=f_-$. Set
$a=f_-(\xi_\beta)$ and $P_\beta=P-\gamma_\beta$, its exchange
degree when it is nonzero.

To compute $\pi_{\epsilon+\tau}\widehat T(\widehat f(\xi_\beta)Z_b)$, expand $\widehat f(\xi_\beta)$ by ordered multiplication. For a homogeneous $c\in\mathscr F$ of degree $D$, reversing~\eqref{eq:cn10} gives
\[ j_{\mathscr F}(c)Z_b= v^{2\Lambda_{\mathscr F}(D,q_\tau)-2\kappa(B,D)} Z_bj_{\mathscr F}(c). \]
The flag weights in the two expansions belong to
$\epsilon-Q_{J,+}$ and $\tau-Q_{J,+}$, respectively. A product can
have weight $\epsilon+\tau$ only when both flag factors have
highest weight in their respective simple modules. Their
coefficients on the $A$ side are $a,b$, and on the flag side
$Q^\tau Q^\epsilon
=v^{\Lambda_{\mathscr F}(q_\tau,q_\epsilon)}Q^{\epsilon+\tau}$.
The ordered product normalizations contribute
$\kappa(P_\beta,q_\tau)+\kappa(B,q_\epsilon)$. Commuting
$Q^\epsilon$ past $Z_b$ and multiplying the flag monomials
contributes $\Lambda_{\mathscr F}(q_\epsilon,q_\tau)-2\kappa(B,q_\epsilon)$.
Consequently
\begin{equation}\label{eq:bm-project}
 \pi_{\epsilon+\tau}\widehat T(\widehat f(\xi_\beta)Z_b)
       =v^{t_0-\kappa(\gamma_\beta,q_\tau)}f_-(\xi_\beta)b .
\end{equation}

The opposite raising shift is the transported lowering shift, of degree $-\gamma_i$ on $A$. Since the opposite form is $-\Lambda$, the opposite raising character is the transported $h_i^*$ by~\eqref{eq:source-character}. Applying~\eqref{eq:cross-characters} and~\eqref{eq:embedded-characters} in the opposite seeds gives
\[ \widehat h_i^*(\deg Z_b) =h_i^*(B)+h_{\mathscr F^{\rm op},i}(q_\tau) =h_i^*(B)+\kappa_{\rm op}(q_\tau,-\gamma_i) =h_i^*(B)-\kappa(\gamma_i,q_\tau). \]
Take a twist $\widehat\eta$ for $\widehat A$ as in Lemma~\ref{lem:multiplication-twist}. Since $\widehat\eta(\widehat\gamma_\beta,\deg Z_b)=\widehat h_\beta^*(\deg Z_b)$, Lemma~\ref{lem:highest-input-estimate} applied to $Z_Y,Z_b$ gives
\[ v^{-\widehat\Lambda(g(Z_Y),g(Z_b))-\widehat h_\beta^*(\deg Z_b)}\widehat f(\xi_\beta)Z_b\in\mathcal L_{\widehat A}. \]
This element has degree
$\Gamma_\epsilon+\Gamma_\tau=\Gamma_{\epsilon+\tau}$, since
every selected lowering operator preserves the grading of Section~\ref{sec:flags}. In this degree $\widehat T$ preserves the upper lattices, and $\pi_{\epsilon+\tau}$ preserves them because it extracts a coefficient in the global cluster basis. By~\eqref{eq:bm-project} the image under $\pi_{\epsilon+\tau}\widehat T$ is
$v^{-\Lambda_t(y,g_t(b))-h_\beta^*(B)}f_-(\xi_\beta)b$.
Returning to the original boundary operators by
\eqref{eq:bm-translation} proves~\eqref{eq:neg-d12}.
\end{proof}

\subsection{Right multiplication after raising}\label{sec:positive}

Let $F=X_t^p$ be a regular based cluster monomial, set $\nu=\sum_i\varepsilon_i(F)\omega_i$, and let $f_+:V(-w_0\nu)\to A$ commute with the $E_i$ and take the lowest vector to $F$.

\begin{corollary}\label{cor:positive-multiplier}
For a regular lift $a\in A$ and $x_\beta\in\mathcal L_{V(-w_0\nu)}$ of weight $-\nu+\beta$, we have $v^{\Lambda_t(p,\operatorname{codeg}_t(a))-h_\beta(\deg a)}a f_+(x_\beta)\in\mathcal L_A$. If $F$ is frozen, $g_t(a)$ may replace $\operatorname{codeg}_t(a)$.
\end{corollary}

\begin{proof}
In the opposite seed apply Proposition~\ref{prop:negative-multiplier}
to $F$ for the colors $\sigma(i)$. Under the Chevalley involution
the highest vector of $V(\nu)$ corresponds to the lowest vector
of $V(-w_0\nu)$, and the rank-one string formulas identify their
upper lattices. The opposite lowering operator is $T_{z_i}E_i$, so the vector at displacement $\beta$ is $T_{z_\beta}f_+(x_\beta)$. For an exponent $m$ in the original $i$-sink chart, the opposite lowering character is
\[ d_i m_i-\Lambda(s_i^++z_i,m)=h_i([m])-\Lambda(z_i,m). \]
After reversing multiplication, the change in the character cancels the scalar in $a(T_{z_\beta}f_+(x_\beta))$ by~\eqref{eq:bm-translation}. The opposite pointed degree of $a$ equals its original codegree. Undoing the translation proves the estimate. If $p$ is frozen, it pairs trivially with every mutable exchange row, so replacing the codegree by the pointed degree leaves the scalar unchanged.
\end{proof}

\subsection{Multiplication by a right cluster variable}\label{sec:right-multiplication}

Let $Y=X^y$ be a variable of a right factor chart and set $\nu=\sum_{i\in J}\varphi_i(Y)\omega_i$. Write $F=X^p$ for the corresponding based monomial in the selected left frozen variables and $Z_Y$ for the original right chart variable in the amalgamation. Set $P=\deg F$ and $Y_0=\deg Y$. By~\eqref{eq:cn1}, $T(Z_Y)=(f_+\otimes f_-)c_\nu$.

Fix regular lifts $a,b$ of the factors, of exchange degrees $A,B$ and pointed degrees $g_a,g_b$. On vectors $x_\beta\in V(-w_0\nu)$ of weight $-\nu+\beta$ and $\xi_\beta\in V(\nu)$ of weight $\nu-\beta$, define
\[
\begin{aligned}
 R_a(x_\beta)&=v^{\Lambda_1(p,g_a)-h_\beta^1(A)}a f_+(x_\beta),\\
 L_b(\xi_\beta)&=v^{-\Lambda_2(y,g_b)-(h^2)^*_\beta(B)} f_-(\xi_\beta)b.
\end{aligned}
\]
Proposition~\ref{prop:negative-multiplier} and Corollary~\ref{cor:positive-multiplier} show that each map preserves
the upper lattice. Write $S=T^{-1}$ and let $\mathcal K=S(\mathcal L_{A_1}\otimes_{\mathcal A_\infty}\mathcal L_{A_2})$. In the paired chart $t$ set $g=\Phi_t^{-1}(g_a,g_b)$, $k_g=S(a\otimes b)$ and $w=g_t(Z_Y)$.
We claim that
\begin{equation}\label{eq:dr8}
 T\bigl(v^{-\Lambda_t(w,g)}Z_Y k_g\bigr)=(R_a\otimes L_b)c_\nu .
\end{equation}
Here the normalizing exponent depends on $g$. The pairing $\Lambda_t(w,g)$ is
$\Lambda_1(p,g_a)+\Lambda_2(y,g_b)+\kappa(P,B)-\kappa(A,Y_0)$.

Move $Z_Y$ past $j_1(a)$ using the commutation
formula~\eqref{eq:cn10}. This contributes
$2\Lambda_1(p,g_a)-2\kappa(A,Y_0)$ to the exponent.
At displacement $\beta$ the two coevaluation factors have degrees
$P+\gamma^1_\beta$ and $Y_0-\gamma^2_\beta$. Ordered multiplication
contributes
$\kappa(A,Y_0-\gamma^2_\beta)+\kappa(A+P+\gamma^1_\beta,B)-\kappa(A,B)$.
Subtracting $\Lambda_t(w,g)$ and applying~\eqref{eq:cross-characters} gives
\[ \Lambda_1(p,g_a)-\Lambda_2(y,g_b) -\kappa(A,\gamma^2_\beta)+\kappa(\gamma^1_\beta,B) =\Lambda_1(p,g_a)-h_\beta^1(A) -\Lambda_2(y,g_b)-(h^2)^*_\beta(B), \]
as asserted.

Equation~\eqref{eq:dr8} gives $v^{-\Lambda_t(w,g)}Z_Y k_g\in\mathcal K$ for each $g$.
In $c_\nu$ every coefficient below the greatest right weight lies in $u\mathcal A_\infty$. Only the top term contributes to the residue. By frozen translation on the left and left triangularity on the right, its residue is
$[v^{-\Lambda_1(g_a,p)}aF]\otimes[L_{y+g_b}]$.
Since $\Phi_t(w)=(p,y)$, we conclude that
\[ v^{-\Lambda_t(w,g)}Z_Y k_g\equiv k_{w+g}\pmod{u\mathcal K}. \]
The calculation also applies to a regular based right cluster monomial by~\eqref{eq:cn1} and Proposition~\ref{prop:negative-multiplier}.

\section{The lattice comparison}\label{sec:lattice-comparison}

\subsection{Comparison on finite dominance intervals}\label{sec:recognition}

Fix a paired chart $t$ on a compatible coefficient extension. Let $M$ be the regular quantum upper cluster algebra of the amalgamation, $U$ its set of mutable vertices and $E$ its exchange matrix on these rows. We compare $\mathcal L=\mathcal L_M$ with the lattice $\mathcal K$ defined above. These lattices have respective bases $L_g$ and $k_g=S(L_x\otimes L_y)$, indexed by the regular degrees $g$, with $(x,y)=\Phi_t(g)$. By Proposition~\ref{prop:paired-chart-pointedness}, both $L_g$ and $k_g$ are pointed at $g$.

Normalize left multiplication by $X_i$ at degree $g$. Triangularity gives the first congruence below, and the multiplication estimates give the second.
\[ v^{-\Lambda(\mathbf e_i,g)}X_iL_g\equiv L_{g+\mathbf e_i}\pmod{u\mathcal L},\qquad v^{-\Lambda(\mathbf e_i,g)}X_ik_g\equiv k_{g+\mathbf e_i}\pmod{u\mathcal K}. \]
Indeed, for a left variable, including $s_i$, the second congruence follows from ordered multiplication and triangularity in the left chart. For a right variable it is the conclusion of Section~\ref{sec:right-multiplication}. An auxiliary variable of weight zero acts by normalized translation.

To iterate the calculation for $p\geq0$, we must compare the normalizations at different degrees. The expansion of a pointed element of degree $g$ in either basis is supported at $g-rE$, $r\in\mathbb N^U$. A maximal index outside this cone would contribute its leading monomial without cancellation. A term normalized at $g-rE$ acquires the factor
$v^{\Lambda(p,-rE)}=u^{\sum_{i\in U}d_i p_i r_i}$
when normalized at $g$. Thus terms divisible by $u$ remain divisible by $u$ at each multiplication. If $p$ is supported on frozen vertices, this factor is one, and normalized multiplication takes $L_h$ exactly to $L_{h+p}$ by~\eqref{eq:global-pointed-expansion}.

\begin{lemma}\label{lem:localized-upper-lattices}
We have $\mathcal K=\mathcal L$ and $k_g\equiv L_g\pmod{u\mathcal L}$ for every regular degree $g$.
\end{lemma}

\begin{proof}
Let $A$ and $B_0$ be the based products of the mutable variables in injective successor charts of the left and right factors. Each product has negative degree in every original mutable coordinate of its factor. Multiply $B_0$ by a sufficiently large power of the product of the distinct right source-partner variables and take the based normalization. Each copy of that product increases every $H_i$ by one without changing the right mutable coordinates. For the resulting cluster monomial $B$, the degree $s=\Phi_t^{-1}(g_t(A),g_t(B))$ is therefore negative at every mutable vertex of the amalgamation. For $n>0$ the based powers satisfy $k_{ns}=S(A^n\otimes B^n)\equiv L_{ns}\pmod{u\mathcal L}$ as follows. In a paired chart containing $A$ on the left, write $j_1(A^n)=X^p$ and $j_2(B^n)=L_q$ by Propositions~\ref{prop:quantum-left-embedding} and~\ref{prop:right-factor-basis}. The mixed pairing is $\Lambda(p,q)$, so $k_{ns}=v^{-\Lambda(p,q)}X^p L_q$. The preceding iteration in this chart gives the congruence since $p+q$ represents the same point as $ns$.

Fix regular degrees $h\preceq g$. If $h=g-rE$, independence of the exchange rows gives $I=[h,g]=\{g-r'E:0\le r'\le r\}$, a finite interval in the exponent lattice. Choose $n$ so large that $x-ns$ is nonnegative at every mutable vertex for all $x\in I$. Choose a common nonnegative frozen exponent $f$ so that $p_x=x+f-ns$ is nonnegative for all such $x$. By the preceding congruences, the element $w_x=v^{-\Lambda(p_x,ns)}X^{p_x}k_{ns}$ is regular, pointed at $x+f$, and congruent to $L_{x+f}$ modulo $u\mathcal L$ and to $k_{x+f}$ modulo $u\mathcal K$. In particular all degrees in $I+f$ are regular.

For $z\preceq x$ in $I$, let $c_{xz}$ be the coefficient of $L_{z+f}$ in $k_{x+f}$. Denote the coefficients of $k_{z+f}$ and $L_{z+f}$ in the respective expansions of $w_x$ by $a_{xz}$ and $b_{xz}$. Pointedness gives $a_{xx}=b_{xx}=c_{xx}=1$. For $z\prec x$, both $a_{xz}$ and $b_{xz}$ belong to $u\mathcal A_\infty$, and comparison of coefficients gives
\[ c_{xz}=b_{xz}-\sum_{z\preceq y\prec x}a_{xy}c_{yz}. \]
Pointedness excludes contributions from outside $[z,x]$, so induction on the size of this interval gives $c_{xz}\in u\mathcal A_\infty$.

Now multiply $k_g$ by $X^f$, with the normalization at $g$. The result has residue $[k_{g+f}]$. By the coefficient comparison just proved, its coefficient at $L_{h+f}$ is regular at $u=0$ and reduces to $\delta_{gh}$. Since $f$ is frozen, normalized multiplication translates every $L$-term of $k_g$ without changing its coefficient. Thus the original coefficient at $L_h$ has the same residue. This proves the assertion about residues and the inclusion $\mathcal K\subseteq\mathcal L$.

The inclusion $\mathcal K\subseteq\mathcal L$ induces an injection on residues, since the $k_g$ reduce to the distinct basis vectors $[L_g]$. Hence $\mathcal K=\mathcal L$ by~\eqref{eq:lattice-injection}.
\end{proof}

\subsection{The upper global basis and its highest weight elements}\label{sec:conclusion}

\begin{proof}[Proof of Theorem~\ref{thm:main}]
We return to the intrinsic modules $M=Q(\Sigma_{12}^J)$ and $N=Q(\Sigma_1)\otimes Q(\Sigma_2)$.
Lemma~\ref{lem:localized-upper-lattices} identifies the upper lattices on the coefficient extension and gives the inverse of the prescribed crystal map on residues. The Laurent forms agree by Proposition~\ref{prop:factorization-laurent-forms}. Both maps commute with normalized auxiliary translations. On passing to the intrinsic quotient, we add the coefficients of lifts of the same original degree. Each sum is finite. The lattice equality and residue identification therefore descend.

By Theorem~\ref{thm:quantum-filtered-rsk}, $T$ intertwines the bars. It therefore carries the balanced triple of $Q(\Sigma_{12}^J)$ from Proposition~\ref{prop:intrinsic-quotient} onto $(\mathcal L_N,\Psi(\mathcal L_N),N_{R_{\mathbb Q}})$. Reduction modulo $u$ therefore identifies the intersection of these forms with $\mathcal L_N/u\mathcal L_N$. The unique lift of the residue in~\eqref{eq:main-residue} is $T(L_\delta)$.
\end{proof}

\begin{corollary}\label{cor:highest-coefficients}
Let $\Phi_J(\delta)=(\delta_1,\delta_2)$ for a regular tropical point
$\delta$. In the pure tensor basis and the basis of lifts, respectively, the two differences
\[ T(L_\delta)-L_{\delta_1}\otimes L_{\delta_2}, \qquad S(L_{\delta_1}\otimes L_{\delta_2})-L_\delta \]
have strictly lower right weights and coefficients in $u\mathbb Z[u]$ on the intrinsic modules. More explicitly, write $g=g_t(\delta)$ in any paired chart $t$, and use the inverse shear to express tensor indices in that chart. Each correction has index $g-rE_t$ for some $r\in\mathbb N^U$, and the decrease in right weight is $\sum_{i\in J}r_{s_i}\alpha_i\ne0$.

For a dominant weight $\lambda$, let $H_\lambda(V)$ denote the
weight-$\lambda$ vectors of a module $V$ killed by every $E_i$,
$i\in J$. Then
\[ T\bigl(H_\lambda(M)\cap\mathcal L_{\Sigma_{12}^J}\bigr) =H_\lambda(N)\cap\mathcal L_N . \]
Modulo $u$, the highest crystal basis vectors of total weight $\lambda$
correspond under $\Phi_J$ to pairs $(\delta_1,\delta_2)$ with $\delta_2$
highest and $\varepsilon_i(\delta_1)\leq
\langle\alpha_i^\vee,\wt_J^2(\delta_2)\rangle$ for every $i\in J$.
\end{corollary}

\begin{proof}
The associated graded maps of $T$ and $S$ are the normalized
identifications, so both differences have strictly lower right weights. By \eqref{eq:main-residue} the
coefficients of both differences belong to $u\mathcal A_\infty$.
By Proposition~\ref{prop:factorization-laurent-forms}, both maps
preserve the intrinsic $R$-forms. Since $R\cap u\mathcal A_\infty=u\mathbb Z[u]$, the claimed integrality follows. In a paired coefficient extension both bases are pointed by Proposition~\ref{prop:paired-chart-pointedness}, so each basis expansion is supported at $g-rE_t$. Projecting these displacements to the original coordinates preserves this property. Proposition~\ref{prop:grading} gives the stated difference of right weights, independently of the choice of $r$.
Finally, $T$ and $S$ preserve weights and commute with every raising
operator. Intersecting the lattice equality of Theorem~\ref{thm:main}
with the joint kernel proves the assertion about multiplicity spaces.
Their crystal residues have the stated description by the tensor rule.
\end{proof}

In particular, $T$ identifies the invariant subspaces and their upper global bases. Indeed, in an integrable finite-type module a highest vector of weight zero generates a trivial module. Thus $H_0(V)=V^{U_v(\mathfrak g_J)}$, and the highest weight basis elements of weight zero form its upper global basis. Under $\Phi_J$ these are precisely the isolated vertices of the tensor crystal.

The lower terms can involve a second highest vector of the same weight and exchange degree. To see this, take two copies of the group seed of $\mathrm{SL}_2$, select the color corresponding to the right regular action and use the cluster normalization of Section~\ref{sec:group-square}. Write $q=v^2$ and denote the matrix entries by $a,b,c,d$, with $a$ mutable, $b,c$ frozen, and $ad=1+qbc$. Let $B=bc$ and $C=v^{-1}ac$. The exchange degree of $B$ is zero, and that of $C$ is the raising degree, which agrees for the two factors after amalgamation. Thus $[B]\otimes[C]$, $[C]\otimes[1]$, and $[1]\otimes[C]$ are three highest crystal elements of weight two in the same exchange degree. The element of the tensor product upper global basis indexed by the first is
\[ B\otimes C-q^{-2}C\otimes B-q^{-1}C\otimes1. \]
Indeed, $EB=C$, $EC=0$, and $FC=(q+q^{-1})B+1$ by the sink and source formulas. Since $E^2B=0$, the only correction to $B\otimes C$ under the rank-one tensor bar is $(q-q^{-1})C\otimes FC$. The bar fixes the indicated linear combination, which lies in the Laurent form and reduces to $[B]\otimes[C]$. In particular, the coefficient of the highest vector $C\otimes1$ is $-q^{-1}$.

\begin{corollary}\label{cor:pure-tensor}
Let $a=L_\eta$ and $b=L_\epsilon$ be factor basis elements. Then $S(a\otimes b)=L_{\Phi_J^{-1}(\eta,\epsilon)}$ if and only if the tensor bar fixes $a\otimes b$. In particular, the equality holds whenever $a$ is highest or $b$ is lowest.

In a compatible algebra realization the corresponding equality before taking translation classes holds if and only if $j_1(a)$ and $j_2(b)$ quasi-commute. For exchange degrees $A=\deg a$ and $B=\deg b$, the commutation relation is then
\[ j_2(b)j_1(a)=v^{-2\kappa(A,B)}j_1(a)j_2(b). \]
\end{corollary}

\begin{proof}
The pure tensor lies in the upper lattice and the Laurent form and has the prescribed residue. If it is bar-invariant, it also lies in the conjugate lattice, so Theorem~\ref{thm:main} gives the equality. The converse follows from bar invariance of $L_{\Phi_J^{-1}(\eta,\epsilon)}$. If $a$ is highest or $b$ is lowest, every positive-degree term of $\Theta$ vanishes on $a\otimes b$, so $\Psi(a\otimes b)=\Theta(a\otimes b)=a\otimes b$.

By~\eqref{eq:ordered} and~\eqref{eq:quasi-r-crossing}, the two products are proportional precisely when $\Theta(a\otimes b)$ is proportional to $a\otimes b$. Its component of right weight $\wt_J(b)$ is $a\otimes b$ itself, so the proportionality scalar for the tensors must be one. The same formulas give the stated scalar for the products.
\end{proof}

\begin{corollary}\label{cor:lifted-cluster}
Fix a paired chart $t=(t_1,t_2)$. The map $T$ takes the based cluster monomials of $t[1]$ bijectively to the upper global basis elements indexed by $g(X)\otimes g(Y)$ for based cluster monomials $X,Y$ of $t_1[1],t_2[1]$ satisfying
\[ \varepsilon_i(g(X))\le \nu_{\sigma_2(i)}(Y)\qquad(i\in J). \]
Here $g$ denotes the projected tropical point, $\nu_j(Y)$ is the exponent of the frozen variable $j$ in $Y$, and we take monomials modulo normalized auxiliary translations.
\end{corollary}
\begin{proof}
By~\cite[Corollary~2.17 and its proof]{Tensor}, these are exactly the points of the monomials of $t[1]$ in tensor coordinates. A based cluster monomial is the lift of its point, so Theorem~\ref{thm:main} gives the bijection. By Corollary~\ref{cor:pure-tensor} the corresponding basis element equals $X\otimes Y$ precisely when the tensor bar fixes this pure tensor.
\end{proof}
\section{Multiplication and associativity}\label{sec:algebra-associativity}

\subsection{Multiplication on the tensor product}\label{sec:transported-product}

Choose a compatible form on the amalgamation, adjoining invertible frozen variables if necessary. In shear coordinates its restrictions give compatible forms on the factors. Write $A_1,A_2,A_{12}$ for the resulting quantum upper cluster algebras. By~\eqref{eq:ordered}, $S=T^{-1}$ takes $a\otimes b$ to the normalized ordered product of $j_1(a)$ and $j_2(b)$. To multiply $a\otimes b$ by $c\otimes d$ in these coordinates, we move $j_2(b)$ past $j_1(c)$.

Recall that the tensor product bar is $\Psi=\Theta(\psi_1\otimes\psi_2)$, where $\psi_1,\psi_2$ are the factor bars and $\Theta$ is the quasi-$R$-matrix for~\eqref{eq:coproduct}. Its component of degree $\beta\in Q_{J,+}$ raises the first weight by $\beta$ and lowers the second by $\beta$~\cite[Chapters~4 and~27]{LusztigQuantum}. Only finitely many components act nontrivially on each tensor, by integrability and finite type. For exchange-homogeneous $c\in A_1$ and $b\in A_2$, write
\begin{equation}\label{eq:product-theta-components}
 \Theta(c\otimes b)
    =\sum_{\beta\in Q_{J,+}}\sum_s c_{\beta,s}\otimes b_{\beta,s},
\end{equation}
where we absorb the scalar coefficients into the tensor factors. If $C,B$ are the exchange degrees of $c,b$, we take $c_{\beta,s},b_{\beta,s}$ homogeneous of degrees $C+\gamma^1_\beta,B-\gamma^2_\beta$, respectively. The term for $\beta=0$ is $c\otimes b$.

\begin{proposition}\label{prop:transported-product}
For $a,c\in A_1$ and $b,d\in A_2$ homogeneous of exchange degrees $A,C$ and $B,D$, respectively, the product $x\star y=T(S(x)S(y))$ satisfies
\begin{equation}\label{eq:transported-product}
 (a\otimes b)\star(c\otimes d)
   =\sum_{\beta,s}
     v^{\kappa(A,D)-\kappa(C,B)
          -h^1_\beta(A)-(h^2)^*_\beta(D)}
       a c_{\beta,s}\otimes b_{\beta,s}d.
\end{equation}
Here $h^r_\beta=\sum_i n_i h^r_i$ and $(h^r)^*_\beta=\sum_i n_i(h^r_i+d_i\wt^r_i)$ for $\beta=\sum_i n_i\alpha_i$ and $r=1,2$.
\end{proposition}

\begin{proof}
Set $C_\beta=C+\gamma^1_\beta$ and
$B_\beta=B-\gamma^2_\beta$. Expand each tensor by~\eqref{eq:ordered}
and use~\eqref{eq:quasi-r-crossing} to move $j_2(b)$ past $j_1(c)$.
Since $j_1$ and $j_2$ are algebra maps, the resulting term is an
ordered product of $ac_{\beta,s}$ and $b_{\beta,s}d$. After applying
$T$, the exponent of $v$ is
\[
 \begin{split}
 &-\kappa(A,B)-\kappa(C,D)-\kappa(C,B)
       -\kappa(C_\beta,B_\beta)
       +\kappa(A+C_\beta,B_\beta+D)\\
 &\hspace{1cm}=
   \kappa(A,D)-\kappa(C,B)
       -\kappa(A,\gamma^2_\beta)
       +\kappa(\gamma^1_\beta,D).
 \end{split}
\]
Substitution of~\eqref{eq:cross-characters} gives~\eqref{eq:transported-product}.
\end{proof}

The product $\star$ is associative by construction. On elements regular at $v=1$ it specializes to the ordinary tensor product multiplication. We filter $A_1\otimes A_2$ by the $J$-weight of the right factor, as in~\cite[Corollary~4.3]{Tensor}. The space $H=\bigcap_{i\in J}\ker\Delta(E_i)$ of \emph{diagonal highest vectors} inherits this filtration. For a dominant weight $\mu$ write $\mu_i=\langle\alpha_i^\vee,\mu\rangle$, let $H_\mu(A_2)$ be the space of highest vectors of weight $\mu$ in $A_2$, and set $K_\mu^{(1)}=\bigcap_{i\in J}\ker(E_i^{\mu_i+1}:A_1\to A_1)$.

\begin{corollary}\label{cor:graded-highest-algebra}
The right-weight filtration is multiplicative, and $H$ is a filtered subalgebra. Projection to right weight $\mu$ in filtration degree $\mu$ gives an algebra isomorphism
\[ \operatorname{gr}_{\rm rt}H \ \simeq\ \bigoplus_{\mu\ {\rm dominant}} K_\mu^{(1)}\otimes H_\mu(A_2). \]
In $\operatorname{gr}_{\rm rt}(A_1\otimes A_2)$, and hence in this subalgebra, homogeneous tensors $a\otimes b$ and $c\otimes d$ of factor exchange degrees $(A,B)$ and $(C,D)$ multiply by the rule
\[ (a\otimes b)(c\otimes d)=v^{\kappa(A,D)-\kappa(C,B)}\,ac\otimes bd. \]
\end{corollary}

\begin{proof}
For homogeneous tensors, the term of~\eqref{eq:transported-product} indexed by $\beta$ has right weight $\wt_J(b)+\wt_J(d)-\beta$. Thus the product preserves the filtration, and its component at $\beta=0$ gives the stated multiplication. The map $S$ takes $H$ onto the joint raising kernel in $A_{12}$. This kernel is graded by exchange degree, so the product rule~\eqref{eq:centered-rule} makes it a subalgebra.

By~\eqref{eq:joint-kernel-basis}, the $T(L_\delta)$ with $\delta$ highest form a basis of $H$. Their leading tensors are $L_\eta\otimes L_\epsilon$ for $(\eta,\epsilon)=\Phi_J(\delta)$ by Theorem~\ref{thm:quantum-filtered-rsk}. Since these tensors are distinct, no cancellation is possible at any maximal right weight in a finite linear combination. Hence the filtration step at $\mu$ is spanned by the basis vectors of leading right weight $\le_J\mu$. The kernel of its projection to weight $\mu$ is the sum of the steps at $\nu<_J\mu$.

The leading tensors of right weight $\mu$ are precisely those with $\epsilon$ highest of weight $\mu$ and $\varepsilon_i(\eta)\le\mu_i$ for all $i\in J$, by~\eqref{eq:tensor-lengths}. Applying~\eqref{eq:joint-kernel-basis} in each factor gives the required basis of $K_\mu^{(1)}\otimes H_\mu(A_2)$.
\end{proof}

\subsubsection{Relation with braided tensor products}

We now twist multiplication as in Section~\ref{sec:twists} so that it intertwines the quantum group action. For $r=1,2$ let $G_r^{\mathbb Q}$ be the rational exchange grading group of the chosen realization of $A_r$. Choose a rational bilinear form $\eta_r$ on $G_r^{\mathbb Q}$ satisfying
\[ \eta_r(\gamma_i^r,A)=(h_i^r)^*(A),\qquad \eta_r(A,\gamma_i^r)=-h_i^r(A). \]
Write $A_r^{\eta_r}$ for $A_r$ with multiplication $x\cdot_{\eta_r}y=v^{\eta_r(\deg x,\deg y)}xy$ on homogeneous elements. After adjoining a common fractional power of $v$, these are $U_v(\mathfrak g_J)$-module algebras.

For weight vectors $b\in A_2$ and $c\in A_1$ our convention gives the braiding
\[ c_{2,1}(b\otimes c) =v^{(\wt b,\wt c)}\Theta(c\otimes b). \]
See~\cite[\S32.2]{LusztigQuantum} and, for this convention in type $A$, \cite[\S3]{BrundanDual}. The \emph{braided tensor product} applies $c_{2,1}$ to the middle two factors of $a\otimes b\otimes c\otimes d$ before multiplying in the two algebras.

\begin{proposition}\label{prop:braided-algebra-identification}
For factor exchange degrees $A,C\in G_1^{\mathbb Q}$ and $B,D\in G_2^{\mathbb Q}$, the bilinear form
\begin{equation}\label{eq:glued-product-twist}
 \eta_{12}\bigl((A,B),(C,D)\bigr)
 =\eta_1(A,C)+\eta_2(B,D)+(\wt B,\wt C)-\kappa(A,D)+\kappa(C,B)
\end{equation}
descends to the rational exchange grading of the amalgamation.
It makes $A_{12}^{\eta_{12}}$ a $U_v(\mathfrak g_J)$-module algebra, and $S$ gives an algebra isomorphism
\[ A_1^{\eta_1}\mathbin{\underline\otimes} A_2^{\eta_2} \xrightarrow{\ \sim\ } A_{12}^{\eta_{12}}, \]
where the underlined tensor product denotes the braided product just
defined. The assertion holds over $\mathbb Q(v^{1/N})$, where $N$
clears the denominators of the compatible forms, the twists, and the weight pairing on the respective integral lattices.
\end{proposition}

\begin{proof}
Write $e_i^{(1)}=(\gamma_i^1,0)$ and $e_i^{(2)}=(0,\gamma_i^2)$. For either choice $e=e_i^{(a)}$, equations~\eqref{eq:tw2} and~\eqref{eq:cross-characters} give
\[
\begin{aligned}
 \eta_{12}(e,(C,D))&=(h_i^1)^*(C)+(h_i^2)^*(D),\\
 \eta_{12}((A,B),e)&=-h_i^1(A)-h_i^2(B).
\end{aligned}
\]
Here we used $(\alpha_i,\lambda)=d_i\langle\alpha_i^\vee,\lambda\rangle$. Thus $e_i^{(2)}-e_i^{(1)}$ lies in both radicals, which proves descent by Proposition~\ref{prop:grading}. By~\eqref{eq:embedded-characters} the same identities are precisely the twist conditions for the amalgamation.

In the summand indexed by $\beta$ in~\eqref{eq:product-theta-components}, the scalar from the braiding and the two twisted products is a power of $v$. By~\eqref{eq:tw2} its exponent is
\[
\begin{aligned}
 &(\wt B,\wt C) +\eta_1(A,C+\gamma_\beta^1) +\eta_2(B-\gamma_\beta^2,D)\\
 &\qquad=(\wt B,\wt C)+\eta_1(A,C)+\eta_2(B,D)-h_\beta^1(A)-(h_\beta^2)^*(D).
\end{aligned}
\]
By \eqref{eq:glued-product-twist}, it equals the exponent in
\eqref{eq:transported-product} plus
$\eta_{12}((A,B),(C,D))$. This is exactly the product transported
from $A_{12}^{\eta_{12}}$ by $T$. The field extension is finite
because the grading groups are finitely generated and all the forms
are rational.
\end{proof}

\subsection{Associativity of the factorization}
\label{sec:quantum-associativity-general}

Let $\Sigma_1,\ldots,\Sigma_m$ satisfy the hypotheses of Section~\ref{sec:seed-framework} for the same set $J$ of colors. By a \emph{cut} of an interval $K$ we mean a decomposition $K=L\sqcup R$ into two nonempty intervals with $L$ preceding $R$. In each interval, the surviving vertices of $J$ are those of its last factor. We amalgamate the two interval seeds along these vertices. The seed hypotheses persist at each step by~\cite[Lemma~5.1]{Tensor}.

For $K=[a,b]$, write $\Sigma_K$ for the reference seed of the ordered amalgamation of $\Sigma_a,\ldots,\Sigma_b$. Its matrix and the coordinate changes are independent of parenthesization by~\cite[Theorem~5.3]{Tensor}. In particular, the binary crystal factorizations have the common composite
\begin{equation}\label{eq:assoc-common-phi}
 \Phi_{[1,m]}:\mathcal B(\Sigma_{[1,m]})\xrightarrow{\sim}
       \mathcal B(\Sigma_1)\otimes\cdots\otimes\mathcal B(\Sigma_m).
\end{equation}
\subsubsection{Tensor product bars and upper global bases}

For a module $V$ with an upper global basis, write $V_{R_{\mathbb Q}}$ for its Laurent form, $\mathcal L_V$ for its upper crystal lattice and $\psi_V$ for its bar. A \emph{based module isomorphism} is a module isomorphism that carries one upper global basis onto the other.

\begin{lemma}
\label{lem:assoc-global-naturality}
Let $V_1,\ldots,V_m$ be integrable $U_v(\mathfrak g_J)$-modules with upper global bases.
Suppose that for one parenthesization the tensor product upper crystal lattice, its conjugate under the tensor product bar and the tensor product of the $R_{\mathbb Q}$-forms constitute a balanced triple.
\begin{enumerate}
\item Under the usual tensor product identifications, all parenthesizations give the same bar, upper crystal lattice and Laurent form. In particular, the upper global basis element $G(b_1\otimes\cdots\otimes b_m)$ indexed by any tuple of crystal elements is independent of parenthesization.
\item If $V\otimes W$ has such a balanced triple and $f:V\to V'$, $g:W\to W'$ are based module isomorphisms, then $f\otimes g$ is based. It sends $G(b\otimes c)$ to $G(f_*b\otimes g_*c)$, where $f_*,g_*$ are the induced crystal maps.
\item Between modules with balanced triples, at most one linear map induces a prescribed bijection of crystal bases, commutes with the bars and identifies the upper crystal lattices and Laurent forms. Such a map carries each upper global basis element to the one indexed by its image in the crystal.
\end{enumerate}
\end{lemma}

\begin{proof}
For three factors the upper crystal lattice and Laurent form are ordinary tensor products. Lusztig's identity for the quasi-$R$-matrix identifies the two tensor product bars~\cite[Proposition~4.2.4 and \S27.3.6]{LusztigQuantum}. The identity applies even when weight spaces are infinite dimensional, since each tensor belongs to a tensor product of finite-dimensional submodules. Any two parenthesizations are related by successive reassociations of three factors, so all three structures agree. Uniqueness in the balanced triple gives the same upper global basis.

Equivariance gives $(f\otimes g)\Theta_{V,W}=\Theta_{V',W'}(f\otimes g)$, so $f\otimes g$ identifies the tensor product bars as well as the lattices and Laurent forms. In a balanced triple, each crystal basis element has a unique lift in the intersection of the three forms. Thus a map identifying the triples and inducing a given crystal bijection must send each lift to the lift of its image.
\end{proof}

\subsubsection{The iterated factorization}

For a cut $K=L\sqcup R$, let
\[ T_{L,R}:Q(\Sigma_K)\longrightarrow Q(\Sigma_L)\otimes Q(\Sigma_R) \]
be the normalized binary factorization. Write $\Phi_{L,R}$ for
its tropical factorization. A parenthesization $\mathsf T$ determines a final cut $K=L\sqcup R$ and parenthesizations $\mathsf T_L,\mathsf T_R$ of the two intervals. We define
\begin{equation}\label{eq:assoc-recursive-T}
 T_{\mathsf T}=(T_{\mathsf T_L}\otimes T_{\mathsf T_R})T_{L,R},
 \qquad T_{\{a\}}=\operatorname{id}.
\end{equation}
Use the same convention for the composite tropical map
$\Phi_{\mathsf T}$. We identify the targets by the usual tensor
associators.

\Needspace{21\baselineskip}
\begin{theorem}
\label{thm:quantum-associativity-general}
For the ordered list above, the map
\[ T_{\mathsf T}:Q(\Sigma_{[1,m]})\longrightarrow Q(\Sigma_1)\otimes\cdots\otimes Q(\Sigma_m) \]
is independent of the parenthesization $\mathsf T$. Denote it by $T_{[1,m]}$, and use $T_K$ for the analogous map on an interval $K$.
If $\Phi_{[1,m]}(\delta)=(\delta_1,\ldots,\delta_m)$, then
\begin{equation}\label{eq:assoc-global-formula}
 T_{[1,m]}(L_\delta)
  =G\bigl([L_{\delta_1}]\otimes\cdots\otimes[L_{\delta_m}]\bigr).
\end{equation}
The map intertwines the $U_v(\mathfrak g_J)$-actions and the bars, identifies the upper crystal lattices and Laurent forms, and induces~\eqref{eq:assoc-common-phi} on crystals. It preserves every additive grading for which the selected raising degrees agree across all factors, in particular the total $J$-weight.

For each cut $K=L\sqcup R$ we have
\begin{equation}\label{eq:assoc-all-cuts}
 T_K=(T_L\otimes T_R)T_{L,R}.
\end{equation}
For three consecutive intervals $A,B,C$ this gives
\begin{equation}\label{eq:assoc-triple-identity}
 (T_{A,B}\otimes1)T_{A\cup B,C}
       =(1\otimes T_{B,C})T_{A,B\cup C}.
\end{equation}
For four intervals the five parenthesizations give the same map under the usual associators, so the pentagon commutes.
\end{theorem}

\begin{proof}
By Theorem~\ref{thm:main}, $T_{L,R}$ is a based module isomorphism inducing $\Phi_{L,R}$. We induct on the number of factors. By induction and Lemma~\ref{lem:assoc-global-naturality}, $T_{\mathsf T_L}\otimes T_{\mathsf T_R}$ is based. Thus the composite~\eqref{eq:assoc-recursive-T} is based and induces
$(\Phi_{\mathsf T_L}\otimes\Phi_{\mathsf T_R})\Phi_{L,R}=\Phi_{[1,m]}$
by~\eqref{eq:assoc-common-phi}. All parenthesizations give the same balanced triple by Lemma~\ref{lem:assoc-global-naturality}. Hence the image of $L_\delta$ is the unique upper global basis element in~\eqref{eq:assoc-global-formula}.

The assertions about the actions, bars, lattices, Laurent forms and gradings hold for each binary factorization and pass to the composite. Choosing the prescribed cut last gives~\eqref{eq:assoc-all-cuts}. Applying this twice gives~\eqref{eq:assoc-triple-identity} and hence compatibility for four intervals. The proof takes place on the intrinsic modules, so the coefficient extensions may vary from cut to cut.
\end{proof}

At $v=1$ each inverse binary map specializes to the classical factorization by Theorem~\ref{thm:quantum-filtered-rsk}. We thus recover on the regular middle algebras the parenthesization independence of~\cite[Theorem~5.6]{Tensor}.

\begin{corollary}\label{cor:adjacent-freezing}
Let $\Phi_{[1,m]}(\delta)=(\delta_1,\ldots,\delta_m)$. In the reference chart the expansion of $L_\delta$ has zero displacement at every joining vertex if and only if
\[ \nu_i(\delta_a)\ge\varphi_i(\delta_{a+1})\qquad(i\in J,\ 1\le a<m). \]
The criterion also holds when some or all of the selected Cartan components are affine.
\end{corollary}
\begin{proof}
The displacement support is independent of the coefficient extension by~\cite[Corollary~2.6]{FeiLiu}, so we may choose the extensions afresh at each cut. Write $b_a=\delta_a\otimes\cdots\otimes\delta_m$. Cut off the first factor. By Proposition~\ref{prop:joining-displacements}, vanishing at the first set of joining vertices is equivalent to $\nu_i(\delta_1)\ge\varphi_i(b_2)$ for all $i$. In the terms with zero displacement there, the displacements of the two factors vary independently, with coefficients given by their products. Taking displacement zero in the first factor shows that every displacement in the suffix occurs. Iterating, we obtain the equivalent conditions $\nu_i(\delta_a)\ge\varphi_i(b_{a+1})$ for $a<m$.

By~\eqref{eq:tensor-lengths},
\[ \varphi_i(b_a)=\varphi_i(\delta_a)+[\varphi_i(b_{a+1})-\varepsilon_i(\delta_a)]_+ . \]
Thus the adjacent inequalities are necessary. Conversely, $\nu_i(\delta_a)\le\varepsilon_i(\delta_a)$ since in an $i$-sink chart the leading exponent at $i$ is $\varepsilon_i(\delta_a)$. Under the adjacent inequalities, descending induction from $b_m=\delta_m$ now gives $\varphi_i(b_a)=\varphi_i(\delta_a)$ for all $a$.
\end{proof}

\subsubsection{Right-weight filtrations for all cuts}

For a cut after $c$, the total weight of the factors to its right is $\rho_c(\delta_1,\ldots,\delta_m)=\sum_{a>c}\wt_J(\delta_a)$. This defines a filtration on the tensor product. On the amalgamation we use the right-weight filtration for the final cut $[1,c]\,|\,[c+1,m]$.

\begin{corollary}
\label{cor:assoc-simultaneous-filtrations}
Both $T_{[1,m]}$ and its inverse preserve the right-weight filtration for every cut $c=1,\ldots,m-1$. For the cut $L|R$, the map induced by $T_{[1,m]}$ on the associated graded spaces is the binary shear followed by $T_L\otimes T_R$. The map identifies intersections of filtration steps and hence the \emph{multi-Rees modules}, the direct sums of these intersections indexed by tuples of weights.

Suppose $\Phi_{[1,m]}(\delta)=(\delta_1,\ldots,\delta_m)$. For every term $L_{\eta_1}\otimes\cdots\otimes L_{\eta_m}$ in the expansion of $T_{[1,m]}(L_\delta)$ we have
\[ \rho_c(\eta_1,\ldots,\eta_m)\le_J \rho_c(\delta_1,\ldots,\delta_m)\qquad(1\le c<m). \]
The coefficient of
$L_{\delta_1}\otimes\cdots\otimes L_{\delta_m}$ is one.
Every other tuple has a strict inequality for at least one cut and has coefficient in $u\mathbb Z[u]$. The inverse expansion of the matching pure tensor has leading term $L_\delta$ and satisfies the same bounds at every cut.
\end{corollary}

\begin{proof}
For each cut, choose a parenthesization with that cut last. The binary factorization preserves its right-weight filtration, and the two interval maps preserve their respective total weights. Equation~\eqref{eq:assoc-all-cuts} proves the assertions about filtrations and their intersections.

We prove the coefficient bounds by induction on $m$, in both directions. A correction at the final cut gives a strict inequality there because the two interval maps preserve total weight. If the final cut contributes its leading term, any correction within either interval gives a strict inequality at an internal cut by induction. Thus only the leading terms at every stage contribute to the prescribed tuple, with coefficient one. Every other contribution contains a factor in $u\mathbb Z[u]$ by Corollary~\ref{cor:highest-coefficients}, and their finite sum belongs to the same ideal.
\end{proof}

\subsection{Compatible forms and multiplication for an ordered list}

Suppose the reference seed for the entire list admits a rational compatible form $\Lambda$. We adjoin a fractional power of $v$ if necessary. Using the shear for the full list, we transport $\Lambda$ to the direct sum of the factor exponent lattices. For each interval $K$ we restrict to the summands indexed by $K$ and pull back by the shear for $K$. Denote this form by $\Lambda_K$ and the corresponding quantum upper cluster algebra by $\mathcal U_K$. For a singleton we write $\mathcal U_a=\mathcal U_{\{a\}}$.

\begin{lemma}\label{lem:assoc-coherent-forms}
Every $\Lambda_K$ is compatible with the interval seed and the
prescribed symmetrizers, independently of parenthesization.
For $a<b$, the pairing of the two factor lattices descends to a
bilinear pairing $\kappa_{ab}$ of their exchange degrees.
\end{lemma}

\begin{proof}
Let $j_K$ map an interval exponent to the full exponent lattice by applying the shear for $K$, extending by zero in the other factors and applying the inverse shear for the full list. Choose a parenthesization containing $K$. At each subsequent amalgamation the exchange row $r_u^K$ at a mutable vertex $u$ of $K$ maps to the corresponding row of the larger seed. The shear leaves the coordinate at $u$ unchanged because $u$ is already mutable. Hence $j_K(r_u^K)=r_u$ in the full seed and $(j_Kz)_u=z_u$ for every interval exponent $z$. Thus
\[ \Lambda_K(r_u^K,z)=\Lambda(r_u,j_Kz)=-d_u z_u. \]
This verifies compatibility. The shears are independent of parenthesization, so the forms are as well. An exponent supported outside $K$ has zero coordinate at $u$ after the inverse shear. By compatibility it pairs trivially with $r_u$. Taking singleton intervals proves that each $\kappa_{ab}$ descends to exchange degrees.

Restrict the full form to $[a,b]$ and take the cut $[a,b-1]\,|\,\{b\}$. The boundary characters add across this cut by~\eqref{eq:embedded-characters}, and the common raising degree of the left interval may be represented in position $a$. Thus the binary identities~\eqref{eq:cross-characters} give
\begin{equation}\label{eq:list-cross-characters}
 \kappa_{ab}(A,\gamma_i^b)=h_i^a(A),\qquad
 \kappa_{ab}(\gamma_i^a,B)=-(h_i^b)^*(B).
\end{equation}
\end{proof}

Let $S_{[1,m]}=T_{[1,m]}^{-1}$ and let $\jmath_a$ be the composite embedding from $\mathcal U_a$ to $\mathcal U_{[1,m]}$ for a chosen parenthesization. The unit spans a trivial based submodule. Hence a tensor with $L_g$ in position $a$ and units elsewhere belongs to the tensor product upper global basis. By~\eqref{eq:assoc-global-formula},
\begin{equation}\label{eq:assoc-original-embeddings}
 \jmath_a(L_g)=
 L_{\Phi_{[1,m]}^{-1}(0,\ldots,0,g,0,\ldots,0)}.
\end{equation}
In particular, the embeddings are independent of parenthesization.

\begin{corollary}
\label{cor:assoc-ordered-product}
For the compatible forms of Lemma~\ref{lem:assoc-coherent-forms} and homogeneous $b_a\in\mathcal U_a$ of exchange degrees $A_a$,
\begin{equation}\label{eq:assoc-ordered-product}
 S_{[1,m]}(b_1\otimes\cdots\otimes b_m)
 =v^{-\sum_{a<b}\kappa_{ab}(A_a,A_b)}
     \jmath_1(b_1)\cdots\jmath_m(b_m).
\end{equation}
Each $\jmath_a$ is a based algebra embedding.  Thus both the
ordered product and its normalizing scalar are independent of
parenthesization.
\end{corollary}

\begin{proof}
The binary factor embeddings preserve multiplication and the bases of lifts. Their composites agree by~\eqref{eq:assoc-original-embeddings}. Apply~\eqref{eq:ordered} at each cut. By bilinearity the exponent at that cut is the negative sum of the pairings between degrees on opposite sides. Each pair $a<b$ occurs once, at the cut that first separates the two positions. Summing gives~\eqref{eq:assoc-ordered-product}.
\end{proof}

If a compatible form exists only after adjoining coefficients, we apply~\eqref{eq:assoc-ordered-product} to homogeneous lifts. The resulting translation class is independent of the lifts by Proposition~\ref{prop:quantum-ordered-product} and Theorem~\ref{thm:quantum-associativity-general}.

\begin{theorem}
\label{prop:coherent-braided-algebras}
Use the compatible forms of Lemma~\ref{lem:assoc-coherent-forms} and choose for each factor a rational twist $\eta_a$ as in Proposition~\ref{prop:braided-algebra-identification}. For an interval $K$ and tuples of factor exchange degrees $\mathbf A=(A_a)_{a\in K}$, $\mathbf C=(C_a)_{a\in K}$, define
\begin{equation}\label{eq:iterated-product-twist}
\begin{split}
 \eta_K(\mathbf A,\mathbf C)
  ={}&\sum_{a\in K}\eta_a(A_a,C_a)+\sum_{\substack{a<b\\a,b\in K}}
       \bigl((\wt A_b,\wt C_a)-\kappa_{ab}(A_a,C_b)+\kappa_{ab}(C_a,A_b)\bigr).
\end{split}
\end{equation}
This form descends to the rational exchange grading of $\Sigma_K$ and makes $\mathcal U_K^{\eta_K}$ a $U_v(\mathfrak g_J)$-module algebra. For every cut $K=L\sqcup R$ it satisfies~\eqref{eq:glued-product-twist} with factor twists $\eta_L,\eta_R$. The resulting algebra isomorphism
\[ S_K=T_K^{-1}:\mathop{\underline{\bigotimes}}_{a\in K}\mathcal U_a^{\eta_a} \xrightarrow{\ \sim\ } \mathcal U_K^{\eta_K} \]
is independent of parenthesization. A single field extension $\mathbb Q(v^{1/N})$ suffices for all intervals.
\end{theorem}

\begin{proof}
Write $\mathbf A_L$ for the restriction of $\mathbf A$ to $L$, and similarly for the other tuples. At a cut $K=L\sqcup R$, Lemma~\ref{lem:assoc-coherent-forms} gives
\[ \kappa_{L,R}(\mathbf A_L,\mathbf C_R) =\sum_{a\in L,\ b\in R}\kappa_{ab}(A_a,C_b), \qquad \wt(\mathbf A_L)=\sum_{a\in L}\wt A_a. \]
Separating the sum in \eqref{eq:iterated-product-twist} into pairs
inside $L$, inside $R$, and crossing $L|R$ gives
\[
\begin{split}
 \eta_K(\mathbf A,\mathbf C)
  ={}&\eta_L(\mathbf A_L,\mathbf C_L)
      +\eta_R(\mathbf A_R,\mathbf C_R)
      +(\wt\mathbf A_R,\wt\mathbf C_L)\\
     &-\kappa_{L,R}(\mathbf A_L,\mathbf C_R)
      +\kappa_{L,R}(\mathbf C_L,\mathbf A_R).
\end{split}
\]
By induction the forms for $L$ and $R$ descend to their grading groups, so Proposition~\ref{prop:braided-algebra-identification} gives descent for $K$. Represent the common raising degree $\gamma_i^K$ in the first factor for the first equality below and in the last factor for the second. By~\eqref{eq:list-cross-characters} we obtain
\[ \eta_K(\gamma_i^K,\mathbf C) =\sum_{a\in K}(h_i^a)^*(C_a),\qquad \eta_K(\mathbf A,\gamma_i^K) =-\sum_{a\in K}h_i^a(A_a). \]
The interval characters and weights are sums of the corresponding factor characters and weights, so these are precisely the twist identities~\eqref{eq:tw2} for $K$.

Proposition~\ref{prop:braided-algebra-identification} now applies at each cut. The hexagon identities for the braiding~\cite[\S32.2]{LusztigQuantum} identify the braided products under the usual tensor associator. Iterating the binary isomorphisms gives $S_K$, independently of parenthesization by Theorem~\ref{thm:quantum-associativity-general}. Formula~\eqref{eq:iterated-product-twist} gives the same independence for $\eta_K$. Finally, choose $N$ to clear the denominators of all the forms and the weight pairing on finite generating sets for the respective lattices.
\end{proof}

\begin{corollary}\label{cor:prescribed-list-forms}
Fix rational compatible forms on the original factors of an ordered list of
length $m\ge2$, with the prescribed symmetrizing integers. A rational
compatible form inducing all of them exists precisely when
$h_j^a(\gamma_i^a)$ is independent of $a$ for each $i,j\in J$.
When it exists, the mixed pairings for $a<b$ may be chosen independently among the solutions of~\eqref{eq:list-cross-characters}. Write $r_a=\dim_{\mathbb Q}(G(\Sigma_a)\otimes\mathbb Q)-|J|$. The affine space of extensions has dimension $\sum_{a<b}r_ar_b$. In particular, the extension is unique precisely when at most one $r_a$ is positive.

When the rational criterion holds, let $N_{ab}$ be the least denominator of an
extension for factors $a<b$ in that order, as computed after Corollary~\ref{cor:integral-prescribed-forms}. The
least denominator for the full list is
$\operatorname{lcm}_{a<b}N_{ab}$.
\end{corollary}
\begin{proof}
Necessity follows from~\eqref{eq:list-cross-characters} and Proposition~\ref{prop:prescribed-factor-forms}.

Conversely, choose for each pair a solution of~\eqref{eq:list-cross-characters}.
In full shear coordinates use the prescribed forms on the factor
lattices and these pairings between factors, extending by alternation.
At a cut $L|R$ the mixed pairing is the sum of $\kappa_{ab}$ over
$a\in L,b\in R$. Identifying the raising degree in any two positions
of one interval leaves its pairing with the other interval unchanged,
by~\eqref{eq:list-cross-characters}. These identifications generate
the internal gluing relations by Proposition~\ref{prop:grading}.
The sum thus descends to the two interval gradings. Since their boundary
characters add, it satisfies the binary identities at the cut.
Applying Proposition~\ref{prop:prescribed-factor-forms} inductively proves compatibility. The same proposition gives dimension $r_ar_b$ for each independent choice of $\kappa_{ab}$, so the dimensions add.

The full shear is an integral lattice isomorphism. Hence a positive
integer clears the denominators of the full form precisely when it
clears those of the factor forms and all mixed pairings. The forced
values on the saturated lattices in~\eqref{eq:integral-prescribed-forms}
show that any such integer is divisible by every $N_{ab}$. Choosing
each mixed pairing with its least denominator attains their least
common multiple.
\end{proof}

If we are free to choose the forms on the factors, the Cartan matrix alone gives a denominator bound. Suppose each of the $m$ factor matrices admits an integral compatible form for its prescribed symmetrizers. Let $e$ be the exponent of $\mathbb Z^J/C_J^{\mathsf T}\mathbb Z^J$, with $e=1$ for the trivial group. Then the full seed admits a compatible form with values in $e^{-1}\mathbb Z$ for the same symmetrizers, independently of $m$.

Indeed, amalgamate successively at $[1,a]\,|\,\{a+1\}$. In the coordinates of the full shear, the new row of color $i$ represents $-\gamma_i^a+\gamma_i^{a+1}$ modulo the original mutable rows and the rows from earlier cuts, by Proposition~\ref{prop:grading}. By adding integral combinations of these earlier rows, we may therefore replace the new rows by adjacent differences of representatives of the raising degrees. The $j$th coroot coordinate of $\rho_b$ vanishes on each original row and takes the value $\delta_{ab}c_{ji}$ on the difference for $(a,i)$. Thus the column lattice contains every vector supported on the new rows and divisible by $e$. The inverse row operations preserve this sublattice.

Let $E$ be the full exchange matrix with mutable set $U$ and vertex set $V$. By Proposition~\ref{prop:compatible-lattice} the factor columns realize the original mutable coordinates of each vector in $D\mathbb Z^U$. The difference is supported on the new rows, so $eD\mathbb Z^U\subseteq E\mathbb Z^V$. The same proposition gives an integral form for $eD$. Dividing it by $e$ gives the desired form.

\section{Quantum factorization for \texorpdfstring{$G\times G$}{G x G}}\label{sec:group-square}

Let $G$ be a connected, simply connected complex semisimple group with a fixed pinning. We form the $\tau$-amalgamation of two copies of its standard double Bruhat seed along all frozen vertices. We compute the unique compatible form inducing the standard form on each copy and identify the upper global basis for the two diagonal regular actions. At $v=1$ we recover the coordinate ring of $G\times G$.

\subsection{The two regular actions}

Let $I$ index the simple roots $\alpha_i$ and fundamental weights $\omega_i$, and let $C_G$ be the Cartan matrix. The longest Weyl group element $w_0$ defines an involution $i\mapsto i^*$ by $w_0\alpha_i=-\alpha_{i^*}$. Write $P_G,Q_G$ for the weight and root lattices, respectively. In this section we normalize the Weyl-invariant form $(\, ,\,)$ by $(\alpha_i,\alpha_i)=2d_i^\circ$, with the symmetrizing integers $d_i^\circ$ relatively prime on each simple component. The coordinate ring has parameter $q=v^2$, so $q_i=q^{d_i^\circ}=v^{2d_i^\circ}$ and the seed has $d_i=2d_i^\circ$ at each vertex of type $i$. Thus the form of Section~\ref{sec:seed-framework} on each copy of $P_G$ is twice the form used here.

Let $\mathfrak g=\operatorname{Lie}(G)$, and write $A_q=\mathcal O_q(G)$ over $\mathbb Q(v)$. We use the seed $\Sigma_G$ for $(w_0,w_0)$ in the Berenstein--Zelevinsky orientation~\cite[\S8]{BZ}. For a finite-dimensional type-one $U_q(\mathfrak g)$-module $V$, a vector $w\in V$ and a covector $\xi\in V^*$, the matrix coefficient $c(z)=\xi(zw)$ has \emph{biweight} $(\gamma,\delta)$ if $w$ has weight $\delta$ and $\xi$ vanishes outside the weight space of $\gamma$. For extremal weights $\gamma,\delta$ in the same Weyl orbit, write $\Delta_{\gamma,\delta}$ for the corresponding generalized minor. The frozen minors are
\[ \Delta_i^+=\Delta_{\omega_i,w_0\omega_i},\qquad \Delta_i^-=\Delta_{w_0\omega_i,\omega_i}\qquad(i\in I). \]
For simple $G$, Qin and Yakimov show that the quantized coordinate ring is the quantum upper cluster algebra of $\Sigma_G$ with polynomial frozen variables~\cite[Theorem~6.4]{QinYakimovGroup}. Oya, Qin and Yakimov establish the integral version over $\mathbb Z[q^{\pm1/2}]$~\cite[Theorem~4.1]{OQYGroup}. Extending scalars to $\mathbb Q(v)$ and taking the tensor product over the simple components gives $A_q$.

Write $e_i,f_i$ for the Chevalley generators of $U_q(\mathfrak g)$. The two raising operators on matrix coefficients are
\[ (e_i^L c)(z)=c(f_i z),\qquad (e_i^R c)(z)=c(ze_i). \]
They raise $\gamma$ and $\delta$, respectively. For the first action we turn the right action on covectors into a left action using the anti-involution that exchanges $e_i,f_i$ and fixes $K_i$. In this orientation the left raising operator corresponds to the frozen minor $\Delta^-_{i^*}$, and the right one to $\Delta^+_{i^*}$~\cite[Proposition~11.2]{FeiLiu}.

Take $J=\{\Delta_i^+,\Delta_i^-:i\in I\}$. Its boundary Cartan matrix is $C_G\oplus C_G$, and the partner map $\sigma$ interchanges $\Delta_i^+$ with $\Delta_{i^*}^-$. Weng's Donaldson--Thomas transformation gives reddening~\cite[Theorem~1.1]{WengDT}. Both regular actions are integrable, and every frozen minor occurs as a sink by~\cite[Proposition~11.2]{FeiLiu}. Thus the colors have exact partners by~\cite[Theorem~8.1 and Corollary~10.2]{FeiLiu}. The left $i$-coroot has values $-1,1$ on $\Delta^-_{i^*},\Delta_i^+$, respectively. The right $i$-coroot has the same values on $\Delta^+_{i^*},\Delta_i^-$. These weights give the stated permutation. Reversing the sign of the exchange matrix interchanges sources and sinks and preserves $\sigma$. Write $\Phi_{12}$ for the tropical factorization in the order $1,2$. At the surviving right vertex $f_c$ of color $c$, the shear~\eqref{eq:shear} gives $\Phi_{12}(\mathbf e_{f_c})=(\mathbf e_{\sigma(c)},\mathbf e_c)$.

Define a linear map $D_G:A_q\to A_q$ on each biweight space by
\begin{equation}\label{eq:group-square-rescaling}
 D_G(c)=q^{((\delta,\delta)-(\gamma,\gamma))/4}c
 \qquad \bigl(c\text{ of biweight }(\gamma,\delta)\bigr).
\end{equation}
The exponent of $v$ is integral because $\delta-\gamma\in Q_G$, the root lattice is even and $(Q_G,P_G)\subseteq\mathbb Z$. By~\cite[Theorem~11.1 and Proposition~11.2]{FeiLiu}, $D_G$ intertwines the cluster bar with the coordinate-ring bar and the boundary actions with the two regular actions. It carries the global cluster basis to Kashiwara's upper global basis of $A_q$. We denote the crystal residue of $D_G(L_x)$ by $b_x$ and the corresponding upper global basis element by $G^{\rm up}(b_x)$~\cite[\S7.3]{KashiwaraGlobal}. Thus $D_G(L_x)=G^{\rm up}(b_x)$.

\subsection{The compatible form and the tensor basis}

\begin{corollary}\label{lem:square-compatible-form}
Suppose $\Sigma$ satisfies the boundary hypotheses of Section~\ref{sec:seed-framework}, its exchange matrix has full row rank and every frozen vertex is selected. Each rational compatible form on $\Sigma$ extends uniquely to the full $\tau$-amalgamation of two copies of $\Sigma$ with that form on both copies.
\end{corollary}

\begin{proof}
The dimension of the rational exchange grading is the number of
frozen vertices. The coroot coordinates of the selected raising degrees are the columns of the nonsingular Cartan matrix. Since all frozen vertices are selected, these degrees form a basis.
The two copies satisfy the criterion of Proposition~\ref{prop:prescribed-factor-forms},
and both quotient spaces in that proposition vanish.
\end{proof}

For biweights $A=(\gamma,\delta)$ and $B=(\gamma',\delta')$, write
$\langle A,B\rangle_G=(\gamma,\gamma')+(\delta,\delta')$.
Let $T_{12}$ be the intrinsic factorization over $\mathbb Q(v)$. For multiplication we use the embeddings $j_1,j_2$ induced by the unique extension of the standard group forms. We work over $\mathbb Q(v^{1/N})$, with $N$ determined in Proposition~\ref{prop:group-integral-denominator}.

\begin{theorem}\label{thm:group-square-factorization}
Let $g$ be a regular tropical point of the amalgamation with $\Phi_{12}(g)=(x,y)$. Then
\begin{equation}\label{eq:group-square-global}
 (D_G\otimes D_G)T_{12}(L_g)=G^{\rm up}(b_x\otimes b_y).
\end{equation}
The right side is the upper global basis element of the ordered tensor product for the two diagonal regular actions. Before applying $D_G$, the cross pairing of the unique compatible extension is $\kappa(A,B)=-\langle A,B\rangle_G$. Thus, for $a,b\in A_q$ of biweights $A,B$, respectively,
\begin{equation}\label{eq:group-square-product}
 T_{12}^{-1}(a\otimes b)=v^{\langle A,B\rangle_G}j_1(a)j_2(b).
\end{equation}
At $v=1$, after extending scalars to $\mathbb C$, $T_{12}$ identifies the full classical upper cluster algebra with $\mathcal O(G\times G)$. The same conclusions hold in the order $2,1$.
\end{theorem}

\begin{proof}
Theorem~\ref{thm:main} applies to the group seeds with the chosen $J$, so $T_{12}(L_g)$ belongs to the tensor product upper global basis for the cluster bars. Tensoring the two based isomorphisms $D_G$ gives~\eqref{eq:group-square-global} by Lemma~\ref{lem:assoc-global-naturality}.

The standard compatible form implies that the exchange matrix of $\Sigma_G$ has full row rank. By Corollary~\ref{lem:square-compatible-form} the extension exists and is unique. The raising degrees form a basis of the rational exchange grading, and their biweights $(\alpha_i,0)$ and $(0,\alpha_i)$ identify it with $(P_G\otimes_{\mathbb Z}\mathbb Q)^2$. For the left and right actions, respectively, the calculation in~\cite[proof of Proposition~11.2]{FeiLiu} with normalization~\eqref{eq:group-square-rescaling} gives the boundary characters
\[ h_i^L(A)=-(\alpha_i,\gamma),\qquad h_i^R(A)=-(\alpha_i,\delta). \]
The first identity of~\eqref{eq:cross-characters} therefore determines $\kappa(A,-)$ on a basis and gives $\kappa(A,B)=-\langle A,B\rangle_G$. Formula~\eqref{eq:ordered} yields~\eqref{eq:group-square-product}.

At $v=1$ the map $D_G$ specializes to the identity. Each factor admits an integral compatible form, so Proposition~\ref{prop:intrinsic-classical-fiber} with no auxiliary variables and~\cite[Proposition~4.7]{FeiLiu} identify its regular middle algebra with its classical upper cluster algebra. Over $\mathbb C$ this is $\mathcal O(G)$ by~\cite[Corollary~4.2]{OQYGroup}. The classical factorization $P_J$ identifies both the upper cluster algebras and their regular middle algebras~\cite[Theorems~3.3 and~4.1]{Tensor}. Hence the two algebras also coincide on the amalgamation, and Theorem~\ref{thm:quantum-filtered-rsk} identifies the specialization of $T_{12}$ with $P_J^{-1}$ on the whole algebra.
\end{proof}

In~\eqref{eq:group-square-global} we rescale each factor according to its own biweight. For $a,b$ of biweights $A=(\gamma,\delta)$, $B=(\gamma',\delta')$, formula~\eqref{eq:group-square-rescaling} gives $D_G(ab)=v^{(\delta,\delta')-(\gamma,\gamma')}D_G(a)D_G(b)$. The ordered formula~\eqref{eq:group-square-product} uses the unrescaled coordinate-ring multiplication.

\begin{proposition}\label{prop:group-integral-denominator}
Let $E:\mathbb Z^V\to\mathbb Z^U$ be the exchange matrix of the full $\tau$-amalgamation of $k\ge2$ group seeds, and let $m$ be the exponent of $P_G/Q_G$. Then $\operatorname{coker} E\simeq(P_G/Q_G)^{k-1}$. For the standard symmetrizers, the least possible denominator of a compatible form is $N=m/\gcd(m,2)$. The unique extension of the standard factor forms attains this minimum. In particular, an integral compatible form on the original vertices exists precisely when $m\mid2$.
\end{proposition}
\begin{proof}
The biweights of integral chart exponents lie in $L=\{(\gamma,\delta)\in P_G^2:\delta-\gamma\in Q_G\}$. For $A=(\gamma,\delta)$ and $B=(\gamma',\delta')$ in $L$, integrality of $(Q_G,P_G)$ gives $\langle A,B\rangle_G\equiv2(\gamma,\gamma')\pmod{\mathbb Z}$. If $m\mid 2n$, then $2nP_G\subseteq Q_G$, so $n\langle A,B\rangle_G\in\mathbb Z$. By Corollary~\ref{cor:prescribed-list-forms}, the standard factor forms extend uniquely to the list, and Theorem~\ref{thm:group-square-factorization} determines every mixed pairing. Since the factor forms and the shear are integral, this extension takes values in $n^{-1}\mathbb Z$.

To see why a smaller denominator is impossible, we compute the integral exchange grading. In a double reduced word for one group seed, write $p^+$ for the next occurrence of the unsigned root index at a mutable position $p$. The exchange row at $p$ has entry $\pm1$ at $p^+$ and vanishes beyond $p^+$~\cite[(8.7)]{BZ}. Since the successors are distinct, ordering the rows and their successor columns by successor position gives a triangular minor with diagonal entries $\pm1$. The exchange grading is therefore torsion-free. Its biweight map is an isomorphism over $\mathbb Q$. The integral image contains $(0,\alpha_i)$ from the right raising shifts and $(\omega_i,\omega_i)$ from any Laurent monomial of the principal minor $\Delta_{\omega_i,\omega_i}$. These generate $L$.

For $k$ copies, Proposition~\ref{prop:grading} identifies the exchange grading with $L^k$ modulo the adjacent differences of elements of $Q_G\oplus Q_G$. The sum of the biweights and the classes of the first $k-1$ modulo $Q_G\oplus Q_G$ give an isomorphism with $L\oplus(P_G/Q_G)^{k-1}$. Indeed, the first $k-1$ representatives can be chosen arbitrarily and the sum determines the last. Changing those representatives changes the tuple by a sum of adjacent differences. The exchange grading is the cokernel of $E^{\mathsf T}$, and $E$ has full row rank by the existence of a rational compatible form. Smith normal form therefore identifies $\operatorname{coker} E$ with the torsion subgroup $(P_G/Q_G)^{k-1}$ of the grading.

We compute the image of $D\mathbb Z^U$ in this cokernel component by component. On a simply laced component $D=2I$. On every other component the weight lattice modulo the root lattice has order at most two~\cite[Chapter~VI, Plates~II, III, VIII and~IX]{BourbakiRoot}, and the entries of $D$ are even. The image is therefore $(2(P_G/Q_G))^{k-1}$, of exponent $m/\gcd(m,2)$. By Proposition~\ref{prop:compatible-lattice}, every denominator annihilates this image, proving minimality. The same proposition identifies the minimum number of additional coefficient columns for an integral form with the minimum number of generators of this image.
\end{proof}

For $k$ group factors of biweights $A_1,\ldots,A_k$, the scalar in~\eqref{eq:assoc-ordered-product} is $v^{\sum_{a<b}\langle A_a,A_b\rangle_G}$. On a single factor~\eqref{eq:tw2} forces $\eta_G(A,B)=\langle A,B\rangle_G$. Since the selected weight pairing in~\eqref{eq:iterated-product-twist} is $2\langle\, ,\,\rangle_G$, the twist for $k$ factors is $\langle\sum_a A_a,\sum_b B_b\rangle_G$.

\subsection{Peter--Weyl multiplicities}

For a dominant weight $\lambda$, let $V(\lambda)$ be the simple $U_q(\mathfrak g)$-module of highest weight $\lambda$. The \emph{Peter--Weyl filtration} of $A_q$ has step $F_{\le\lambda}$ spanned by matrix coefficients of $V(\tau)$ for dominant $\tau\le\lambda$ in the dominance order. Let $F_{<\lambda}$ be the span for $\tau<\lambda$. These steps are spanned by subsets of the upper global basis~\cite[\S29.3]{LusztigQuantum}, \cite[\S2.1.4]{BaoSongGroup}. The matrix coefficient isomorphism identifies the subquotient $F_{\le\lambda}/F_{<\lambda}$ with the coefficient space of $V(\lambda)$. Writing $B(\lambda)$ for the crystal of $V(\lambda)$, we obtain the crystal $B(\lambda)\times B(\lambda)$, with the two regular actions on separate factors~\cite[\S7.3]{KashiwaraGlobal}, \cite[\S11.2]{FeiLiu}. Indeed, the anti-involution above makes a nonzero covector supported on the highest line a highest vector of weight $\lambda$. We choose a highest vector on which it takes value one. Their matrix coefficient is the principal minor $\Delta_{\lambda,\lambda}$, normalized by $\Delta_{\lambda,\lambda}(1)=1$, and represents the simultaneous highest element.

Let $b_\mu$ denote the crystal element of $\Delta_{\mu,\mu}$. By Corollary~\ref{cor:highest-coefficients}, a tensor $b_x\otimes b_y$ is highest for both actions precisely when $b_y=b_\mu$ for some dominant $\mu$ and both string lengths $\varepsilon_i^L(b_x)$ and $\varepsilon_i^R(b_x)$ are at most $\langle\alpha_i^\vee,\mu\rangle$ for every $i$. If $L_x$ has biweight $(\gamma,\delta)$, the highest biweight of this tensor is $(\gamma+\mu,\delta+\mu)$.

\begin{corollary}\label{cor:group-square-peter-weyl}
For dominant $\lambda,\mu,\nu,\eta$, write $c_{\lambda\mu}^{\nu}$ for the multiplicity of $V(\nu)$ in $V(\lambda)\otimes V(\mu)$. In the tensor product of the Peter--Weyl subquotients indexed by $\lambda,\mu$, the number of simultaneous highest crystal elements of biweight $(\nu,\eta)$ is $c_{\lambda\mu}^{\nu}c_{\lambda\mu}^{\eta}$. The invariant subspace for both actions is a line if $\mu=-w_0\lambda$ and is zero otherwise.
\end{corollary}

\begin{proof}
The tensor product of the two based subquotients has crystal $(B(\lambda)\otimes B(\mu))\times(B(\lambda)\otimes B(\mu))$. Theorem~\ref{thm:group-square-factorization} identifies this crystal in the amalgamation. Counting highest elements in each factor gives the product of multiplicities. By duality and Schur's lemma, $c_{\lambda\mu}^{0}=\dim\operatorname{Hom}_{U_q(\mathfrak g)}(V(-w_0\lambda),V(\mu))$ equals one if $\mu=-w_0\lambda$ and zero otherwise.
\end{proof}

\section{Partial and full \texorpdfstring{$\tau$}{tau}-amalgamation in affine type}\label{sec:partial-affine-amalgamation}

\subsection{The omitted affine operators and the full amalgamation}\label{sec:affine-questions}

Let $I=\{0\}\sqcup J$ be an indecomposable symmetrizable affine Cartan datum, with $J$ of finite type. Write $U_v'(\mathfrak g_I)$ for the quantum group of the derived affine Lie algebra. On each factor module, or on a chosen $J$-submodule, fix an integrable type-one action of $U_v'(\mathfrak g_I)$ extending the given $J$-action. We assume \emph{level zero}, meaning that the central coroot vanishes on every weight. Let $T$ be the factorization for the partial amalgamation of $m$ factors along $J$. For $x\in\{E_0,F_0,K_0\}$ define $\widehat x=T^{-1}\Delta^{(m)}(x)T$ on the inverse image of the tensor product of the chosen modules. Here $\Delta^{(m)}$ is the iterated coproduct. These operators satisfy the affine relations and are independent of parenthesization by Theorem~\ref{thm:quantum-associativity-general}.

For two factors write $V,W$ for the chosen modules and $E_{0,r},F_{0,r}$ for the omitted generators on factor $r$. Set $q_0=v^{d_0}$, where $d_0$ is the symmetrizing integer of color $0$. For a weight vector $a$ let $\wt_0(a)=\langle\alpha_0^\vee,\wt(a)\rangle$. For exchange-homogeneous $a,b$ write
\[ a\odot b=v^{-\kappa(\deg a,\deg b)}j_1(a)j_2(b) \]
for their normalized ordered product and extend $\odot$ bilinearly. On the intrinsic modules we take the translation class of this normalized product on a compatible coefficient extension, as in Proposition~\ref{prop:quantum-ordered-product}.

\begin{proposition}\label{prop:omitted-affine-coordinates}
For weight vectors $a,b$ in the two prescribed affine modules, the omitted operators on their normalized ordered product are
\begin{equation}\label{eq:omitted-affine-coordinates}
\begin{aligned}
 \widehat E_0(a\odot b)
   &=q_0^{-\wt_0(b)}(E_{0,1}a)\odot b+a\odot(E_{0,2}b),\\
 \widehat F_0(a\odot b)
   &=(F_{0,1}a)\odot b+q_0^{\wt_0(a)}a\odot(F_{0,2}b).
\end{aligned}
\end{equation}
When the prescribed actions are the normalized affine boundary actions of the factor seeds, these formulas can be evaluated in any paired chart.
\end{proposition}

\begin{proof}
By~\eqref{eq:ordered}, $T(a\odot b)=a\otimes b$. The eigenvalues of $K_0$ on $a,b$ are $q_0^{\wt_0(a)}$ and $q_0^{\wt_0(b)}$, respectively, so~\eqref{eq:coproduct} gives the two identities. These products span $T^{-1}(V\otimes W)$.

For the normalized boundary actions, let $s_0^+$ be the raising shift on factor $r$ in a $0$-sink chart and $s_0^-$ the lowering shift in a source chart for $\sigma_r(0)$, including its auxiliary translation. In the respective charts, the formulas~\eqref{eq:quantum-boundary-sink} and~\eqref{eq:quantum-boundary-source} give
\[ E_{0,r}X^m=[m_0]_{q_0}X^{m+s_0^+},\qquad F_{0,r}X^m=[m_{\sigma_r(0)}]_{q_0}X^{m+s_0^-}. \]
To express the result in any paired chart, use the left torus embedding for $j_1$ and the coevaluation recursion from the proof of Proposition~\ref{prop:paired-chart-pointedness} for $j_2$. Each step decreases the maximum length of a word in the $J$-lowering operators that acts nontrivially on the right vector.
\end{proof}

Write $X_{1,0},X_{2,0}$ for the frozen variables of color $0$ in the two factors. Then $X_{p_0}=X_{1,0}\odot1$. For $X_{f_0}$ take $Y=X_{2,0}$ in Proposition~\ref{prop:coevaluation-lift}. The coevaluation tensor $H_Y=\sum_\ell a_\ell\otimes b_\ell$ gives $X_{f_0}=\sum_\ell a_\ell\odot b_\ell$. When $H_Y\in V\otimes W$, we may choose $a_\ell,b_\ell$ to be weight vectors in $V,W$ and apply~\eqref{eq:omitted-affine-coordinates} term by term. If $0\notin\sigma_2(J)$, the weight $\nu$ in the coevaluation is zero and $X_{f_0}=j_2(Y)$. If $\sigma_2(j)=0$ for $j\in J$, then $\nu=\omega_j$. In this case the shear~\eqref{eq:shear} gives $X_{f_0}$ left coordinate $\mathbf e_j$, whereas the pointed degree of $j_2(Y)$ has left coordinate zero.

The two surviving frozen variables alone do not determine the omitted operators. Without a prescribed normalization, we may rescale $E_{0,r}$ by $t_r$ and $F_{0,r}$ by $t_r^{-1}$ independently for $t_1,t_2\in\mathbb Q^\times$. This preserves the affine relations, both frozen variables, and the selected actions. Taking $t_1=t_2\ne1$ changes each nonzero omitted operator in~\eqref{eq:omitted-affine-coordinates}.

We next ask when the boundary action of an unselected right color extends to the partial amalgamation. Here $J$ may be any set of selected colors of finite Cartan type.

\begin{lemma}\label{lem:orthogonal-right-action}
Suppose $r\in F_2\setminus J$ has a reachable sink chart and an exact source partner $q=\sigma_2(r)$. Write $(c_{ij})$ for the right boundary Cartan matrix on $J\cup\{r\}$. Under $\Phi_J$, raising at $f_r$ acts on the right crystal alone. The vertex $f_r$ has an exact source partner if and only if $c_{ir}=0$ for every $i\in J$. In that case the partner is $f_q$, and $T$ intertwines the boundary action at $f_r$ with the action of color $r$ on the right factor.
\end{lemma}

\begin{proof}
The assertions about raising and the exact partner are precisely~\cite[Proposition~2.10]{Tensor}. In a right $r$-sink chart the boundary monomial at $f_r$ is $M_r^2$, and the shear sends its raising shift to $(0,g_t(M_r^2)-\mathbf e_r)$.

Suppose that $c_{ir}=0$ for all $i\in J$. As a bijection intertwining raising, the shear identifies each $f_r$-string with the corresponding right $r$-string. The two coroot weights therefore agree. Symmetrizability gives $c_{ri}=0$, so the right $r$-coroot weight descends to the common exchange grading by Proposition~\ref{prop:grading}. Theorem~\ref{thm:quantum-filtered-rsk} then gives $TK_{f_r}=(1\otimes K_r)T$. The selected weights of the raising shift are $c_{ir}=0$, so $E_{f_r}$ and $1\otimes E_r$ commute with the respective $J$-actions. By~\eqref{eq:quantum-boundary-sink} the first operator preserves the right-weight filtration and induces the second on the associated graded space. Any auxiliary translation in the shift disappears in the intrinsic quotient. Consequently
\[ (1+1\otimes E_r)^{-1}T(1+E_{f_r}) \]
is a filtered $U_v(\mathfrak g_J)$-isomorphism with the same associated graded map as $T$. Local nilpotence makes $1+E_{f_r}$ and $1+1\otimes E_r$ invertible. Uniqueness in Theorem~\ref{thm:quantum-filtered-rsk} identifies this map with $T$. Rank-one functoriality gives the assertion for lowering.
\end{proof}

Now suppose the right boundary colors realize the given indecomposable affine datum $I$. At $f_0$ the crystal raising operator acts on the right factor alone. Since $0$ is adjacent to some $j\in J$, Lemma~\ref{lem:orthogonal-right-action} shows that $f_0$ has no exact source partner in the partial amalgamation.

\Needspace{17\baselineskip}
\subsubsection*{The finite tensor bar}
Suppose $V,W$ have bars $\psi_V,\psi_W$ compatible with the standard bar of $U_v'(\mathfrak g_I)$. We call $\Psi_J=\Theta_J(\psi_V\otimes\psi_W)$ the \emph{finite tensor bar}, where $\Theta_J$ is the quasi-$R$-matrix for $U_v(\mathfrak g_J)$. The degree-zero term of $\Theta_J$ is the identity. Its term of degree $\beta\in Q_{J,+}\setminus\{0\}$ raises the first $J$-weight by $\beta$ and lowers the second by $\beta$~\cite[Chapters~4 and~27]{LusztigQuantum}.

For $x\in\{E_0,F_0\}$ write $C_x=\Psi_J\Delta(x)-\Delta(x)\Psi_J$. Let $\pi_\eta^{(r)}$ denote projection to $J$-weight $\eta$ in factor $r$, and write $\bar a=\psi_V(a)$ and $\bar b=\psi_W(b)$.

\begin{proposition}\label{prop:finite-bar-affine-obstruction}
For the level-zero modules $V,W$ with bars as above, the following conditions are equivalent.
\begin{enumerate}
\item[\textup{(i)}] $\Psi_J$ commutes with $\Delta(E_0)$.
\item[\textup{(ii)}] $\Psi_J$ commutes with $\Delta(F_0)$.
\item[\textup{(iii)}] The $U_v(\mathfrak g_J)$-action on at least one factor is trivial.
\end{enumerate}

More precisely, let $a\in V$ and $b\in W$ be nonzero weight vectors of $J$-weights $\lambda$ and $\mu$. If $a$ is $J$-highest, then
\begin{equation}\label{eq:finite-bar-affine-defect}
 \pi_\mu^{(2)}C_{E_0}(a\otimes b)
   =(q_0^{\wt_0(b)}-q_0^{-\wt_0(b)})E_0\bar a\otimes\bar b .
\end{equation}
If $b$ is $J$-lowest, then
\[ \pi_\lambda^{(1)}C_{F_0}(a\otimes b)=(q_0^{-\wt_0(a)}-q_0^{\wt_0(a)})\bar a\otimes F_0\bar b . \]
The first projection is nonzero when $\lambda\ne0$ and $\wt_0(b)\ne0$. The second is nonzero when $\mu\ne0$ and $\wt_0(a)\ne0$.
\end{proposition}

\begin{proof}
If $a$ is $J$-highest, so is $\bar a$. Thus $\Theta_J$ fixes $\bar a\otimes w$ for every $w\in W$. In the coproduct the two terms containing $\bar a\otimes E_0\bar b$ cancel. The remaining difference is
\[ q_0^{\wt_0(b)}\Theta_J(E_0\bar a\otimes\bar b)-q_0^{-\wt_0(b)}E_0\bar a\otimes\bar b . \]
Only the degree-zero term of $\Theta_J$ survives projection to second weight $\mu$, giving~\eqref{eq:finite-bar-affine-defect}. If $b$ is $J$-lowest, $\Theta_J$ fixes $w\otimes\bar b$ for every $w\in V$. The terms containing $F_0\bar a\otimes\bar b$ cancel, and projection to first weight $\lambda$ keeps only the degree-zero term on $\bar a\otimes F_0\bar b$. Bar conjugation of the scalar $q_0^{\wt_0(a)}$ gives the second formula.

The canonical central coroot is $\sum_{i\in I}a_i^\vee\alpha_i^\vee$, with all dual Kac labels $a_i^\vee>0$. At level zero a nonzero dominant $J$-weight therefore has negative $0$-coroot weight, and a nonzero antidominant $J$-weight has positive $0$-coroot weight. In an integrable rank-one module, raising is injective at negative weight and lowering is injective at positive weight. This proves both nonvanishing assertions.

If both $J$-actions are nontrivial, choose a nontrivial simple $J$-summand in each factor. A pair of highest vectors in these summands makes the first projection nonzero, and a pair of lowest vectors makes the second nonzero. Conversely, on a factor with trivial $J$-action, level zero gives $K_0=1$. The conjugation relations with $K_0$ then force $E_0=F_0=0$ on this factor. Every positive-degree term of $\Theta_J$ acts by zero, so $\Psi_J=\psi_V\otimes\psi_W$. The coproduct of each omitted generator acts on the other factor alone and commutes with this bar.
\end{proof}

If a bar on a module $M$ commutes with $x=E_0$ or $F_0$, any map from $M$ to $V\otimes W$ intertwining the bars and the $x$-actions has image in $\ker C_x$. A nonzero projection of $C_x$ therefore rules out such an isomorphism. The scalar factors in the two projections vanish at $v=1$. For the corresponding classical seeds under the full affine hypotheses below, the full and partial upper cluster algebras agree in factor coordinates after inverting the omitted left variable~\cite[Proposition~3.10]{Tensor}. As shown after Proposition~\ref{prop:joining-displacements}, the coefficients with $n_{s_0}=0$ in the full lift are exactly those of the partial lift with the same factor points. The resulting bijection of bases need not intertwine the finite actions, as we show in Proposition~\ref{prop:column-restriction}.

\subsubsection*{String lengths in an omitted color}
We compare the number of times the omitted raising operator can act on a tensor with the corresponding length in the tensor product crystal. Let $r\notin J$ be any common color with a reachable sink chart and an exact source partner in each factor. Assume the two symmetrizing integers agree, and write $q_r=v^{d_r}$. We use the normalized boundary actions at $r$ and the tensor rule~\eqref{eq:tensor-lengths}. For a nonzero tensor $z$ define its \emph{raising length} by $\ell_r(z)=\max\{k\ge0:\Delta(E_r)^kz\ne0\}$.

\begin{proposition}\label{prop:omitted-string-length}
For elements $x,y$ of the factor upper global bases in the domains of these actions,
\[ \ell_r(x\otimes y)-\varepsilon_r([x]\otimes[y])=\min\{\varepsilon_r([x]),\varphi_r([y])\}. \]
For $k,l\ge1$ let $a_k=X_{1,r}^k$ and $b_l=X_{2,\sigma_2(r)}^l$. Then $a_k\otimes b_l$ belongs to the tensor product upper global basis for $J$. Whenever these powers lie in the prescribed modules, the difference in color $r$ equals $\min\{k,l\}$. In particular, it is unbounded on the full factor modules.
\end{proposition}

\begin{proof}
Let $m=\varepsilon_r([x])$ and $n=\varepsilon_r([y])$. By~\eqref{eq:joint-kernel-basis} for the singleton $\{r\}$, these are the largest exponents for which $E_r^m x$ and $E_r^n y$ are nonzero. The summands $D_1=E_r\otimes K_r^{-1}$ and $D_2=1\otimes E_r$ of $\Delta(E_r)$ satisfy $D_1D_2=q_r^{-2}D_2D_1$. In $(D_1+D_2)^{m+n}$ only the term of bidegree $(m,n)$ acts nontrivially on $x\otimes y$. The corresponding Gaussian binomial coefficient is nonzero for indeterminate $q_r$, so the result is a nonzero multiple of $E_r^m x\otimes E_r^n y$. Every term in the next power vanishes. Thus $\ell_r(x\otimes y)=m+n$. The crystal length is $n+[m-\varphi_r([y])]_+$ by~\eqref{eq:tensor-lengths}, giving the stated minimum.

The powers $a_k,b_l$ are based cluster monomials. For each $j\in J$, the exponent of $a_k$ at $j$ in a $j$-sink chart is zero because $r\notin J$. Hence $a_k$ is $J$-highest by~\eqref{eq:quantum-boundary-sink}. The exponent of $a_k$ at $r$ in an $r$-sink chart is $k$, and that of $b_l$ at $\sigma_2(r)$ in a $\sigma_2(r)$-source chart is $l$. Formulas~\eqref{eq:quantum-boundary-sink} and~\eqref{eq:quantum-boundary-source} therefore give $\varepsilon_r([a_k])=k$ and $\varphi_r([b_l])=l$. Moreover, injectivity gives $\sigma_2(r)\notin\sigma_2(J)$. The shear therefore sends $k\mathbf e_{p_r}+l\mathbf e_{f_{\sigma_2(r)}}$ to $(k\mathbf e_r,l\mathbf e_{\sigma_2(r)})$. By Corollary~\ref{cor:pure-tensor}, the based frozen monomial $X^{k\mathbf e_{p_r}+l\mathbf e_{f_{\sigma_2(r)}}}$ maps to $a_k\otimes b_l$. Taking $k=l$ proves unboundedness. The case $k=l=1$ gives the pair used in the classical calculation of~\cite[Proposition~4.2]{Tensor}.
\end{proof}

\subsubsection*{Simultaneous splitting in the affine components}
Allow a common set $K$ of selected colors satisfying the hypotheses of Section~\ref{sec:seed-framework} except that each component of $C_K$ may be finite or affine. There may be unselected frozen vertices. Let $D\subseteq K$ be the union of the affine components. By~\cite[Theorems~2.3 and~6.2]{Tensor}, the gluing $\Sigma_{12}^K$ admits reddening, has the required sources, sinks and exact partners, and its regular crystal is the tensor product in the colors $K$ under $\Phi_K$. The construction of Proposition~\ref{prop:intrinsic-quotient} gives an intrinsic integrable module $Q(\Sigma_{12}^K)$ for the derived quantum group $U_v'(\mathfrak g_K)$ with an upper global basis.

To lift these crystal operators, observe that the construction on a compatible extension uses only the string lengths and coroot weights in each color. Theorem~8.1 of~\cite{FeiLiu} applies to the derived quantum group, and the quotient by normalized translations is unchanged. Specialization and evaluation of the auxiliary variables are independent of Cartan type, so Proposition~\ref{prop:intrinsic-classical-fiber} applies here as well. The maximal raising and lowering divided powers carry each basis element to the corresponding string end with coefficient one, also at $v=1$. By~\cite[Lemma~5.1 and Theorems~5.3 and~6.2]{Tensor} this works for any ordered list of factors.

Consider an ordered list of $m$ factors and choose a compatible extension of its gluing. Start with a based monomial $L_{\delta_0}$ in the surviving frozen variables of the last factor with colors in $D$. Use the word $i_1,\ldots,i_N$ of~\cite[Theorem~6.2]{Tensor}. At step $s$ set $r_s=\varepsilon_{i_s}(\delta_{s-1})$ and $\delta_s=\widetilde E_{i_s}^{\,r_s}\delta_{s-1}$. Projection preserves these lengths. By~\cite[Theorem~4.6]{FeiLiu},
\[ E_{i_N}^{(r_N)}\cdots E_{i_1}^{(r_1)}L_{\delta_0}=L_{\delta_N}. \]
The word is independent of the monomial and the parenthesization. By~\cite[Propositions~4.13 and~4.14]{FeiLiu}, the lifts and the corresponding quantum theta functions have the same successive raising lengths, and the images of the monomials lie in a common chart at each step. Each $r_s$ is additive in the initial exponents by~\eqref{eq:maximal-product}. Indeed, each intermediate vector is homogeneous for the exchange grading, since $E_i$ shifts the degree by $\gamma_i$.

Let $\pi$ forget the auxiliary coordinates and let $\Phi$ be the iterated shear on the original tropical points. Write $\Phi(\pi\delta_N)=(b_1,\ldots,b_m)$. The classical splitting theorem gives a common chart $t$ and nonnegative exponents $\ell_a$ in that chart with
\[ g_t(\pi\delta_N)=\sum_a \ell_a,\qquad \Phi\bigl(g_t^{-1}(\ell_a)\bigr)=(1,\ldots,1,b_a,1,\ldots,1), \]
where $b_a$ occupies position $a$ and $1$ denotes the crystal element of the unit, whose tropical coordinates are zero. We use the individual identities supplied by the splitting, since $t$ need not be paired. Lift $t$ along the same mutations, extend each $\ell_a$ by zero at the auxiliary vertices and let $z$ be the auxiliary part of $g_t(\delta_N)$. Since the mutable and original frozen exponents are nonnegative, $X_t^{z+\sum_a \ell_a}$ is a based cluster monomial. It equals $L_{\delta_N}$ by Section~\ref{sec:quantum}. Formula~\eqref{eq:based-monomial-product} gives
\[ L_{\delta_N}=T_z X_t^{\sum_a \ell_a} =T_z\!\left(v^{-\sum_{a<b}\Lambda_t(\ell_a,\ell_b)}X_t^{\ell_1}\cdots X_t^{\ell_m}\right). \]
We take the product on the compatible extension. Passing to the intrinsic module gives an identity of vectors in which $T_z$ acts trivially.

\paragraph{Restriction to the finite colors.}
Return to two factors with $K=I$ affine and $J=I\setminus\{0\}$. Give the factors exchange gradings by abelian groups $\Gamma_1,\Gamma_2$ that vanish on all raising shifts. Together they grade both gluings by $\Gamma_1\oplus\Gamma_2$, and the boundary operators preserve this grading~\cite[Proposition~2.9]{Tensor}. The full and partial gluings have the same $J$-crystal in each bidegree. In finite-dimensional components the two $J$-modules are therefore isomorphic by semisimplicity. We compare their bases in Section~\ref{sec:column-comparison}.

\subsection{The full affine module and its classical limit}\label{sec:full-affine-module}

For the \emph{full gluing} we assume that the connected affine diagram $I$ indexes all frozen vertices in each factor.

Let $V,W$ be nonzero finite-dimensional homogeneous components of the factors for the gradings above. Write $M$ for the component of the full gluing in the corresponding bidegree. All weights have level zero, since otherwise their affine Weyl orbits would be infinite modulo the null root. On the level-zero weight space modulo this root we normalize the positive definite form by $(\alpha_i,\lambda)=d_i\langle\alpha_i^\vee,\lambda\rangle$, with $\alpha_i^\vee$ the simple coroot.

We use the finite root system of the loop realization in~\cite[\S6.2]{Tensor} to specify dominance.

The crystals of $V,W$ and $M$ are \emph{regular}, since restriction to any proper subset of $I$ gives a disjoint union of finite-type highest weight crystals. An element is \emph{extremal} if every Weyl translate lies at an end of each simple string. A finite regular crystal of level zero is \emph{simple} if the weights of its extremal elements lie in one Weyl orbit and one weight in this orbit has multiplicity one~\cite[Definition~4.9]{KashiwaraLevelZero}.

We call an extremal element of dominant finite weight \emph{dominant extremal}.
For any nonzero finite-dimensional homogeneous component of an intrinsic affine boundary
module with grading as above, each connected component of its crystal is simple
by~\cite[Theorem~8.4]{FeiTheta}. Indeed, Proposition~\ref{prop:intrinsic-quotient}
identifies the crystal with the theta crystal on the regular tropical points.
In a sink chart the raising arrows are translations by the same shift, and the lowering
arrows are their partial inverses. The degrees agree because each lift is pointed at
its tropical degree.

It follows that each tensor product of connected components is simple and connected
by~\cite[Lemmas~4.10--4.11]{KashiwaraLevelZero}. These are all the components of the
tensor crystal, since a crystal arrow changes only one factor and stays in its component.
Each contains a unique dominant extremal element.

By Akasaka and Kashiwara~\cite[Lemma~1.6]{AK}, a tensor is dominant extremal exactly when all its entries are dominant extremal. Indeed, extremality of the tensor is equivalent to extremality of its entries with weights in a common closed Weyl chamber. When their sum is dominant, the pairings with any finite simple coroot have the same weak sign and nonnegative sum, so every entry is dominant. Our tensor convention reverses the order of the factors in that lemma. The chamber arrangement is intrinsic to the finite Weyl group, also when the loop realization has doubled roots.

Let $M_1$ be the $\mathcal A_1$-span of the upper global basis of $M$ and $M^{\mathrm{cl}}$ its fiber at $v=1$. We take contravariant duals with respect to the Chevalley anti-involution interchanging $E_i,F_i$ and fixing $K_i$. Thus the $\mathcal A_1$-algebra $U_{\mathcal A_1}$ generated by $E_i,F_i,K_i^{\pm1}$ acts on both $M_1$ and $M_1^\vee=\operatorname{Hom}_{\mathcal A_1}(M_1,\mathcal A_1)$.

Choose an integral compatible form on a coefficient extension of the full gluing and let $\pi$ be the quotient by normalized translations. For crystal elements $x$ of $V$ and $y$ of $W$ choose global cluster basis elements $P_x,Q_y$ over $(x,1),(1,y)$, respectively, in the ambient algebra of the extended gluing. Here $1$ denotes the crystal element of the unit in the appropriate factor. Only the product is required to have the bidegree of $M$. In a paired chart $t$ write $p=g_t(P_x)$ and $q=g_t(Q_y)$. We normalize the product to be pointed at $p+q$ before applying $\pi$. Thus
\begin{equation}\label{eq:affine-product}
 m(L_x\otimes L_y)=v^{f(x,y)}\pi(P_xQ_y),\qquad f(x,y)=-\Lambda_t(p,q).
\end{equation}

\begin{theorem}\label{thm:affine-multiplication}
Formula~\eqref{eq:affine-product} is independent of the lifts, paired chart, compatible form and coefficient extension. It gives a $U_v'(\mathfrak g_I)$-module isomorphism $m:V\otimes W\to M$ over $\mathbb Q(v)$. It identifies the upper crystal lattices and induces $\Phi_I^{-1}$ on the crystals. It sends the tensor product of the Laurent integral forms into the Laurent integral form of $M$ and specializes at $v=1$ to multiplication of the classical lifts.

For every dominant extremal tensor $x\otimes y$, the pointed product in~\eqref{eq:affine-product} is a single global cluster basis element before projection. In particular,
\[ m(L_x\otimes L_y)=L_{\Phi_I^{-1}(x,y)}. \]
Prescribing this equality at one dominant extremal tensor in each component determines the intertwiner uniquely. The pointed product is also a single lift whenever the total weight has multiplicity one.

For any finite ordered list of such components, iterated multiplication is independent of parenthesization. For a dominant extremal tuple, the product on a compatible extension is a single lift up to a power of $v$ at every cut.

Suppose the crystals of $V$ and $W$ are connected. Choose any weight $\lambda$ in the extremal orbit of the tensor crystal and let $\xi_\lambda$ be the dual basis vector at this weight. Every nonzero submodule of $M^{\mathrm{cl}}$ contains the line of weight $\lambda$. Moreover,
\[ M_1^\vee=U_{\mathcal A_1}\xi_\lambda, \]
and the reduction of $\xi_\lambda$ generates $(M^{\mathrm{cl}})^\vee$.
\end{theorem}

\begin{proof}
\emph{Independence of the choices.}
At each mutation within a factor, one of the two degrees vanishes at the mutation vertex by~\eqref{eq:shear}. A common linear branch of tropical mutation therefore transports both degrees and the form~\cite[Proposition~3.4]{BZ}. Thus $f$ is independent of the paired chart.

Write $E=E_t$ for the extended exchange matrix and $\Lambda=\Lambda_t$. At displacement $n$ in $v^{f(x,y)}P_xQ_y$, the terms of displacements $r,s$ with $r+s=n$ acquire the exponent
\[ \Lambda(p-rE,q-sE)-\Lambda(p,q)=-\Lambda(rE,q)-\Lambda(p,sE)+\Lambda(rE,sE). \]
By~\eqref{eq:quantum-conventions} this involves only the mutable coordinates of $p,q$, the mutable matrix and its symmetrizers. The same independence holds for the displacement coefficients of the two lifts by~\eqref{eq:global-pointed-expansion}.

The normalized product belongs to the regular algebra over $R$. Every degree in its expansion in the global cluster basis has the form $p+q-nE$ with $n\ge0$, since each maximal degree occurs in the Laurent support. Independence of the rows makes $n$ unique. At $n=0$ the coefficient is one. At $n\ne0$ we subtract the contributions from $n'\le n$, $n'\ne n$. By~\eqref{eq:global-pointed-expansion} these use only mutable data and previously determined coefficients. Induction on $\sum_k n_k$ proves independence at every displacement. Projection sums the coefficients at displacements giving the same original point. This proves independence and Laurent integrality. At $v=1$ we obtain ordinary multiplication by Proposition~\ref{prop:intrinsic-classical-fiber}.

\emph{Raising in a paired chart.}
Let $A_x,B_y$ be the exchange degrees of $P_x,Q_y$ on the extension. For auxiliary exponents $z,w$, compatibility makes $\Lambda(z,-)$ and $\Lambda(w,-)$ characters of the exchange grading group. The multiplication law~\eqref{eq:based-monomial-product} gives
\[ \pi((T_zP_x)(T_wQ_y))=v^{\Lambda(z,B_y)-\Lambda(w,A_x)+\Lambda(z,w)}\pi(P_xQ_y). \]
The exponent is exactly the negative of the change in $f$ under the two translations.

Fix a color $i$ and choose paired $i$-sink charts. Write $s=s_i$ and let $m_1,m_2$ be the exponents of the factor boundary monomials. With auxiliary exponents $z_-,z_+$ the negative and positive parts of $E_{s,*}$ are $m_1+\mathbf e_{f_i}+z_-$ and $m_2+z_+$, respectively. Set
\[ \ell=m_1-\mathbf e_s+z_-,\qquad \tau=m_2-\mathbf e_s-\mathbf e_{f_i}+z_+=\ell+E_{s,*}. \]
After mutation at $s$, the sink $f_i$ has boundary monomial $X_{s'}$. Its boundary multiplier in $t$ is $X^\tau+X^\ell$, pointed at $\tau$. Both coefficients are one since $\Lambda(E_{s,*},\mathbf e_{f_i})=0$. By~\cite[Lemma~4.1]{FeiLiu}, $h_i([a])=d_i a_{f_i}-\Lambda(\tau,a)$. The raising part of~\eqref{eq:boundary-commutators} uses only the sink action. Since $\Lambda(E_{s,*},a)=-d_i a_s$, it acts termwise on a homogeneous Laurent expansion by
\begin{equation}\label{eq:affine-sink-action}
 X^a\longmapsto [a_{f_i}]_{q_i}X^{a+\tau}+[a_{f_i}+a_s]_{q_i}X^{a+\ell}.
\end{equation}

\emph{The left factor.}
By Proposition~\ref{prop:joining-displacements} applied to $(x,1)$ and coefficient independence, $P_x$ is the left lift with only the left mutable rows contributing displacements. Those rows have no right entries, so the restricted form is compatible with the extended left factor. Every exponent in $P_x$ vanishes at $f_i$. Thus~\eqref{eq:affine-sink-action} gives the left raising operator followed by $T_{z_-}$. In particular, $E_iP_x$ is a sum of translates $T_zP_{x'}$, and the sum of their coefficients for fixed $x'$ is the coefficient of $L_{x'}$ in $E_iL_x$.

For each such term, $g_t(P_{x'})+z-p-\ell$ is a combination of left mutable rows by homogeneity in the extended left factor. These rows pair trivially with $q$. Since $q_s=-q_{f_i}-\wt_i(B_y)$ by~\eqref{eq:H-boundary-charts}, we obtain
\[ f(x',y)-f(x,y)=-\Lambda(\ell,q)+\Lambda(z,B_y)=h_i(B_y)+d_i\wt_i(B_y)+\Lambda(z,B_y). \]
Thus in~\eqref{eq:centered-rule} the exponent after raising on the left and projecting is $f(x,y)+h_i(B_y)+\Lambda(z,B_y)=f(x',y)-d_i\wt_i(B_y)$. This is exactly the contribution of $E_i\otimes K_i^{-1}$ in~\eqref{eq:coproduct}.

\emph{The right factor.}
We first describe the expansion of $Q_y$ in an injective successor of a paired chart. Write $a\rightsquigarrow a'$ for an injective successor, relabeling so that the mutable degree matrix and the $c$-matrix are both $-I$. Take
\[ a\rightsquigarrow a',\qquad b_0\rightsquigarrow b\rightsquigarrow b',\qquad t=(a,b)\rightsquigarrow t'. \]
We use $s_j$ in $t'$ for the variable corresponding to the frozen vertex $\sigma_2(j)$ of $b'$. The variables of $b'$ occur on $U_2\sqcup S_I$ in $t'$ by~\cite[Corollary~2.17]{Tensor}. We claim that up to auxiliary translation $Q_y$ in $t'$ is the lift of $y$ in these variables, using only the rows of $U_2$ for its displacements.

The mutable matrix of $t'$ agrees with that of $t$, hence with that of the gluing in the other order in the paired chart $(b_0,a')$, by~\cite[Lemma~2.4]{Tensor}. The frozen rows $j$ in $b_0$ and $\sigma_2(j)$ in $b'$ agree on $U_2$ by the two successive degree and codegree identities in the proof of~\cite[Proposition~2.7]{Tensor}. Thus the rows of $U_2$ on $U_2\sqcup S_I$ are the rows of $b'$.

These rows vanish on $U_1$ and on the surviving frozen vertices. To check the latter assertion, fix $i=\sigma_2(j)$ and choose $a,b$ to be $j$- and $i$-source charts, respectively. We may mutate the successors in parallel~\cite[(2.6) and its proof]{Tensor}. In $\mu_{s_j}t$ the row of $f_i$ on mutable columns is $\mathbf e_{s_j}$, by~\cite[Lemma~2.2]{Tensor}. In $\mu_{s_j}t'$ it is therefore $-\mathbf e_{s_j}$ by normalized reddening. The row of $s_j$ there is nonnegative on $U_2$, so mutating back gives zero entries from $f_i$ to $U_2$. These zeros persist under inner mutations.

For the successor calculation we write exponents as columns. For a normalized successor $d\rightsquigarrow d'$ let $G$ have as columns the degrees in $d$ of the variables of $d'$, including the frozen ones. For a lift $L$,
\[ g_d(L)=G\operatorname{codeg}_{d'}(L),\qquad \Lambda_{d'}=G^{\mathsf T}\Lambda_d G. \]
For the first identity, adjoin principal columns $-I$ in $d$, assigning their variables the rows of $E_d$ as degrees and the old variables their coordinate degrees. The terminal variables have degrees given by $G$, since their pointed terms have zero principal exponents. The terminal principal columns are $+I$, so homogeneity gives $G E_{d'}^{\mathsf T}=-E_d^{\mathsf T}$. In the $d'$-expansion clear negative exponents by multiplying by a based monomial. The codegree term now has greatest degree in $d$, since the displacements $nE_{d'}$ become $-nE_d$. Row independence on a compatible extension prevents cancellation. Cancel the common monomial and project. The second identity follows by comparing leading terms in the quasi-commutation relations of the variables of $d'$ in the chart $d$.

Write $\check p,\check q$ for the codegrees of $P_x,Q_y$ in $t'$ and $\Lambda'=\Lambda_{t'}$. Thus $f(x,y)=-\Lambda'(\check p,\check q)$. The mutable parts of $\check p,\check q$ are the negatives of those of $p,q$. In particular $\check p|_{U_2}=0$ and $\check q|_{U_1}=0$. On $U_2\sqcup S_I$ the vector $\check q$ equals the codegree of $y$ in $b'$. Indeed, in the degree matrix for $b\rightsquigarrow b'$ the form $H_j^b$ annihilates the mutable columns and selects the frozen column $\sigma_2(j)$ by~\cite[(2.10)]{Tensor}. Now use~\eqref{eq:shear}.

Let $\hat y$ be the point in $b_0$ with the coordinates of $y$ in $b'$, relabeling $\sigma_2(j)$ as $j$ and fixing $U_2$. This identification of the factor charts preserves regularity and transports codegrees. In $(b_0,a')$ the left lift of $\hat y$ has the factor expansion with displacements on $U_2$ by Proposition~\ref{prop:joining-displacements}. Its mutable codegree agrees with that of $Q_y$ in $t'$. By~\eqref{eq:global-pointed-expansion} in the opposite seed, coefficients of displacements from the codegree depend only on the mutable codegree, mutable matrix and symmetrizers. Thus $Q_y$ has the same expansion up to frozen exponents. Its surviving frozen exponents are constant, hence zero by the minimum formula for the frozen orders of $(1,y)$~\cite[(2.4)]{Tensor}. This proves the assertion about $Q_y$.

Return to the source charts above and set $s=s_j$. Then $b'$ is an $i$-sink chart and $f_i$ is a sink in $\mu_s t'$. We first check
\[ \check p_{f_i}+\check p_s=0. \]
For each mutable variable $z$ of $t'$, the $f_i$-coordinate of its degree in the source chart $\mu_s t$ is its frozen order, hence zero. Since $b_{s,f_i}=1$ in $t$ and $g_t(z)_s\le0$, tropical mutation gives $g_t(z)_{f_i}=-g_t(z)_s$. This is one for the variable at $s$ in $t'$ and zero for the others. The $f_i$-row of $p=G\check p$ gives the identity because $p_{f_i}=0$.

Let $E'=E_{t'}$, $\ell'=[-E'_{s,*}]_+-\mathbf e_s-\mathbf e_{f_i}$ and $\tau'=\ell'+E'_{s,*}$. In~\eqref{eq:affine-sink-action} for this chart only the second term acts on $Q_y$. Its shift $\ell'$ replaces $X_s$ by the right boundary monomial up to auxiliary translation. Indeed, the length-one raise of $X_s$ represents this monomial by the maximal divided power formula and~\cite[Corollary~2.17]{Tensor}. Thus $E_iQ_y$ is a sum of translates $T_wQ_{y'}$ whose coefficients over $y'$ sum to the coefficient of $L_{y'}$ in $E_iL_y$.

For each such term let $\check q'$ be the codegree of $Q_{y'}$ in $t'$. By homogeneity in the extended right factor, $\check q'+w-\check q-\ell'$ is a combination of rows indexed by $U_2$. These pair trivially with $\check p$. Moreover,
\[ h_i(A_x)=d_i\check p_{f_i}-\Lambda'(\tau',\check p) =d_i(\check p_{f_i}+\check p_s)-\Lambda'(\ell',\check p) =-\Lambda'(\ell',\check p). \]
Consequently each term separately satisfies
\[ f(x,y')-f(x,y)=-\Lambda'(\check p,\ell'-w)=-h_i(A_x)-\Lambda'(w,A_x). \]
The last summand accounts for the translation under projection. Thus all terms over $y'$ acquire the same scalar after normalization, including when their coefficients sum to zero. This gives the $1\otimes E_i$ contribution in~\eqref{eq:coproduct}. Weights and bidegrees add, so the image lies in $M$, and rank-one functoriality gives equivariance for $F_i$.

\emph{Simultaneous raises on dominant extremal elements.}
Write $X,Y$ for the factors and $G=X*_IY$. For $A=X,Y$ let $w_A=t_{\mu_A}\pi_A$ be the affine Weyl element of~\cite[Proposition~6.6]{Tensor} in the dominant chamber. Here $\mu_A$ is a dominant coweight, $\pi_A$ permutes the simple roots and $t_\mu$ acts on a real root by $t_\mu(\alpha+m\delta)=\alpha+(m+\alpha(\mu))\delta$, with $\delta$ the null root. The splitting word for $G$ is a reduced expression for $w=t_{\mu_X+\mu_Y}\pi_X\pi_Y$ ending, in order of application, with the word for $w_X$~\cite[Lemma~6.9]{Tensor}.

For each dominant extremal element, start at its inverse crystal Weyl translate by $w$ and follow this word back to the element. We claim that before every step the lower length in its color is zero. Indeed, write $w=a r_i b$ at the step, with $b$ applied first. Then $\beta=a\alpha_i$ is positive and $w^{-1}\beta$ is negative. Since $\pi_X\pi_Y$ preserves signs, for $\beta=\alpha+m\delta$ we must have $\alpha(\mu_X+\mu_Y)>0$. Thus the finite part $\alpha$ is positive, possibly a doubled root in type $A_{2n}^{(2)}$. If the terminal weight is $\lambda$, the current weight $r_i a^{-1}\lambda$ has nonpositive $i$th coroot pairing by dominance. Extremality forces the lower length to vanish. Hence each simple reflection acts by a maximal raise, also along the final segment for $w_X$.

\emph{Cancellation of a cluster monomial.}
Work on a compatible extension. We call a product \emph{pure} if it is a power of $v$ times a single global cluster basis element. Purity is unchanged by auxiliary translations of homogeneous factors. Let $A=X^a$ be a based cluster monomial in a chart with mutable rows $E$. If $A$ quasi-commutes with a lift $L$, their product is pure. Indeed, the pointed normalization is bar-invariant, and the coefficients below the leading lift belong to $u\mathbb Z[u]$ by~\cite[Proposition~2.7]{FeiLiu}. Conversely, purity implies quasi-commutation by applying the bar. Comparing each Laurent term with the leading term gives, for every displacement $n$ of $L$,
\[ 0=\Lambda(a,nE)=\sum_{j\in U}d_j a_j n_j. \]
Thus all displacements vanish on the mutable support of $a$, and every monomial factor of $A$ in the chart quasi-commutes with $L$.

Suppose $A$ quasi-commutes with two lifts $P,Q$ and $APQ$ is pure. We show that $PQ$ is pure. Order exponents by $h\preceq g$ if $h=g-nE$ with $n\ge0$. The greatest and least exponents of $PQ$ are the sums of the respective extremes. The Laurent support of each summand in its expansion in the global cluster basis lies between these two extremes. Indeed, a maximal pointed degree among the summands survives in the product, and so does a minimal codegree, since distinct lifts have distinct degrees and distinct codegrees~\cite[Proposition~4.4]{FeiLiu}.

The displacement between the extremes vanishes on the mutable support of $a$. By row independence the same holds for every intervening displacement. Hence $A$ quasi-commutes with each summand. Multiplication by $A$ takes them to distinct lifts up to powers of $v$, since their degrees all shift by $a$. Purity of $APQ$ leaves one summand, whose coefficient is a power of $v$ by pointedness.

\emph{Multiplication at a dominant extremal tensor.}
By~\cite[Theorem~4.6]{FeiLiu} a maximal raising divided power takes each lift to that of the string end. By~\eqref{eq:maximal-product}, applying the same word of maximal raises separately to two homogeneous lifts preserves purity of their product.

Fix dominant extremal elements $x,y$, and let $x_0,y_0$ be the starting entries for the segment $w_X$ ending at $x,y$. Choose a frozen monomial $S$ of $X$ whose exponents dominate the lower lengths $\varphi_i(y_0)$. Write $Sx_0$ for the frozen translate of $x_0$, and $L_{(b,c)}$ for any lift over $(b,c)$. Then
\[ P_{x_0} L_{(S,y_0)}\ \text{is a power of }v\text{ times a lift over }(Sx_0,y_0). \]
To see this, use the extensions of Corollary~\ref{cor:joined-coefficient-extension}. The frozen orders of both $S$ and $Sx_0$ dominate the indicated lengths. By Proposition~\ref{prop:joining-displacements} the entire expansions with right entry $y_0$ are given by the inverse shear. Only left inner rows contribute displacements to $P_{x_0}$ and only right inner rows to $L_{(S,y_0)}$. The leading degrees vanish on the opposite inner sets and the two sets of rows pair trivially. Hence the multiplication scalar is the same for every pair of terms. Frozen translation in the left factor gives the identity. The displacement calculation at the start of the proof transfers it to every compatible extension.

Let $S^*$ be the cluster monomial obtained from $S$ by maximal raises along $w_X$~\cite[Proposition~6.7]{Tensor}. In $(S,y_0)$ the current right entry has lower length zero at each step by the claim. Thus the left entry makes its full maximal raise, and the right entry follows its reflection. Applying the word to the preceding product proves purity of $P_x L_{(S^*,y)}$. Applying it to $P_{x_0}P_S$, pure by frozen translation in $X$, proves purity of $P_x P_{S^*}$.

Take the monomial $F$ in the surviving frozen variables of $G$ whose exponent at $f$ is that of $S$ at $\sigma_2^{-1}(f)$. By~\cite[Lemma~6.9, Proposition~6.11 and Theorem~6.2]{Tensor} and the simultaneous splitting in Section~\ref{sec:affine-questions}, the word $w$ takes $F$ to a cluster monomial $H$ with $P_{S^*}$ as a monomial factor in a common chart, up to auxiliary translations. Let $y_1$ be the starting right entry for $w$. Since $F$ is frozen, $FQ_{y_1}$ is pure. Applying $w$ proves purity of $HQ_y$. Consequently $P_{S^*}$ quasi-commutes with $Q_y$ and $P_{S^*}Q_y$ is pure. Its leading degree in a paired chart containing $S^*$ on the left identifies the result as a lift over $(S^*,y)$ up to a power of $v$. Hence $P_x P_{S^*} Q_y$ is pure. Moving $P_{S^*}$ to the front and cancelling it proves purity of $P_xQ_y$.

The paired degree $p+q$ projects to $\Phi_I^{-1}(x,y)$, and~\eqref{eq:affine-product} fixes its coefficient at one. In each component choose one dominant extremal tensor and paths from it to every element, using arrows in both directions. The corresponding words of upper Kashiwara operators on the chosen tensors give a basis of the upper lattice since they reduce to the crystal basis. The same words on their images give a basis in the gluing by strictness of $\Phi_I$. Rank-one functoriality now gives the two isomorphisms and uniqueness.

\emph{An arbitrary weight of multiplicity one.}
For this additional assertion use principal auxiliary columns $-I_U$. Every term in the expansion in the global cluster basis lies over the same point by weight and bidegree. In every chart the sum of the two pointed degrees occurs as the greatest degree of the product, hence projects to that point. These sums follow tropical mutation even on the extension. Indeed, opposite strict signs would contradict additivity after mutation by a nonzero multiple of the original exchange row. An original zero row is isolated in every chart. It cannot be a joining row by the paired sink formula. At an isolated inner vertex one degree stays zero by the shear.

Thus the leading lift is the same in every chart. Every other summand is an auxiliary translate of it. Pointedness forces the translation to be nonnegative in the initial chart and nonpositive at its injective successor, where the principal columns have changed sign up to permutation. Only the leading lift remains. Independence at each displacement gives the assertion on arbitrary compatible extensions.

\emph{Ordered lists.}
Give each sublist the joint grading by its factor grades. Its corresponding component is finite dimensional by the tropical factorization~\cite[Proposition~2.9 and Theorem~5.3]{Tensor}. Each subtuple of a dominant extremal tuple is again dominant extremal, in any order, by~\cite[Lemma~1.6]{AK}. Applying the binary calculation at every cut, all parenthesizations take this tensor to the same lift by associativity of the tropical factorization. The path argument gives equality everywhere.

\emph{The classical extremal line.}
If the factor crystals are connected, the tensor crystal is simple. In $M^{\mathrm{cl}}$ the commutators $[E_i,F_i]$ give the coroot weights, and the divided powers specialize since $[r]_{q_i}!$ takes value $r!$. Thus the extremal-line argument of~\cite[Proposition~8.8]{FeiTheta} applies. It uses only a weight basis indexed by a simple crystal and the maximal divided power formulas up to nonzero scalars. Every nonzero submodule contains the dominant extremal line and hence, by Weyl reflection, the line of weight $\lambda$.

The annihilator of the cyclic span of the reduction of $\xi_\lambda$ is a submodule by contravariance and misses this line. It is therefore zero, so the reduction generates $(M^{\mathrm{cl}})^\vee$. Since $M_1$ is finite free, reduction identifies $M_1^\vee/(v-1)M_1^\vee$ with this dual. The classical Chevalley generators lift to $U_{\mathcal A_1}$, and Nakayama's lemma gives $M_1^\vee=U_{\mathcal A_1}\xi_\lambda$.
\end{proof}

\begin{corollary}\label{cor:connected-boundary}
Let $V_1,\ldots,V_m$ be nonzero finite-dimensional homogeneous components of intrinsic
boundary modules with the same connected affine Cartan matrix. Assume that each exchange
grading vanishes on the raising shifts. Write $B_j$ for the crystal of $V_j$.

The connected components of $B_1\otimes\cdots\otimes B_m$ are precisely the tensor products of connected components of the $B_j$. Each is simple. The composition length of $V_1\otimes\cdots\otimes V_m$ over an algebraic closure of $\mathbb Q(v)$ is at most the number of these components. In particular, the tensor crystal is connected if and only if every $B_j$ is connected. In this case the tensor product is absolutely simple and its dominant extremal weight has multiplicity one.
\end{corollary}

\begin{proof}
The description of the components and the multiplicity assertion follow from the argument preceding Theorem~\ref{thm:affine-multiplication}. We adapt the lattice argument of~\cite[Proposition~10.5]{FeiLiu} to the tensor product of intrinsic modules.

Any finite chain of submodules over the algebraic closure is defined over a finite extension of $\mathbb Q(v)$. Choose a discrete valuation ring in this extension above $u=0$ and extend the tensor product crystal lattice to it. The intersection of each submodule with the extended lattice is saturated and has rank equal to the dimension of the submodule. Reduction therefore gives a chain of subspaces of the same dimensions. These subspaces are stable under weight projections and the upper Kashiwara operators, since the rank-one string decompositions restrict to submodules.

On reduction, the span of each connected component is simple under these maps. Indeed, within that component the dominant extremal weight occurs once. For any vertices $b,c$ follow a path from $b$ to the dominant extremal vertex, project to its weight, then follow a path to $c$. Since the arrows are partial bijections, the composite acts on this component as the matrix unit sending $b$ to $c$. Thus the reduced module for the algebra generated by these maps is a direct sum of as many simple summands as there are components. This bounds the length of the original chain.
\end{proof}

\subsection{Restriction at a cominuscule node}\label{sec:column-comparison}

We return to the affine hypotheses of Section~\ref{sec:affine-questions}, allowing additional frozen vertices. Suppose $I$ is untwisted, $0$ is the affine node and $J=I\setminus\{0\}$. A node $i\in J$ is \emph{cominuscule} if its coefficient in the highest root $\theta$ of the finite root system is one. Write $\omega_i$ for the corresponding fundamental weight.

\begin{proposition}\label{prop:column-restriction}
Fix a cominuscule node $i$. For $a=1,2$, suppose the crystal in degree $\xi_a\in\Gamma_a$ of factor $a$ restricts to $B(\omega_i)$ on $J$. In bidegree $(\xi_1,\xi_2)$ both gluings restrict to $V(\omega_i)\otimes V(\omega_i)$ on $J$. No $U_v(\mathfrak g_J)$-isomorphism carries the upper global basis of the partial gluing onto the restriction of the affine upper global basis.
\end{proposition}
\begin{proof}
The common finite crystal gives the asserted module isomorphism. As in Section~\ref{sec:full-affine-module}, each finite-dimensional affine component has level zero.

Let $b$ denote the highest vertex in each copy of $B(\omega_i)$ and $b'=\widetilde F_i b$. The only vertex of weight $2\omega_i$ is $b\otimes b$. The two vertices of weight $2\omega_i-\alpha_i$ are $x=b'\otimes b$ and $y=b\otimes b'$. For $K=J,I$ denote the three corresponding basis elements by $H_K,X_K,Y_K$, respectively.

In the partial gluing, Theorem~\ref{thm:main} and Corollary~\ref{cor:pure-tensor} identify $H_J$ with $b\otimes b$ and $Y_J$ with $b\otimes b'$, using the same letters for the factor lifts. As in the introduction,
\[ X_J=F_iH_J-[2]_{q_i}Y_J=b'\otimes b-q_i^{-1}b\otimes b'. \]
Indeed, the difference is bar-invariant, belongs to the Laurent form and has residue $x$.

In the full gluing the tensor rule and the maximal divided power formula give $E_iX_I=0$ and $E_iY_I=H_I$. The identity $E_iF_iH_I=[2]_{q_i}H_I$ therefore gives
\[ F_iH_I=c(v)X_I+[2]_{q_i}Y_I,\qquad c(v)\in\mathbb Z[v^{\pm1}]. \]
We will show that $c(1)=2$ by finding an operator $A$ with $AX_I=H_I$ and $AY_I=0$.

Since $i$ is cominuscule and $\theta$ is long, the positive integer $\langle\theta^\vee,\omega_i\rangle=(\alpha_i,\alpha_i)/(\theta,\theta)$ equals one. The operator $\widetilde F_0$ raises finite weight by $\theta$, so it kills $b$. Level zero gives $\varepsilon_0(b)=1$. Thus $\widetilde E_0 b$ has weight $\omega_i-\theta=s_\theta\omega_i$.

Follow a reduced expression of $s_\theta$ from $b$ by maximal finite lowerings, omitting zero steps. At weight $w\omega_i$ the next reflection $s_j$ has $w^{-1}\alpha_j>0$. By Weyl invariance and maximality of $\omega_i$, the sum $w\omega_i+\alpha_j$ is not a weight, so lowering to the end of the string gives weight $s_jw\omega_i$. We reach $\widetilde E_0 b$ by uniqueness at its weight. The first move is $\widetilde F_i$ and no later move has color $i$, since $\theta$ contains $\alpha_i$ just once. Let $A$ apply the remaining lowering divided powers in order and then $F_0$.

In every finite color used by $A$, both string lengths of $b$ vanish. Thus $x,y$ reach $(\widetilde E_0 b,b)$ and $(b,\widetilde E_0 b)$, respectively. In~\eqref{eq:tensor-lengths} we have $t_0=0$ in both pairs, so the last lowering acts on the left. It succeeds only in the first pair, since $\varphi_0(\widetilde E_0b)=1$ and $\varphi_0(b)=0$. All nonzero moves are maximal, so $AX_I=H_I$ and $AY_I=0$.

Specialize to $v=1$. In the domain of Proposition~\ref{prop:intrinsic-classical-fiber} let $h_1,h_2$ correspond to $b\otimes1$ and $1\otimes b$. Their product is a nonzero multiple of $H_I$ by bidegree and weight. Tensoring with the unit preserves strings, so the same maximal moves give $AF_i h_a=h_a$. In each term of $(F_i h_1)h_2+h_1(F_i h_2)$ the unchanged factor is killed by $F_0$ and by every $F_j$ with $j\in J\setminus\{i\}$. The Leibniz rule therefore makes every divided power in $A$ act entirely on the changed factor. This gives $AF_i(h_1h_2)=2h_1h_2$. Hence $c(1)=2$.

An isomorphism carrying one basis onto the other must match $H_J$ with $H_I$ and permute the two basis elements at the next weight. At $v=1$ the coefficient lists of $F_iH_J$ and $F_iH_I$ are $(1,2)$ and $(2,2)$, which rules out either permutation.
\end{proof}

\begin{example}\label{ex:affine-rank}
Take two copies of the affine cone over $\operatorname{Gr}(2,4)$ with the Pl\"ucker grading. The rank-one exchange is $p_{13}p_{24}=p_{12}p_{34}+p_{14}p_{23}$. In the order $p_{12},p_{23},p_{34},p_{14}$ the frozen colors are $0,1,2,3$. The $p_{13}$-chart has sinks $1,3$, and the $p_{24}$-chart has sinks $0,2$. The partner of $j$ is $j+2$ modulo four~\cite[Example~3.2]{Tensor}. A single mutation reddens the seed. All boundary shifts preserve degree.

The six minors form a basis in degree one, since the only defining relation is quadratic. On the corresponding columns $\widetilde F_j$ replaces $j$ by $j+1$ when possible, with $\widetilde F_0$ replacing $4$ by $1$. The coroot weights are cyclic content differences and sum to zero. The finite crystal is $B(\omega_2)$. For $\xi_1=\xi_2=1$ we have $b=12$, $b'=13$ and the path
\[ 12\xrightarrow{2}13\xrightarrow{1}23\xrightarrow{3}24 \xrightarrow{0}12. \]
Here $A=F_0F_3F_1$. Just before the last step, the two tensors are $24\otimes12$ and $12\otimes24$. Crystal lowering sends the first tensor to $12\otimes12$ and kills the second. On the ordinary tensor product the classical coproduct sends both to $12\otimes12$.

We now compute the rank of the specialization of $m$ in Theorem~\ref{thm:affine-multiplication}. Each column crystal is simple, since its weights form a single Weyl orbit and have multiplicity one. Thus $m$ has rank $6^2=36$ over $\mathbb Q(v)$.

At $v=1$ take $E_0=e_{41}\otimes t$ and $F_0=e_{14}\otimes t^{-1}$ in the loop algebra of $\mathfrak{sl}_4$, where $e_{ab}$ are the matrix units for the standard basis $e_1,\ldots,e_4$. On the degree-one basis, each nonzero simple raising or lowering has coefficient one. Each factor is therefore $\bigwedge^2\mathbb Q^4$ evaluated at $-1$. Indeed, for $j=2,3$ we have $e_{41}(e_1\wedge e_j)=-e_j\wedge e_4$ and $e_{14}(e_j\wedge e_4)=-e_1\wedge e_j$. Evaluation at $-1$ cancels both signs.

Since the evaluation points coincide, the specialized source and its image are semisimple evaluation modules. The image contains $H_I$, which generates the summand of highest weight $2\omega_2$. Every nonzero submodule of $M^{\mathrm{cl}}$ contains $H_I$ by Theorem~\ref{thm:affine-multiplication}, so the image has no other summand. The Weyl dimension formula gives the specialized rank
\[ \dim V(2\omega_2)=\frac42\cdot\frac53\cdot 3\cdot\frac42=20. \]
Thus the extremal line generates a $20$-dimensional submodule of the classical fiber. Its dual basis vector generates the full $36$-dimensional contravariant dual.
\end{example}

\section{Spectral parameters and the classical cyclic module}\label{sec:cyclic-family}

We keep the hypotheses on the full gluing in Section~\ref{sec:full-affine-module}.
Multiplication can lose rank at $v=1$, as in Example~\ref{ex:affine-rank}.
To recover the dual of the whole classical module, we first give the factors independent loop parameters and then specialize the cyclic submodule generated by the tensor of their extremal functionals. For the classical limits of tensor products of Kirillov--Reshetikhin modules in untwisted type, compare Naoi's construction of cyclic lattices and fusion products~\cite[\S\S2--3]{NaoiFusion}.

\subsection{A parameter at each join}

Call an invertible auxiliary variable a \emph{mark} if we keep its translations in the quotient of Proposition~\ref{prop:intrinsic-quotient}.
For one mark $w$ this means that translation by $a$ in its coordinate acts as multiplication by $w^a$. All remaining auxiliary translations act as the identity.
The resulting module is free over the Laurent polynomial ring of the marks, with one generator per original regular point, represented by the lift with marked coordinates zero in a fixed chart.
Indeed, the lifts form free translation orbits. As in the proof of Proposition~\ref{prop:intrinsic-quotient}, two compatible extensions with the same marked columns can be compared on their union, evaluating only the extra variables at one. These projections preserve pointed expansions, weights and the action. We can always adjoin marks to the extension of Corollary~\ref{cor:joined-coefficient-extension} by extending its compatible form by zero on them. At $v=1$ the translations become ordinary Laurent multiplication.

For a unit $w$, let $V_k(w)$ denote the twist of a module $V$ multiplying $E_k,F_k$ by $w,w^{-1}$, respectively, and fixing the other generators and the Cartan action. Write $V(w)=V_0(w)$ for the twist at the vertex of loop degree one in~\cite[\S6.2]{Tensor}. We extend the classical fibers to $\mathbb C$ throughout this section.

The integral exchange grading identifies certain twists without any connectedness assumption.
For a factor seed $\Sigma$, let $\partial$ send the simple roots $\alpha_i$ to the raising degrees $\gamma_i$ in $G(\Sigma)$. Write $\delta_{\rm aff}=\sum_i a_i\alpha_i$ for the primitive null root.
The order $e_\Sigma$ of $\partial\delta_{\rm aff}$ is finite and $\ker\partial=\mathbb Z e_\Sigma\delta_{\rm aff}$ by~\cite[Proposition~8.11 and its proof]{FeiTheta}. Indeed, the chosen nonzero finite-dimensional component has the same crystal and grading as its classical theta counterpart by Section~\ref{sec:full-affine-module}. The grading criterion of~\cite[\S8.3]{FeiTheta} then gives finite dimensionality in every degree.

For $\zeta^{a_k e_\Sigma}=1$, choose a character $\chi\colon G(\Sigma)\to\overline{\mathbb Q}^{\,\times}$ with
$\chi(\gamma_i)=\zeta^{\delta_{ik}}$. The kernel formula makes this assignment well defined on the image of $\partial$, and it extends to the whole group since $\overline{\mathbb Q}^{\,\times}$ is divisible. Over $\overline{\mathbb Q}(v)$ the diagonal map
\[ T_\chi L_x=\chi([g_t(x)])L_x\qquad\text{gives}\qquad T_\chi:V_k(w)\xrightarrow{\ \sim\ }V_k(\zeta w). \]
Indeed, $E_i$ and $F_i$ have exchange degrees $\gamma_i$ and $-\gamma_i$. The map preserves every homogeneous component and every weight space.

\begin{lemma}\label{lem:independent-parameters}
In a paired chart use a single mark $w$ with column $\pm\mathbf e_{s_k}$ on the mutable rows. The pointed product~\eqref{eq:affine-product}, with both marked coordinates initially zero and the mark kept in the quotient, intertwines the quantum action on the marked gluing with the action on
\[
 \begin{cases}
 V\otimes W_k(w),&\text{for }+\mathbf e_{s_k},\\
 V_k(w)\otimes W,&\text{for }-\mathbf e_{s_k}.
 \end{cases}
\]
In this assertion we extend scalars to $\mathbb Q(v)[w^{\pm1}]$.

For an ordered list let $V_1,\ldots,V_m$ now denote the classical fibers, and let $M$ denote the corresponding classical piece of the full gluing. Over $A=\mathbb C[z_1^{\pm1},\ldots,z_m^{\pm1}]$ there is a finite free marked family $M_A$ and an equivariant map
\[ \Psi:\bigotimes_{j=1}^m V_j(z_j)\longrightarrow M_A . \]
At $z_1=\cdots=z_m=1$ this gives the classical multiplication of Theorem~\ref{thm:affine-multiplication} into $M$. Each dominant extremal tensor maps to a Laurent unit times the corresponding lift.
\end{lemma}

\begin{proof}
We check the translations in the proof of Theorem~\ref{thm:affine-multiplication} before evaluating the marks. For the list we append one factor on the right at a time. We always glue the underlying unmarked seeds, which have exact pairs and admit reddening by~\cite[Theorems~2.3 and~6.2]{Tensor}. The old marks of the left factor are auxiliary coefficients.

\emph{Columns.}
Give each mark a symmetrizing integer divisible by all original symmetrizers. For each old mark copy its column on the left inner rows, set its right inner entries to zero and choose its entry in row $s_i$ to vanish in paired $i$-sink charts for each $i$. As in~\cite[Lemma~3.5]{Tensor}, inner mutations change that entry by a quantity independent of all the initial joining entries. A choice made in one such chart works in every other, since the charts are connected by mutations avoiding the two boundary monomials. Add the new column $\pm\mathbf e_{s_k}$ at $w$. It stays fixed under inner mutations, and all right inner rows keep zero marked entries.

\emph{Left factor.}
Use the lifts $P_x,Q_y$ of Theorem~\ref{thm:affine-multiplication} with marked coordinates zero in a paired chart. Copy a translation of the left vector in the old marks to the same translation of $P_x$. Only left inner rows contribute displacements in $P_x$ by Proposition~\ref{prop:joining-displacements}. They copy the old columns and have zero new entry, so left mutations transport the marked coordinates exactly as in the left factor. Right mutations leave them unchanged. In the paired $i$-sink chart every exponent of $P_x$ vanishes at $f_i$. Thus~\eqref{eq:affine-sink-action} gives the left raise with all its old translations, followed by the marked part of the negative part of row $s_i$. This contributes one power of $w$ exactly for the negative column with $i=k$.

\emph{Right factor.}
For $i\in I$ let $j=\sigma_2^{-1}(i)$ and take the paired chart $p$ with left $j$-source and right $i$-source. In its normalized injective successor $p'$ use the joining index $s=s_j$. Let $E,E'$ denote the extended matrices of mutable rows in $p,p'$ and let $G$ have as columns the $p$-degrees of the variables in $p'$, including the frozen ones. Write exponents as columns here. The successor identities from the proof of Theorem~\ref{thm:affine-multiplication} give
\[ G\operatorname{codeg}_{p'}L=g_p(L),\qquad G(E')^{\mathsf T}=-E^{\mathsf T}. \]
Let $\pi_{\rm m}$ be projection to the marked coordinates and grade the Laurent monomials $X^a$ in $p'$ by $\pi_{\rm m}Ga$. An auxiliary translation has its usual marked degree because $G$ fixes frozen columns.

Each $Q_y$ is homogeneous of degree zero for this grading. Its $p$-degree has zero marked part, since its left inner coordinates vanish in every paired chart and all right inner rows have zero marked entries. In $p'$ its exponents differ from its codegree only by right inner rows of $E'$, and its surviving frozen exponents vanish. These assertions were proved for the right factor in Theorem~\ref{thm:affine-multiplication} on a compatible extension. Each such row has degree zero by the second successor identity.

Thus~\eqref{eq:affine-sink-action} acts on the terms of $Q_y$ with the single shift
$\ell'=[-E'_{s,*}]_+^{\mathsf T}-\mathbf e_s-\mathbf e_{f_i}$.
Mutation at $s$ in $p'$ makes $f_i$ a sink with boundary monomial the exchanged variable. Hence $\ell'$ is the codegree of $M_{f_i}/X_{f_i}$, where $M_{f_i}$ is the glued boundary monomial. This is the same boundary monomial as after mutation at $s_i$ in the paired $i$-sink chart, even with all the marks present~\cite[Lemma~2.1]{FeiTheta}. Therefore $G\ell'=g_p(M_{f_i})-\mathbf e_{f_i}$. In the paired $i$-sink chart the degree of this ratio, omitting the other auxiliary variables, is
\[ m_2-\mathbf e_{s_i}-\mathbf e_{f_i}+\epsilon\delta_{ik}\mathbf e_w, \]
where $m_2$ is the exponent of the right boundary monomial and $\epsilon$ is one for the positive column and zero for the negative column. This follows from the positive part of row $s_i$~\cite[Lemma~2.2]{Tensor}. Its left inner part vanishes. Consequently left inner mutations preserve its marked coordinates, and right inner mutations use rows with zero marked entries. Transporting to $p$ gives $\pi_{\rm m}G\ell'=\epsilon\delta_{ik}\mathbf e_w$.

The expansion of $E_iQ_y$ in translates of the $Q_{y'}$ is therefore homogeneous of this degree. Distinct translates are independent before evaluation. Thus all terms over $y'$ acquire the same marked factor $w^{\epsilon\delta_{ik}}$, including those whose coefficients cancel after projection.

\emph{Multiplication.}
For a single mark the powers of $v$ in the coproduct calculation of Theorem~\ref{thm:affine-multiplication} are unchanged, since we extended the form by zero on the mark. This gives the two asserted twists. At $v=1$ we use the Leibniz rule with all old marks kept. In both cases weights add, and rank-one functoriality gives equivariance for lowering. One can check this over the fraction field and then use freeness.

For the list use the positive column at $k=0$ at every join. Starting with $V_1$ unrotated, take $w=z_j/z_1$ when adjoining $V_j$, then rotate the whole family by $z_1$. The product of the dominant extremal vectors at each cut is a single lift before projection by Theorem~\ref{thm:affine-multiplication}, hence has a Laurent unit as coefficient. The rank equals the product of the factor dimensions by~\cite[Proposition~2.9 and Theorems~5.3, 6.2]{Tensor}.
\end{proof}

\subsection{The cyclic lattice and its fibers}

Assume now that each factor crystal is connected. Use the loop realization of~\cite[\S6.2]{Tensor}. Let $\mathfrak a$ be the ambient simple Lie algebra, $\theta$ its pinned automorphism of order $r$ and $\omega$ a primitive $r$th root of unity. With $\mathfrak a_n=\ker(\theta-\omega^n)$ and $s=t^r$, the level-zero action factors through
\[ \mathfrak l=\bigoplus_{n\in\mathbb Z} t^n\mathfrak a_n . \]
Rotation by $z$ acts by $t^n X\mapsto z^n t^n X$. For a finite-dimensional loop module $V$, its \emph{support} $\operatorname{Supp}V$ is the set of roots of the least monic polynomial $p(s)$ with $p(0)\ne0$ such that $p(s)\mathfrak l$ annihilates $V$. Thus $\operatorname{Supp}V(z)=z^r\operatorname{Supp}V$.

Here we take the \emph{loop dual} $V^\dagger$ by transposing through the anti-involution $t^nX\mapsto t^n\rho(X)$, where $\rho$ fixes the ambient Cartan and interchanges the pinned generators of $\mathfrak a$. It commutes with $\theta$. This choice preserves support and finite weights and commutes with rotations and tensor products. The contravariant dual in Section~\ref{sec:full-affine-module} instead interchanges the affine Chevalley generators. For the loop dual we use the jet description and support criterion of~\cite[Lemma~8.7]{FeiTheta}.

Let $\xi_j\in V_j^\dagger$ take value one on the dominant extremal vector and vanish at the other weights. Define
\[ T_A=\bigotimes_{j=1}^m V_j^\dagger(z_j),\qquad \xi=\xi_1\otimes\cdots\otimes\xi_m,\qquad C_A=A\,U(\mathfrak l)\xi\subseteq T_A. \]
Tensor products of families are over their parameter ring.

\begin{theorem}\label{thm:cyclic-family}
The transpose of $\Psi$ identifies $M_A^\dagger$ with $C_A$. In particular, $C_A$ is finite free over $A$. At a point $\mathbf a=(a_1,\ldots,a_m)\in(\mathbb C^\times)^m$ the multiplication $\Psi(\mathbf a)$ is invertible precisely when the sets $a_j^r\operatorname{Supp}V_j$ are pairwise disjoint.

Let $\mathcal O=\mathbb C[[h]]$. Choose $z_j(h)\in\mathcal O^\times$ with $z_j(0)=a_j$ such that the rotated supports are pairwise disjoint over $\mathbb C((h))$. In the resulting tensor $T_{\mathcal O}$ form the cyclic lattice $C_{\mathcal O}=\mathcal O\,U(\mathfrak l)\xi$. For the fiber $M(\mathbf a)$ of $M_A$ there is a unique isomorphism
\[ M(\mathbf a)^\dagger \simeq C_{\mathcal O}/hC_{\mathcal O} \]
sending the functional supported on the greatest weight line and normalized to take value one on the product of the dominant extremal vectors to the class of $\xi$. In particular the cyclic module at $\mathbf a=(1,\ldots,1)$ is $M^\dagger$ for every such choice of paths.
\end{theorem}

\begin{proof}
Each factor and the full gluing have a simple crystal by Corollary~\ref{cor:connected-boundary}. Their dominant extremal weights are greatest in the finite root order by~\cite[Proposition~8.8 and its proof]{FeiTheta}. Normalize the top functional of $M_A$ on the product in Lemma~\ref{lem:independent-parameters}. Its transpose image is $\xi$ by weight preservation and multiplicity one.

At each complex character of the marks the maximal raising and lowering divided powers still send a basis vector to the corresponding string ends up to nonzero scalars. Indeed, on the extension they give single lifts by Section~\ref{sec:quantum}, and every auxiliary translation specializes to a unit. A simultaneous rotation also multiplies these powers by units. The extremal-line argument of Theorem~\ref{thm:affine-multiplication} therefore applies at every character, including for a single factor. It works for the loop dual since its anti-involution is bijective. Thus the top functional generates every dual fiber. The quotient of $M_A^\dagger$ by its cyclic span is a finite $A$-module with zero fiber at each maximal ideal. Nakayama's lemma gives zero, proving that the transpose has image $C_A$.

When the rotated supports are disjoint, the Chinese remainder theorem separates the loop actions on the factors. Hence $\xi$ generates the whole tensor. This holds over the fraction field of $A$, so equality of ranks and freeness of the source make the transpose injective over $A$.

Conversely, suppose two rotated supports meet. Take simple quotients of all the rotated duals. Their generators survive. At each common support point choose the same $r$th root for all the jet identifications. At such a point at least two of the evaluation factors in these quotients have nonzero highest weights by~\cite[Lemma~8.7]{FeiTheta}. The tensor of their highest vectors generates only the simple summand whose highest weight is the sum of these weights. This summand is proper by Weyl's dimension formula, since the highest coroot pairs positively with both nonzero weights. Therefore $\xi$ cannot generate the specialized tensor. The specialized transpose has image precisely its cyclic span, which proves the invertibility criterion.

After the path substitution the transpose has image $C_{\mathcal O}$, since the same words act on $\xi$. We check injectivity again. The separation assumption gives surjectivity over $\mathbb C((h))$, and the source is free of the same rank over $\mathcal O$. Hence $M_A^\dagger\otimes_A\mathcal O\simeq C_{\mathcal O}$. Reducing this isomorphism gives the asserted cyclic fiber. The prescribed image of the generating functional determines this isomorphism uniquely. The map from the cyclic fiber to $T_{\mathcal O}/hT_{\mathcal O}$ has kernel
\[ (C_{\mathcal O}\cap hT_{\mathcal O})/hC_{\mathcal O}. \]
Thus the dimension of the cyclic fiber can exceed the rank of the specialized transpose, as in Example~\ref{ex:affine-rank}.
\end{proof}

\begin{corollary}\label{cor:marked-length}
Use the two factors in the order $W,V$, take the positive column $\mathbf e_{s_0}$ and evaluate its mark at $Z^{-1}$. Denote the resulting classical multiplication on $W\otimes V(Z^{-1})$ by $A_{21}^{\rm cl}(Z)$. For $z\in\mathbb C^\times$ write $\mathcal O_z=\mathbb C[Z^{\pm1}]_{(Z-z)}$. Inside the tensor $T_z$ of $W^\dagger,V^\dagger(Z^{-1})$ over $\mathcal O_z$, let $C_z$ be the cyclic span of the tensor of their top functionals. Then $A_{21}^{\rm cl}(z)$ is invertible precisely when $\operatorname{Supp} W\cap z^{-r}\operatorname{Supp} V=\varnothing$. In every weight $\mu$ we have
\[ \operatorname{ord}_{Z=z}\det A_{21}^{\rm cl}(Z)_\mu =\operatorname{length}_{\mathcal O_z}(T_z/C_z)_\mu . \]
\end{corollary}
\begin{proof}
Use Theorem~\ref{thm:cyclic-family} at $(1,Z^{-1})$. The supports are disjoint over $\mathbb C(Z)$, so the same fraction field argument identifies the transpose over $\mathcal O_z$ with the inclusion $C_z\subseteq T_z$. The determinant formula follows from the elementary divisors over this discrete valuation ring. A common rotation by a unit changes neither the cyclic span nor the lengths, since it acts by an automorphism of the loop algebra over $\mathcal O_z$.
\end{proof}

The possible collision ratios for all such pieces of two fixed seeds form a finite set. Indeed, by~\cite[Theorem~8.10]{FeiTheta} the pieces containing the variables of one seed determine a finite set $\Sigma$ of possible support points. For each $c\in\Sigma$ that theorem gives a linear map $L_c$ on the complexified exchange grading group. A connected piece with dominant extremal degree $g$ has $c$ in its support exactly when $L_c([g])\ne0$. Thus for the two seeds it suffices to test the ratios $z^r=b/a$ with $b\in\Sigma_V$ and $a\in\Sigma_W$, and to check that both corresponding weights are nonzero. Since $a_0=1$, the diagonal maps $T_\chi$ also act on the classical fibers at roots of unity of orders $e_{\Sigma_1},e_{\Sigma_2}$. The support of each factor is therefore stable under multiplication by the $r$th powers of the corresponding roots of unity.

\section*{Declaration of generative AI and AI-assisted technologies}
The authors used ChatGPT to explore proof arguments and revise the exposition. The authors take full
responsibility for the mathematical content.

\makeatletter
\renewcommand{\@defaultbiblabelstyle}[1]{[#1]}
\makeatother
\bibliographystyle{amsplain}

\begin{thebibliography}{GHKK18}
\setlength{\rightskip}{0pt plus 1em}

\bibitem[AK97]{AK} T.~Akasaka and M.~Kashiwara, \href{https://doi.org/10.2977/PRIMS/1195145020}{\emph{Finite-dimensional representations of quantum affine algebras}}, Publ. Res. Inst. Math. Sci. \textbf{33} (1997), 839--867.
\bibitem[BS26]{BaoSongGroup} H.~Bao and J.~Song, \href{https://doi.org/10.1007/s00029-026-01205-2}{\emph{Coordinate rings on symmetric spaces}}, Selecta Math. (N.S.) \textbf{32} (2026), Paper No.~96.

\bibitem[BS19]{BerensteinSchmidt} A.~Berenstein and K.~Schmidt, \href{https://doi.org/10.1093/imrn/rnx307}{\emph{Factorizable module algebras}}, Int. Math. Res. Not. IMRN (2019), no.~21, 6711--6764.

\bibitem[BZ05]{BZ} A.~Berenstein and A.~Zelevinsky, \href{https://arxiv.org/abs/math/0404446}{\emph{Quantum cluster algebras}}, Adv. Math. \textbf{195} (2005), 405--455.

\bibitem[Bou02]{BourbakiRoot} N.~Bourbaki, \href{https://link.springer.com/book/9783540691716}{\emph{Lie groups and Lie algebras, Chapters 4--6}}, Elements of Mathematics, Springer-Verlag, Berlin, 2002.

\bibitem[Bru06]{BrundanDual} J.~Brundan, \href{https://arxiv.org/abs/math/0509700}{\emph{Dual canonical bases and Kazhdan--Lusztig polynomials}}, J. Algebra \textbf{306} (2006), 17--46.

\bibitem[Fei26a]{Tensor} J.~Fei, \href{https://hexagonmath.org/2612.01224v5}{\emph{Cluster realization of tensor products of crystals}}, Hexagon 2612.01224v5 (2026).

\bibitem[Fei26b]{FeiTheta} J.~Fei, \href{https://hexagonmath.org/2611.00790v4}{\emph{Crystal structures on theta bases}}, Hexagon 2611.00790v4 (2026).

\bibitem[Fei26c]{QPAmalgamation} J.~Fei, \href{https://hexagonmath.org/2612.01222v3}{\emph{$\tau$-amalgamation of quivers with potential}}, Hexagon 2612.01222v3 (2026).

\bibitem[FL26]{FeiLiu} J.~Fei and T.~Liu, \href{https://arxiv.org/abs/2611.38705v3}{\emph{Common crystal lattices and upper global bases for quantum cluster algebras}}, arXiv:2611.38705v3 (2026).

\bibitem[FZ07]{FZ} S.~Fomin and A.~Zelevinsky, \href{https://doi.org/10.1112/S0010437X06002521}{\emph{Cluster algebras IV: coefficients}}, Compos. Math. \textbf{143} (2007), 112--164.

\bibitem[GL18]{GL} F.~Gellert and P.~Lampe, \href{https://doi.org/10.1017/S0017089517000076}{\emph{Quantisation spaces of cluster algebras}}, Glasg. Math. J. \textbf{60} (2018), 273--284.

\bibitem[GHKK18]{GHKK} M.~Gross, P.~Hacking, S.~Keel, and M.~Kontsevich, \href{https://doi.org/10.1090/jams/890}{\emph{Canonical bases for cluster algebras}}, J. Amer. Math. Soc. \textbf{31} (2018), 497--608.

\bibitem[HK02]{HK} J.~Hong and S.-J.~Kang, \href{https://doi.org/10.1090/gsm/042}{\emph{Introduction to quantum groups and crystal bases}}, Grad. Stud. Math. \textbf{42}, Amer. Math. Soc., Providence, RI, 2002.

\bibitem[Kas93]{KashiwaraGlobal} M.~Kashiwara, \href{https://doi.org/10.1215/S0012-7094-93-06920-7}{\emph{Global crystal bases of quantum groups}}, Duke Math. J. \textbf{69} (1993), no.~2, 455--485.

\bibitem[Kas02]{KashiwaraLevelZero} M.~Kashiwara, \href{https://doi.org/10.1215/S0012-9074-02-11214-9}{\emph{On level zero representations of quantized affine algebras}}, Duke Math. J. \textbf{112} (2002), 117--175. We use the numbering of \href{https://arxiv.org/pdf/math/0010293v2}{arXiv:math/0010293v2}.
\bibitem[KMPY96]{KMPY} M.~Kashiwara, T.~Miwa, J.-U.~H. Petersen, and C.~M. Yung, \href{https://www.kurims.kyoto-u.ac.jp/~kenkyubu/kashiwara/Fock.pdf}{\emph{Perfect crystals and $q$-deformed Fock spaces}}, Selecta Math. (N.S.) \textbf{2} (1996), 415--499.

\bibitem[Lus10]{LusztigQuantum} G.~Lusztig, \href{https://doi.org/10.1007/978-0-8176-4717-9}{\emph{Introduction to quantum groups}}, Modern Birkh\"auser Classics, Birkh\"auser, 2010.

\bibitem[Nao17]{NaoiFusion} K.~Naoi, \href{https://arxiv.org/abs/1604.02577}{\emph{Tensor products of Kirillov--Reshetikhin modules and fusion products}}, Int. Math. Res. Not. IMRN \textbf{2017} (2017), no.~18, 5667--5709.
\bibitem[NZ12]{NZ} T.~Nakanishi and A.~Zelevinsky, \href{https://arxiv.org/abs/1101.3736}{\emph{On tropical dualities in cluster algebras}}, Contemp. Math. \textbf{565} (2012), 217--226.

\bibitem[OQY26]{OQYGroup} H.~Oya, F.~Qin, and M.~Yakimov, \href{https://arxiv.org/abs/2512.05228v2}{\emph{Integral cluster structures on quantized coordinate rings}}, arXiv:2512.05228v2 (2026).

\bibitem[Qin17]{QinTriangular} F.~Qin, \href{https://arxiv.org/abs/1501.04085}{\emph{Triangular bases in quantum cluster algebras and monoidal categorification conjectures}}, Duke Math. J. \textbf{166} (2017), 2337--2442.

\bibitem[QY26]{QinYakimovGroup} F.~Qin and M.~Yakimov, \href{https://arxiv.org/abs/2504.05134v3}{\emph{Partially compactified quantum cluster structures on simple algebraic groups and the full Berenstein--Zelevinsky conjecture}}, J. Eur. Math. Soc. (JEMS), to appear, arXiv:2504.05134v3 (2026).

\bibitem[Wen20]{WengDT} D.~Weng, \href{https://arxiv.org/abs/1611.04186}{\emph{Donaldson--Thomas transformation of double Bruhat cells in semisimple Lie groups}}, Ann. Sci. \'Ec. Norm. Sup\'er. (4) \textbf{53} (2020), 353--436.

\end{thebibliography}
\renewcommand{\bibliofont}{\small}
\Needspace{9\baselineskip}

\end{document}